\documentclass[reqno,10pt, centertags]{amsart}

\usepackage{hyperref}
\usepackage{amsthm}
\usepackage{amssymb}
\usepackage{amsmath}
\usepackage{latexsym}
\usepackage{graphicx}
\usepackage[thinlines]{easymat}
\usepackage{comment}
\usepackage{multicol}
\usepackage{subcaption}
\usepackage{enumitem}
\usepackage[framemethod=TikZ]{mdframed}

\newcommand{\bbN}{{\mathbb{N}}}

\newcommand{\bbR}{{\mathbb{R}}}
\newcommand{\bbS}{{\mathbb{S}}}

\newcommand{\calL}{{\mathcal L}}

\DeclareMathOperator{\supp}{supp}

\renewcommand{\Re}{\text{\rm Re}}
\renewcommand{\Im}{\text{\rm Im}}
\newcommand{\p}{{\partial}}

\newcommand{\no}{\notag}
\newcommand{\lb}{\label}

\newcommand{\ol}{\overline}

\newcommand{\wti}{\widetilde}

\newcommand{\bi}{\bibitem}
\newcommand*{\mailto}[1]{\href{mailto:#1}{\nolinkurl{#1}}}
\newcommand{\arxiv}[1]{\href{http://arxiv.org/abs/#1}{arXiv:#1}}

\makeatletter
\def\theequation{\@arabic\c@equation}

\allowdisplaybreaks 
\numberwithin{equation}{section}
\newtheorem{theorem}{Theorem}[section]

\newtheorem{lemma}[theorem]{Lemma}
\newtheorem{corollary}[theorem]{Corollary}

\theoremstyle{definition}
\newtheorem{notations}[theorem]{Notations}
\newtheorem{eass}[theorem]{Explanation and Assumptions}

\theoremstyle{definition}

\newtheorem{remark}[theorem]{Remark}
 
\theoremstyle{remark}

\begin{document}

\title[Power-Weighted Birman--Hardy--Rellich-Type Inequalities]{Multi-Dimensional Power-Weighted Birman--Hardy--Rellich-Type Inequalities as Consequences of Some Differential Identities}

\author[S.\ B.\ Allan]{S. Blake Allan}
\address{Department of Mathematics, 
George Fox University, 414 N Meridian St.\ \#6107,
Newberg, OR 97132, USA}
\email{\mailto{ballan@georgefox.edu}}
\urladdr{\url{georgefox.edu/academics/undergrad/departments/math/faculty/allan.html}}

\author[F.\ Gesztesy]{Fritz Gesztesy}
\address{Department of Mathematics,
Baylor University, Sid Richardson Bldg., 1410 S.\,4th Street,
Waco, TX 76706, USA}
\email{\mailto{Fritz\_Gesztesy@baylor.edu}}
\urladdr{\url{https://math.artsandsciences.baylor.edu/person/fritz-gesztesy-phd}}

\author[M.\ M.\ H.\ Pang]{Michael M.\ H.\ Pang}
\address{Department of Mathematics, University of Missouri, 810 East Rollins Street, \newline Columbia, MO 65211, USA}
\email{\mailto{pangm@missouri.edu}}
\urladdr{\url{https://math.missouri.edu/people/emeritus/pang}}

\date{\today}

\begin{abstract}
We develop higher-order, power-weighted Hardy, Rellich, as well as Hardy--Rellich-type differential identities in great detail and employ them to derive the corresponding well-known inequalities.

In addition, we construct higher-order, power-weighted Machihara--Ozawa--Wadade-type differential identities and subsequently use them to derive the associated inequalities. 
\end{abstract}

\maketitle

{\scriptsize{\tableofcontents}}
\normalsize

\section{Introduction} \lb{s1}

We consider two principal topics in this paper: First, we develop higher-order, power-weighted Hardy, Rellich, and Hardy--Rellich-type differential identities in great detail and subsequently we employ them to derive the corresponding well-known inequalities. As our second main topic we we construct higher-order, power-weighted Machihara--Ozawa--Wadade-type differential identities and once more use them to derive the associated inequalities. 

More precisely, let 
\begin{equation}
M, N, n\in\bbN, \; n\geq 2, \; M < N, \; \gamma\in\bbR, \text{ and } f\in C_{0}^{\infty}(\bbR^{n}\backslash \{0\})  
\end{equation} 
for the remainder of this introduction. 

Turning to our first main topic in the simplest possible case, viz., the multi-dimensional, power-weighted Hardy differential identity and the associated inequality, one has the following facts: For all $x=(r,\theta)\in\bbR^{n}\backslash \{0\}$, the differential identity
\begin{equation}
|(\nabla f)(x)|^{2}=\left|\left(\partial_r f\right)(r,\theta)\right|^{2}+r^{-2}|(\nabla_{\bbS^{n-1}}f(r,\cdot))(\theta)|^{2},
\end{equation}
with $\nabla_{\bbS^{n-1}}$ representing the gradient on $\bbS^{n-1}$, naturally leads to its integrated forms 
\begin{align}
&\int_{\bbR^{n}}|x|^{\gamma} \big|\big(\nabla f\big)(x)\big|^{2}\,d^{n}x\no\\
&\quad=4^{-1}(n+\gamma-2)^{2}\int_{\bbR^{n}}|x|^{\gamma-2}|f(x)|^{2}\,d^{n}x    \no \\
& \qquad +\int_{\bbR^{n}}|x|^{2-n}\left|\partial_r \big(|x|^{(n+\gamma-2)/2}f\big)(x)\right|^{2}\,d^{n}x 
+ \int_{\bbR^{n}}|x|^{\gamma-2}|(\nabla_{\bbS^{n-1}}f)(x)|^{2}\,d^{n}x     \no \\
&\quad=4^{-1}(n+\gamma-2)^{2}\int_{\bbR^{n}}|x|^{\gamma-2}|f(x)|^{2}\,d^{n}x   \no \\
&\qquad +\int_{\bbR^{n}}|x|^{2-n} 
\left|\big(\nabla\big(|x|^{(n+\gamma-2)/2}f\big)(x)\big)\right|^{2}\,d^{n}x,  \lb{1.3} 
\end{align}
and hence to the celebrated power-weighted Hardy inequality,
\begin{align}
&\int_{\bbR^{n}}|x|^{\gamma}|\nabla f|^{2}\,d^{n}x \geq 4^{-1}(n+\gamma-2)^{2}\int_{\bbR^{n}}|x|^{\gamma-2}|f(x)|^{2}\,d^{n}x.     \lb{1.4}
\end{align}

For differential identities alternative to \eqref{1.3} see also \cite{DLL22}, \cite{MOW13} and \cite{MOW19}, and later our treatment in Section~\ref{s4}.

\begin{remark} \lb{r1.1}
While inequality \eqref{1.4} isolates the ubiquitously present (power-weighted) Hardy inequality, the point of the integrated Hardy differential identity \eqref{1.3} goes much further. Not only does the integrated differential identity \eqref{1.3} yield an effortless derivation of the classical inequality \eqref{1.4}, it also yields several improvements over the power-weighted Hardy inequality in the form
\begin{align}
\begin{split} 
\int_{\bbR^{n}}|x|^{\gamma} \big|\big(\nabla f\big)(x)\big|^{2}\,d^{n}x & \geq 4^{-1}(n+\gamma-2)^{2}\int_{\bbR^{n}}|x|^{\gamma-2}|f(x)|^{2}\,d^{n}x      \\
& \quad +\int_{\bbR^{n}}|x|^{2-n}\left|\partial_r \big(|x|^{(n+\gamma-2)/2}f\big)(x)\right|^{2}\,d^{n}x,    
\end{split}
\intertext{or,} 
\begin{split}
\int_{\bbR^{n}}|x|^{\gamma} \big|\big(\nabla f\big)(x)\big|^{2}\,d^{n}x  
& \geq 4^{-1}(n+\gamma-2)^{2}\int_{\bbR^{n}}|x|^{\gamma-2}|f(x)|^{2}\,d^{n}x     \\
& \quad + \int_{\bbR^{n}}|x|^{\gamma-2}|(\nabla_{\bbS^{n-1}}f)(x)|^{2}\,d^{n}x, 
\end{split}  
\intertext{and of course,} 
\begin{split} 
\int_{\bbR^{n}}|x|^{\gamma} \big|\big(\nabla f\big)(x)\big|^{2}\,d^{n}x 
& = 4^{-1}(n+\gamma-2)^{2}\int_{\bbR^{n}}|x|^{\gamma-2}|f(x)|^{2}\,d^{n}x   \\
&\quad +\int_{\bbR^{n}}|x|^{2-n} 
\left|\big(\nabla\big(|x|^{(n+\gamma-2)/2}f\big)(x)\big)\right|^{2}\,d^{n}x,
\end{split}
\end{align}  
illustrating the versatility and superiority of integrated differential identities over merely integral inequalities in this context. 

Clearly, what was just emphasized in the context of the integrated power-weight-- ed Hardy differential identity applies to each of the integrated power-weighted differential identities derived in this paper and hence we will refrain from separately pointing out these facts in each case. 
${}$ \hfill $\diamond$
\end{remark}

Identity \eqref{1.3}  is just the tip of the proverbial iceberg and the corresponding integrated version of the power weighted Rellich differential identity, the next in line, then reads,  
\begin{align}
& \int_{\bbR^{n}}|x|^{\gamma}|(-\Delta f)(x)|^{2}\,d^{n}x = \int_{\bbR^{n}}|x|^{\gamma-4}|C_{n,\gamma}f(x)+((-\Delta_{\bbS^{n-1}}f)(x))|^{2}\,d^{n}x\no\\
&\quad+2\int_{\bbR^{n}}|x|^{2-n}\left|\left(\nabla_{\bbS^{n-1}}\big(\partial_r \big(|x|^{(\gamma+n-4)/2}f\big)\big)\right)(x)\right|^{2}\,d^{n}x\no\\
&\quad+4^{-1}(n-\gamma)^{2}\int_{\bbR^{n}}|x|^{2-n}\left|\big(\partial_r \big(|x|^{(\gamma+n-4)/2}f\big)(x)\big)\right|^{2}\,d^{n}x\no\\
&\quad+\int_{\bbR^{n}}|x|^{2-n}\left|\big(\partial_r \big(|x|^{(\gamma+n-2)/2} \partial_r f\big)\big)(x)\right|^{2}\,d^{n}x,
\end{align}
giving rise, for instance, to the celebrated power-weighted Rellich inequality,
\begin{align}
\int_{\bbR^{n}}|x|^{\gamma}|(-\Delta f)(x)|^{2}\,d^{n}x\geq C(n,\gamma)\int_{\bbR^{n}}|x|^{\gamma-4}|f(x)|^{2}\,d^{n}x,
\end{align}
where
\begin{align}
& C(n,\gamma)=\min\big\{|C_{n,\gamma}+\lambda_{j}|^{2} \, \big| \, j\in\bbN_{0}\big\}, \\
& C_{n,\gamma}=4^{-1}\big[(n-2)^{2}-(\gamma-2)^{2}\big],    \\
& \lambda_{j}=j(j+n-2),\quad j\in\bbN_{0}.
\end{align}

Regarding the integrated version of the power-weighted Hardy--Rellich differential identity one obtains, 
\begin{align}
&\int_{\bbR^{n}}|x|^{\gamma} |(-\Delta f)(x)|^{2}\,d^{n}x\no\\
&\quad=A(n,\gamma)\int_{\bbR^{n}}|x|^{\gamma-2}\left|(\partial_r f)(x)\right|^{2}\,d^{n}x\no\\
&\qquad+4^{-1}(\gamma+n-4)^{2}\big(4^{-1}(n-\gamma)^{2} - A(n,\gamma)\big)\int_{\bbR^{n}}|x|^{\gamma-4}|f(x)|^{2}\,d^{n}x\no\\
&\qquad+2^{-1}(\gamma+n-4)(n-\gamma)\int_{\bbR^{n}}|x|^{\gamma-4}|(\nabla_{\bbS^{n-1}}f)(x)|^{2}\,d^{n}x\no\\
&\qquad+\int_{\bbR^{n}}|x|^{\gamma-4}|(-\Delta_{\bbS^{n-1}}f)(x)|^{2}\,d^{n}x\no\\
&\qquad+\big(4^{-1}(n-\gamma)^{2}-A(n,\gamma)\big)\int_{\bbR^{n}}|x|^{2-n}\left|\big(\partial_r \big[|x|^{(\gamma+n-4)/2}  f\big]\big)(x)\right|^{2}\,d^{n}x\no\\
&\qquad+2\int_{\bbR^{n}}|x|^{2-n}\left|\big(\nabla_{\bbS^{n-1}}\big( \partial_r \big[|x|^{(\gamma+n-4)/2}f\big]\big)\big)(x)\right|^{2}\,d^{n}x\no\\
&\qquad+\int_{\bbR^{n}}|x|^{2-n}\left| \big(\partial_r \big[|x|^{(\gamma+n-2)/2}\partial_r f\big]\big)(x)\right|^{2}\,d^{n}x.  
\end{align}
Here
\begin{equation}
A(n,\gamma)=\min\{\alpha(n,\gamma,\lambda_{j})\, | \, j\in\bbN_{0}\}, 
\end{equation}
where 
\begin{align}
\alpha(n,\gamma,\lambda_{j})&=\big[4^{-1}(\gamma+n-4)(n-\gamma)+\lambda_{j}\big]^{2}\big[4^{-1}(\gamma+n-4)^{2}+\lambda_{j}\big]^{\,-1},\quad j\in\bbN,\no\\
\alpha(n,\gamma,\lambda_{0})&=4^{-1}(n-\gamma)^{2}. 
\end{align}
As a prominent example, this naturally implies the power-weighted Hardy--Rellich inequality, 
\begin{equation}
\int_{\bbR^{n}}|x|^{\gamma}|(-\Delta f)(x)|^{2}\,d^{n}x\geq A(n,\gamma)\int_{\bbR^{n}}|x|^{\gamma-2}|(\nabla f)(x)|^{2}\,d^{n}x.
\end{equation}

More generally, higher-order variants of these integrated differential identities then yield the following facts. The integrated higher even-order, power-weighted Hardy differential identities are of the form,
\begin{align}
&\int_{\bbR^{n}}|x|^{\gamma} \big|\big((-\Delta)^{N}f\big)(x)\big|^{2}\,d^{n}x    \no \\ 
& \quad =\int_{\bbR^{n}}|x|^{\gamma-4N}\Bigg|\Bigg(\Bigg(\prod\limits_{j=1}^{N}L\big(n,\gamma-4(j-1)\big)\Bigg)f\Bigg)(x)\Bigg|^{2}\,d^{n}x\no\\
&\qquad+\sum\limits_{j=1}^{N}M\big(n,\gamma-4(j-1)\big) \Bigg((-\Delta)^{N-j}\left(\prod\limits_{k=1}^{j-1}L\big(n,\gamma-4(k-1)\big)\right)f\Bigg),
\end{align}
whereas the integrated higher odd-order, power-weighted Hardy differential identities read,  
\begin{align}
&\int_{\bbR^{n}}|x|^{\gamma} \big|\big(\nabla (-\Delta)^{N}f\big)(x)\big|^{2}\,d^{n}x\no\\
&\quad=4^{-1}(\gamma+n-2)^{2}\int_{\bbR^{n}}|x|^{\gamma-2-4N}\Bigg|\Bigg(\Bigg[\prod\limits_{j=1}^{N}L\big(n,\gamma-2-4(j-1)\big)\Bigg]f\Bigg)(x)\Bigg|^{2}\,d^{n}x\no\\
&\qquad+4^{-1}(\gamma+n-2)^{2}\no\\
&\qquad\quad \times\sum\limits_{j=1}^{N}M\big(n,\gamma-2-4(j-1)\big)\Bigg((-\Delta)^{N-j}\left[\prod\limits_{k=1}^{j-1}L\big(n,\gamma-2-4(k-1)\big)\right]f\Bigg)      \no\\
&\qquad+\int_{\bbR^{n}}|x|^{\gamma-2} \big|\big(\nabla_{\bbS^{n-1}}\big((-\Delta)^{N}f\big)\big)(x)\big|^{2}\,d^{n}x+P\big(n,\gamma,(-\Delta)^{N}f\big).
\end{align}
Here we abbreviated 
\begin{align}
& \big(L(n,\gamma)f\big)(x)=C_{n,\gamma}f(x)+(-\Delta_{\bbS^{n-1}}f)(x),\quad x\in\bbR^{n}\backslash \{0\},    \\
& M(n,\gamma)f = 2\int_{\bbR^{n}}|x|^{2-n}\left|\nabla_{\bbS^{n-1}}\left( \partial_r \big[|x|^{(\gamma+n-4)/2}f\big]\right)\right|^{2}\,d^{n}x\no   \\
& \hspace*{1.8cm} +4^{-1}(n-\gamma)^{2}\int_{\bbR^{n}}|x|^{2-n}\left| \partial_r \big[|x|^{(\gamma+n-4)/2}f\big]\right|^{2}\,d^{n}x\no\\
& \hspace*{1.8cm} +\int_{\bbR^{n}}|x|^{2-n}\left| \partial_r \left[|x|^{(\gamma+n-2)/2}\partial_r f\right]\right|^{2}\,d^{n}x, \\
& P(n,\gamma,f)=\int_{\bbR^{n}}|x|^{2-n}\left| \partial_r \big[|x|^{(\gamma+n-2)/2}f\big]\right|^{2}\,d^{n}x.
\end{align}
This then naturally yields the following well-known higher-order, power-weighted Hardy and Hardy--Rellich-type inequalities,  
\begin{align}
& \int_{\bbR^{n}}|x|^{\gamma} \big|\big((-\Delta)^{N}f\big)(x)\big|^{2}\,d^{n}x     \\
& \quad \geq\Bigg[\prod\limits_{j=1}^{N-M}C\big(n,\gamma-4(j-1)\big)\Bigg]\int_{\bbR^{n}}|x|^{\gamma-4(N-M)} \big|\big((-\Delta)^Mf\big)(x)\big|^{2}\,d^{n}x,    \no \\
&\int_{\bbR^{n}}|x|^{\gamma} \big|\big((-\Delta)^{N}f\big)(x)\big|^{2}\,d^{n}x    \no\\
&\quad\geq \Bigg[\prod\limits_{j=1}^{N-M-1}C\big(n,\gamma-4(j-1)
\big)\Bigg] A(n,\gamma-4(N-M-1))    \no \\
& \qquad \, \times \int_{\bbR^{n}}|x|^{\gamma-4(N-M)+2} \big|\big(\nabla (-\Delta)^M f\big)(x)\big|^{2}\,d^{n}x,   \\
\intertext{and} 
&\int_{\bbR^{n}}|x|^{\gamma} \big|\big(\nabla(-\Delta)^{N}f\big)(x)\big|^{2}\,d^{n}x    \no\\
&\quad\geq 4^{-1} (n+\gamma-2)^2 \Bigg[\prod\limits_{j=1}^{N-M-1}C\big(n,\gamma-2-4(j-1)
\big)\Bigg] A(n,\gamma-4(N-M)+2)    \no \\
& \qquad \, \times \int_{\bbR^{n}}|x|^{\gamma-4(N-M)} \big|\big(\nabla (-\Delta)^M f\big)(x)\big|^{2}\,d^{n}x.    
\end{align}

This concludes a brief summary of the first principal topic in this paper, the integrated higher-order, power-weighted Hardy and Hardy--Rellich-type differential identities and their naturally associated integral inequalities, to be treated in detail in Section~\ref{s3}.   

Next we briefly turn to the second main topic of this paper, the higher-order, power-weighted Machihara--Ozawa--Wadade-type differential identities and the naturally underlying integral inequalities to be discussed in depth in Section~\ref{s4}. 
 
In its basic form, the integrated version of the power-weighted Machihara--Ozawa--Wadade differential identity reads as follows,  
\begin{align}
& \int_{\bbR^{n}}|x|^{\gamma}|(-\Delta f)(x)|^{2}\,d^{n}x = \int_{\bbR^{n}}|x|^{\gamma}|(-\Delta_{R}f)(x)|^{2}\,d^{n}x \no \\
& \quad +\int_{\bbR^{n}}|x|^{\gamma}\big|r^{-2}(-\Delta_{\bbS^{n-1}}f)(x)\big|^{2}\,d^{n}x\no\\
&\quad+2^{-1}(\gamma+n-4)(n-\gamma)\int_{\bbR^{n}}|x|^{\gamma-4}|(\nabla_{\bbS^{n-1}}f)(x)|^{2}\,d^{n}x\no\\
&\quad+2\int_{\bbR^{n}}|x|^{2-n}\left|\left(\nabla_{\bbS^{n-1}}\big( \partial_r \big[|x|^{(\gamma+n-4)/2} 
f\big]\big)\right)(x)\right|^{2} d^{n}x,         \lb{1.25} 
\end{align}
where we employed the notation
\begin{equation}
(-\Delta_{R}f)(r,\theta)=-r^{1-n} \partial_r \left[r^{n-1}\partial_r f\right],\quad 
f \in C^{\infty}(\bbR^{n}\backslash \{0\}), \; (r,\theta)\in\bbR^{n}\backslash \{0\}. 
\end{equation}
Relation \eqref{1.25} naturally yields the inequality,
\begin{equation}
\int_{\bbR^{n}}|x|^{\gamma}|(-\Delta f)(x)|^{2}\,d^{n}x\geq\int_{\bbR^{n}}|x|^{\gamma}|(-\Delta_{R}f)(x)|^{2}\,d^{n}x, 
\quad \gamma \in [4-n,n].
\end{equation}

A corresponding third-order integrated version of the power-weighted Machiha-- ra--Ozawa--Wadade differential identity then is of the form,   
\begin{align}
&\int_{\bbR^{n}}|x|^{\gamma}|(\nabla(-\Delta f)(x))|^{2}\,d^{n}x\no\\
&\quad=\int_{\bbR^{n}}|x|^{\gamma}\left| (\partial_r (-\Delta_{R}f)(x))\right|^{2}\,d^{n}x+\int_{\bbR^{n}}|x|^{\gamma}\left| \big(\partial_r \big[r^{-2}(-\Delta_{\bbS^{n-1}}f)\big]\big)(x)\right|^{2}\,d^{n}x\no\\
&\qquad+\int_{\bbR^{n}}|x|^{\gamma-2}|(\nabla_{\bbS^{n-1}}(-\Delta f))(x)|^{2}\,d^{n}x\no\\
&\qquad+2^{-1}(\gamma+n-6)(n+2-\gamma)\int_{\bbR^{n}}|x|^{\gamma-6} |(\nabla_{\bbS^{n-1}}((r \partial_r -2)f))(x)|^{2}\,d^{n}x\no\\
&\qquad+2\int_{\bbR^{n}}|x|^{2-n}\left|\Big(\nabla_{\bbS^{n-1}}\left( \partial_r \left(|x|^{(\gamma+n-6)/2}\left[\left(r \partial_r -2\right)f\right]\Big)\right)\right)(x)\right|^{2}\,d^{n}x, 
\end{align}
and hence implies the inequality,
\begin{equation}
\int_{\bbR^{n}}|x|^{\gamma}|(\nabla(-\Delta f))(x)|^{2}\,d^{n}x 
\geq \int_{\bbR^{n}}|x|^{\gamma}\left|(\partial_r (-\Delta_{R}f))(x)\right|^{2}\,d^{n}x, \quad \gamma \in [6-n,n+2]. 
\end{equation}

The integrated versions of the higher even-order, power-weighted Machihara--Ozawa--Wadade-type differential identities then read as follows, 
\begin{align}
&\int_{\bbR^{n}}|x|^{\gamma}\big|\big((-\Delta)^{N}f\big)(x)\big|^{2}\,d^{n}x\no\\
&\quad=\int_{\bbR^{n}}|x|^{\gamma}\big|\big((-\Delta_{R})^{N}f\big)(x)\big|^{2}\,d^{n}x\no\\
&\qquad+\sum\limits_{j=1}^{N}\int_{\bbR^{n}}|x|^{\gamma}\left|\Big((-\Delta_{R})^{j-1}\big[r^{-2}\big(-\Delta_{\bbS^{n-1}}\big[(-\Delta)^{N-j}f\big]\big)\big]\Big)(x)\right|^{2}\,d^{n}x\no\\
&\qquad+2\sum\limits_{j=1}^{N}\int_{\bbR^{n}}|x|^{2-n}\no\\
&\qquad\quad \times\left|\Big(\nabla_{\bbS^{n-1}}\left( \partial_r \Big[|x|^{(\gamma+n-4j)/2}(D_{-1}D_{0}\ldots D_{j-2})\big((-\Delta)^{N-j}f\big)\Big]\right)\Big)(x)\right|^{2}\,d^{n}x\no\\
&\qquad+\sum\limits_{j=1}^{N}2^{-1}(\gamma+n-4j)(n-4-\gamma+4j)\no\\
&\qquad\quad \times\int_{\bbR^{n}}|x|^{\gamma-4j}\left|\big(\nabla_{\bbS^{n-1}}\left((D_{-1}D_{0}\ldots D_{j-2})\big((-\Delta)^{N-j}f\big)\right)\big)(x)\right|^{2}\,d^{n}x,    \lb{1.30} 
\end{align}
where we abbreviated   
\begin{align}
D_{-1}f &= f,   \\
D_{k}f &=-\left(r \partial_r +n-4-2k\right)\left(r \partial_r -2-2k\right)f, \; k \in \bbN_0; \; f\in C^{\infty}(\bbR^{n}\backslash \{0\}).    \no 
\end{align}
Relation \eqref{1.30} naturally implies the integrated even-order, power-weighted Machi- hara--Ozawa--Wadade-type inequalities,
\begin{equation}
\int_{\bbR^{n}}|x|^{\gamma}\big|\big((-\Delta)^{N}f\big)(x)\big|^{2}\,d^{n}x\geq\int_{\bbR^{n}}|x|^{\gamma} 
\big|\big((-\Delta_{R})^{N}f\big)(x)\big|^{2}\,d^{n}x, \quad \gamma \in [4N-n,n]. 
\end{equation}

In a similar manner, the higher odd-order, power-weighted Machihara--Ozawa--Wadade-type differential identities are of the form,  
\begin{align} 
&\int_{\bbR^{n}}|x|^{\gamma}\big|\big(\nabla\big((-\Delta)^{N}f\big)(x)\big)\big|^{2}\,d^{n}x\no\\
&\quad=\int_{\bbR^{n}}|x|^{\gamma}\left| \big(\partial_r \big[(-\Delta_{R})^{N}f\big]\big)(x)\right|^{2}\,d^{n}x 
+ \int_{\bbR^{n}}|x|^{\gamma-2}\big|\big(\nabla_{\bbS^{n-1}}\big((-\Delta)^{N}f\big)\big)(x)\big|^{2}\,d^{n}x\no\\
&\qquad+\sum\limits_{j=1}^{N}2^{-1}(\gamma-2+n-4j)\big(n-\gamma+2+4(j-1)\big)\no\\
&\qquad\quad \times\int_{\bbR^{n}}|x|^{\gamma-2-4j}\left|\big(\nabla_{\bbS^{n-1}}\left(\left(r \partial_r -2\right)E_{-1}E_{0}\ldots E_{j-2}(-\Delta)^{N-j}f\right)\big)(x)\right|^{2}\,d^{n}x\no\\
&\qquad+\sum\limits_{j=1}^{N}\int_{\bbR^{n}}|x|^{\gamma}\left| \big(\partial_r \big[(-\Delta_{R})^{j-1}\big(r^{-2}\big(-\Delta_{\bbS^{n-1}}\big[(-\Delta)^{N-j}f\big]\big)\big)\big]\big)(x)\right|^{2}\,d^{n}x\no\\
&\qquad+2\sum\limits_{j=1}^{N}\int_{\bbR^{n}}|x|^{2-n}\bigg|\bigg(\nabla_{\bbS^{n-1}}\bigg( \partial_r \bigg[|x|^{(\gamma-2+n-4j)/2}\left(r \partial_r -2\right)E_{-1}E_{0}\ldots E_{j-2}\no\\
&\qquad\quad \times(-\Delta)^{N-j}f\bigg]\bigg)\bigg)(x)\bigg|^{2}\,d^{n}x,    \lb{1.33} 
\end{align}
where, we abbreviated
\begin{align}
E_{-1} f &=f, \\
E_{k}f &=-\left(r \partial_r -4-2k\right)\left(r \partial_r +n-4-2k\right)f, \; k \in \bbN_0; \; f\in C^{\infty}(\bbR^{n}\backslash \{0\}).    \no 
\end{align}
Relation \eqref{1.33} yields the odd-order, power-weighted Machihara--Ozawa--Wadade-type inequalities 
\begin{align}
\begin{split} 
\int_{\bbR^{n}}|x|^{\gamma}\big|\big(\nabla (-\Delta)^{N}f\big)(x)\big|^{2}\,d^{n}x\geq\int_{\bbR^{n}}|x|^{\gamma}\left| \big(\partial_r \big[(-\Delta_{R})^{N}f\big]\big)(x)\right|^{2}\,d^{n}x,& \\
\gamma \in [4N+2-n,n+2].&
\end{split}  
\end{align}
 
Naturally, these results were not derived in a vacuum, in particular, there exists a considerable body of underlying literature that we will carefully reference in Sections~\ref{s3} and \ref{s4} whenever relevant. Here we notice that deriving these inequalities using integrated versions of appropriate differential identities represents the principal objective pursued in this paper, which, unlike the case of deriving inequalities per se, is relatively rarely used in the literature. 

Turning to the content of this paper, Section~\ref{s2} presents the principal notation used throughout the body of this paper; Section~\ref{s3} is devoted to integrated versions of the higher-order, power-weighted Hardy, Rellich, and Hardy--Rellich-type differential identities; and Section~\ref{s4} develops the integrated versions of the higher-order, power-weighted Machihara--Ozawa--Wadade-type differential identities.

\section{Preliminaries} \lb{s2}

In this section we introduce the principal notation employed throughout and prove some preliminary results which will be used in the remainder of this paper. Here we work in a more general context than we will need: $S$ will denote a compact Riemannian manifold in this section. But starting from Section 3, we will apply these preliminary results only to the case where $S$  is the unit sphere $\mathbb{S}^{n-1}$ of $\mathbb{R}^n$.  

\begin{notations}	\lb{n2.1}
Let $n\in\bbN$, $n\geq 2$, and $S$ be a compact $(n-1)$-dimensional Riemannian manifold.  Let $-\Delta_{S}\geq 0$ be the Laplace--Beltrami operator of $S$ and $d^{n-1}\tau$ be the volume measure on $S$.  Let $0=\nu_{1}<\nu_{2}\leq\nu_{3}\leq\ldots$ be the eigenvalues of $-\Delta_{S}$, repeatedly listed according to multiplicities, with corresponding eigenfunctions $\psi_{1}$, $\psi_{2}$, $\psi_{3},\ldots$, respectively. We also employ the abbreviations $\p_r f = (\partial f/ \partial r)$, $d_r f = (d f/dr)$, $d_x f = (d f/dx)$, etc. We also use the shorthand $\bbN_{0}=\bbN\cup\{0\}$.
\end{notations}

We shall assume that $\{\psi_{j}\}_{j=1}^{\infty}$ is an orthonormal basis of $L^{2}(S;d^{n-1}\tau)$.  Let $w\in C^{\infty}\big((0,\infty)\big)$ satisfy
\begin{align}
w(r)>0,\quad r \in (0,\infty).
	\lb{2.1}
\end{align}
Let $M=(0,\infty)\times S$, and let $d^{n}m$ be the product measure
\begin{align}
d^{n}m=w(r)\,dr\times d^{n-1}\tau
	\lb{2.2}
\end{align}
on $M$.  For $j\in\bbN$ let $L_{j}$ be the linear span of $\psi_{j}$ in $L^{2}(S;d^{n-1}\tau)$.  Then
\begin{align}
L^{2}(M;d^{n}m)=\bigoplus\limits_{j=1}^{\infty}L^{2}\big((0,\infty);w(r)\,dr\big)\otimes L_{j}.
	\lb{2.3}
\end{align}
Let $K\geq 0$ be the non-negative operator in $L^{2}(M;d^{n}m)$ associated to the closure of the quadratic form
\begin{align}
Q_{K}(f,g)=\int_{0}^{\infty}\int_{S}\ol{f(r,\cdot)}\big(-\Delta_{S}g(r,\cdot)\big)\,d^{n-1}\tau\,w(r)\,dr,\quad f,g\in C_{0}^{\infty}(M),
	\lb{2.4}
\end{align}
i.e., $K$ is the Friedrich's extension in $L^{2}(M;d^{n}m)$ of the symmetric operator defined on $C_{0}^{\infty}(M)$ by
\begin{align}
(Kf)(r,\theta)=\big(-\Delta_{S}f(r,\cdot)\big)(\theta),\quad f\in C_{0}^{\infty}(M),\;(r,\theta)\in M.
	\lb{2.5}
\end{align}
Let $\mu\in C^{\infty}\big((0,\infty)\big)$ satisfy
\begin{align}
\mu(r)>0,\quad r>0.
	\lb{2.6}
\end{align}
Let $T\geq 0$ be the non-negative operator in $L^{2}\big((0,\infty);w(r)\,dr\big)$ associated to the closure of the quadratic form
\begin{align}
Q_{T}(f,g)=\int_{0}^{\infty}\ol{f'}g'\mu w\,dr,\quad f,g\in C_{0}^{\infty}\big((0,\infty)\big),
	\lb{2.7}
\end{align}
i.e., $T$ is the Friedrich's extension in $L^{2}\big((0,\infty));w(r)\,dr\big)$ of the symmetric operator defined on $C_{0}^{\infty}\big((0,\infty)\big)$ by
\begin{align}
Tf=-w^{-1}\,\left(\mu w f'\right)',\quad f\in C_{0}^{\infty}\big((0,\infty)\big).
	\lb{2.8}
\end{align}
We also let $L\geq 0$ be the non-negative operator in $L^{2}(M;d^{n}m)$ associated to the closure of the quadratic form
\begin{align}
Q_{L}(f,g)=\int_{S}\int_{0}^{\infty}\ol{(\p_r f)} (\p_r  g) \mu w\,dr\,d^{n-1}\tau,\quad f,g\in C_{0}^{\infty}(M),
	\lb{2.9}
\end{align}
i.e., $L$ is the Friedrich's extension in $L^{2}(M;d^{n}m)$ of the symmetric operator defined on $C_{0}^{\infty}(M)$ by
\begin{align}
Lf=-w^{-1}\, \left(\p_r \left(\mu w (\p_r f)\right)\right),\quad f\in C_{0}^{\infty}(M).
	\lb{2.10}
\end{align}

\begin{eass}	\lb{eass2.2}
Suppose
\begin{align}
\nu_{j}<\nu_{j+1}=\ldots=\nu_{j+k}<\nu_{j+k+1}
	\lb{2.11}
\end{align}
for some $j,k\in\bbN$, i.e., $\nu_{j+1}$ has multiplicity $k$.  Let $\calL$ be the eigenspace of $\nu_{j+1}$, i.e., $\calL$ is the linear span of $\{\psi_{j+1},\ldots,\psi_{j+k}\}$, in particular $\calL$ is a $k$-dimensional subspace of $L^{2}(S;d^{n-1}\tau)$.  Since $-\Delta_{S}g$ is real-valued for all real-valued $g\in C^{\infty}(S)$, the set $\{\Re(\psi_{j+\beta}),\Im(\psi_{j+\beta})\}_{\beta=1}^{k}$ consists of $2k$ eigenfunctions of $\nu_{j+1}$ that spans $\calL$.  Thus there exists a subset $\{\wti{\psi}_{j+1},\ldots,\wti{\psi}_{j+k}\}$ of $\{\Re(\psi_{j+\beta}),\Im(\psi_{j+\beta})\}_{\beta=1}^{k}$ which is a basis of $\calL$.  Applying the Gram--Schmidt process to $\{\wti{\psi}_{j+1},\ldots,\wti{\psi}_{j+k}\}$ we obtain an orthonormal basis $\{\hat{\psi}_{j+1},\ldots,\hat{\psi}_{j+k}\}$ of $\calL$.  Since each $\wti{\psi}_{j+\beta}$, $\beta=1,\ldots,k$, is real-valued, an examination of the Gram--Schmidt process shows that each $\hat{\psi}_{j+\beta}$, $\beta=1,\ldots,k$, is also real-valued.  Thus, for the rest of this paper, we will assume without loss of generality that all the eigenfunctions $\psi_{1},\,\psi_{2},\,\psi_{3},\ldots$ are real-valued.
\hfill$\diamond$
\end{eass}

For $f\in C_{0}^{\infty}(M)$, $j\in\bbN$, and $r>0$ we let
\begin{align}
F_{f,j}(r)=\left<\psi_{j},f(r,\cdot)\right>_{L^{2}(S;d^{n-1}\tau)}=\int_{S}\psi_{j}(\theta)f(r,\theta)\,d^{n-1}\tau(\theta).
	\lb{2.12}
\end{align}
In particular, if $f\in C_{0}^{\infty}(M)$ is real-valued, then $F_{f,j}(r)\in\bbR$ for all $j\in\bbN$ and $r>0$.
\begin{lemma}	\lb{l2.3}
Let $f\in C_{0}^{\infty}(M)$ and $j\in\bbN$.  Then
\begin{align}
F_{\partial_r f,j}(r)=F_{f,j}'(r),\quad r>0.
	\lb{2.13}
\end{align}
In particular, $F_{f,j}\in C^{\infty}\big((0,\infty)\big)$.
\end{lemma}
\begin{proof}
It suffices to prove \eqref{2.13} for real-valued $f\in C_{0}^{\infty}(M)$.  For such an $f$, since $\partial_r f\in C_{0}^{\infty}(M)$, by dominated convergence:
\begin{align}
&\underset{h\to 0}\lim\,h^{-1}\big[F_{f,j}(r+h)-F_{f,j}(r)\big]\no\\[2mm]
&\quad=\underset{h\to 0}\lim\,\int_{S}h^{-1}\big[f(r+h,\theta)-f(r,\theta)\big]\psi_{j}(\theta)d^{n-1}\tau(\theta)\no\\[2mm]
&\quad=\underset{h\to 0}\lim\,\int_{S} (\partial_r f) (r+\eta(\theta)h,\theta)\psi_{j}(\theta)\,d^{n-1}\tau(\theta)\no\\[2mm]
&\quad=\int_{S} (\partial_r f) (r,\theta)\psi_{j}(\theta)\,d^{n-1}\tau(\theta)\no\\[2mm]
&\quad=F_{\partial_r f,j}(\theta),\quad 0\leq\eta(\theta)\leq 1.
	\lb{2.14}
\end{align}
\end{proof}

\begin{lemma}	\lb{l2.4}
Let $f\in C_{0}^{\infty}(M)$ and $p\in C^{\infty}\big((0,\infty)\big)$.  Then, for all $j\in\bbN$ and $r>0$, one has
\begin{align}
F_{pf,j}(r)=p(r)F_{f,j}(r),
	\lb{2.15}
\end{align}
and
\begin{align}
F_{Kf,j}(r)=\nu_{j}F_{f,j}(r).
	\lb{2.16}
\end{align}
\end{lemma}
\begin{proof}
This lemma follows from
\begin{align}
F_{pf,j}(r)&=\int_{S}\psi_{j}(\theta)p(r)f(r,\theta)\,d^{n-1}\tau(\theta)=p(r)\int_{S}\psi_{j}(\theta)f(r,\theta)\,d^{n-1}\tau(\theta)\no\\[2mm]
&=p(r)F_{f,j}(r)
	\lb{2.17}
\end{align}
and
\begin{align}
F_{Kf,j}(r)&=\int_{S}\psi_{j}(\theta)(Kf)(r,\theta)\,d^{n-1}\tau(\theta)=\int_{S}\psi_{j}(\theta)\big(-\Delta_{S}f(r,\cdot)\big)(\theta)\,d^{n-1}\tau(\theta)\no\\[2mm]
&=\int_{S}(-\Delta_{S}\psi_{j})(\theta)f(r,\theta)\,d^{n-1}\tau(\theta)=\int_{S}\nu_{j}\psi_{j}(\theta)f(r,\theta)\,d^{n-1}\tau(\theta)\no\\[2mm]
&=\nu_{j}\int_{S}\psi_{j}(\theta)f(r,\theta)\,d^{n-1}\tau(\theta)=\nu_{j}F_{f,j}(r).
	\lb{2.18}
\end{align}
\end{proof}

\begin{lemma}	\lb{l2.5}
Let $f\in C_{0}^{\infty}(M)$.  Then
\begin{align}
f=\sum\limits_{j=1}^{\infty}F_{f,j}\psi_{j}\quad\text{in }L^{2}(M;d^{n}m).
	\lb{2.19}
\end{align}
\end{lemma}
\begin{proof}
Since $\{\psi_{j}\}_{j=1}^{\infty}$ is an orthonormal basis of $L^{2}(S;d^{n-1}\tau)$, for all $r>0$ and $N\in\bbN$, we have
\begin{align}
\Bigg\| f(r,\cdot)-\sum\limits_{j=1}^{N}F_{f,j}(r)\psi_{j}\Bigg\|_{L^{2}(S;d^{n-1}\tau)}^{2}\leq||f(r,\cdot)||_{L^{2}(S;d^{n-1}\tau)}^{2}
	\lb{2.20}
\end{align}
and
\begin{align}
\underset{N\to\infty}\lim\,\Bigg\|f(r,\cdot)-\sum\limits_{j=1}^{N}F_{f,j}(r)\psi_{j}\Bigg\|_{L^{2}(S;d^{n-1}\tau)}^{2}=0.
	\lb{2.21}
\end{align}
Choose $a,b>0$ with $a<b$ such that
\begin{align}
\supp(f)\subseteq\{(r,\theta)\in M:a\leq r\leq b\}.
	\lb{2.22}
\end{align}
Then, by dominated convergence,
\begin{align}
&\underset{N\to\infty}\lim\, \Bigg\|f-\sum\limits_{j=1}^{N}F_{f,j}\psi_{j}\Bigg\|_{L^{2}(M;d^{n}m)}^{2}\no\\
&\quad=\underset{N\to\infty}\lim\,\int_{a}^{b}\int_{S}\Bigg|f(r,\theta)-\sum\limits_{j=1}^{N}F_{f,j}(r)\psi_{j}(\theta)\Bigg|^{2}\,d^{n-1}\tau(\theta)\,w(r)\,dr=0.
	\lb{2.23}
\end{align}
\end{proof}

\begin{corollary}	\lb{c2.6}
Let $f\in C_{0}^{\infty}(M)$.  We have \\[1mm] 
$(i)$ \,\,\, $Kf = \sum\limits_{j=1}^{\infty}\nu_{j}F_{f,j}\psi_{j}$ in $L^{2}(M;d^{n}m)$. \\[1mm] 
$(ii)$ \, Let $p_{1},\ldots,p_{\alpha}\in C^{\infty}\big((0,\infty)\big)$ and $\beta\in\bbN_{0}$. Then for all $j\in\bbN$,
	\begin{align}
	F_{p_{1} \partial_r p_{2} \partial_r \ldots p_{\alpha-1} \partial_r p_{\alpha}K^{\beta}f,j}=\nu_{j}^{\beta}\left(p_{1}d_rp_{2}d_r\ldots p_{\alpha-1}d_rp_{\alpha}F_{f,j}\right).
		\lb{2.24}
	\end{align}
	Hence,
\begin{align}
\begin{split}
	&p_{1}\partial_r p_{2} \partial_r \ldots p_{\alpha-1} \partial_r p_{\alpha}K^{\beta}f    \\
	&\quad =\sum\limits_{j=1}^{\infty}\nu_{j}^{\beta}\left(p_{1}d_rp_{2}d_r\ldots p_{\alpha-1}d_rp_{\alpha}F_{f,j}\right)\psi_{j}\quad\text{in }L^{2}(M;d^{n}m).      \lb{2.25}
\end{split}
\end{align}
$(iii)$ Let $\eta\in C^{\infty}\big((0,\infty)\big)$ and $N\in\bbN$.  Then for all $f\in C_{0}^{\infty}(M)$, we have
\begin{align}
\begin{split} 
	&\left[-w^{-1}\, \partial_r \left(\mu w \partial_r\right)+\eta K\right]^{N}f   \\
	&\quad=\sum\limits_{j=1}^{\infty}\left[-w^{-1}\,\partial_r\left(\mu w \partial_r\right)+\eta K\right]^{N}(F_{f,j}\psi_{j})\quad\text{in }L^{2}(M;d^{n}m).     \lb{2.26}
\end{split}
\end{align}
\end{corollary}
\begin{proof}
By \eqref{2.16} and \eqref{2.19} we have, for all $f\in C_{0}^{\infty}(M)$,
\begin{align}
Kf=\sum\limits_{j=1}^{\infty}F_{Kf,j}\psi_{j}=\sum\limits_{j=1}^{\infty}\nu_{j}F_{f,j}\psi_{j}\quad\text{in }L^{2}(M;d^{n}m)
	\lb{2.27}
\end{align}
which proves i).  Repeatedly applying \eqref{2.13}, \eqref{2.15}, and \eqref{2.16} we get, for all $j\in\bbN$,
\begin{align}
& F_{Kf,j}=\nu_{j}F_{f,j},\quad F_{K^{2}f,j}=F_{K(Kf),j}=\nu_{j}F_{Kf,j}=\nu_{j}^{2}K_{f,j},\, \ldots, \, F_{K^{\beta}f,j} = \nu_j^{\beta} F_{f,j},    \no \\ 
& F_{p_{\alpha}K^{\beta}f,j}=p_{\alpha}F_{K^{\beta}f,j}=\nu_{j}^{\beta}p_{\alpha}F_{f,j},    \no\\
& F_{ \partial_r p_{\alpha}K^{\beta}f,j}=d_rF_{p_{\alpha}K^{\beta}f,j}=\nu_{j}^{\beta}\,d_rp_{\alpha}F_{f,j}, 
  \lb{2.28} \\
& F_{p_{\alpha-1} \partial_r p_{\alpha}K^{\beta}f,j}=p_{\alpha-1}F_{ \partial_r p_{\alpha}K^{\beta}f,j}=\nu_{j}^{\beta}p_{\alpha-1}d_rp_{\alpha}F_{f,j}, \ldots,\no\\
& F_{p_{1} \partial_r p_{2} \partial_r \ldots p_{\alpha-1} \partial_r p_{\alpha}K^{\beta}f,j}=\nu_{j}^{\beta}\left(p_{1}d_rp_{2}d_r\ldots p_{\alpha-1}d_rp_{\alpha}F_{f,j}\right),   \no
\end{align}
which gives \eqref{2.24}.  To prove iii) one expands
\begin{align}
\left[-w^{-1}\, \partial_r \left(\mu w \partial_r \right)+\eta K\right]^{N}f,\quad f\in C_{0}^{\infty}(M)
	\lb{2.29}
\end{align}
into a finite sum of terms of the form $p_{1} \partial_r p_{2} \partial_r \ldots p_{\alpha-1} \partial_r p_{\alpha}K^{\beta}f$, where $\beta\in\bbN_{0}$ and $p_{1},\ldots,p_{\alpha}\in C^{\infty}\big((0,\infty)\big)$, i.e., denoting the finite sum by $\sum\limits_{m}$, we apply \eqref{2.19}, \eqref{2.24}, and \eqref{2.25} to get
\begin{align}
&\left[-w^{-1}\, \partial_r \left(\mu w\, \partial_r \right)+\eta K\right]^{N}f\no\\
&\quad =\sum\limits_{m}p_{1,m} \partial_r p_{2,m} \partial_r \ldots p_{\alpha(m)-1,m} \partial_rp_{\alpha(m),m}K^{\beta(m)}f\no\\
& \quad =\sum\limits_{m}\sum\limits_{j=1}^{\infty}F_{p_{1,m} \partial_rp_{2,m} \partial_r\ldots p_{\alpha(m)-1,m} \partial_r p_{\alpha(m),m}K^{\beta(m)}f,j}\psi_{j}\no\\
& \quad =\sum\limits_{m}\sum\limits_{j=1}^{\infty}\nu_{j}^{\beta(m)}\left(p_{1,m}d_rp_{2,m}d_r\ldots p_{\alpha(m)-1,m}d_rp_{\alpha(m),m}F_{f,j}\right)\psi_{j}\no\\
&\quad =\sum\limits_{j=1}^{\infty}\sum\limits_{m}\nu_{j}^{\beta(m)}\left(p_{1,m}d_rp_{2,m}d_r\ldots p_{\alpha(m)-1,m}d_rp_{\alpha(m),m}F_{f,j}\right)\psi_{j}\no\\
&\quad =\sum\limits_{j=1}^{\infty}\sum\limits_{m}p_{1,m} \partial_r p_{2,m} \partial_r \ldots p_{\alpha(m)-1,m} \partial_r p_{\alpha(m),m}K^{\beta(m)}(F_{f,j}\psi_{j})\no\\
&\quad =\sum\limits_{j=1}^{\infty}\left[-w^{-1}\, \partial_r \left(\mu w\, \partial_r\right)+\eta K\right]^{N}(F_{f,j}\psi_{j}).
	\lb{2.30}
\end{align}
\end{proof}

\begin{notations}	\lb{n2.7}
For $n\in\bbN$, $n\geq 2$, let $\bbS^{n-1}$ denote the $(n-1)$-dimensional unit sphere in $\bbR^{n}$.  Then $-\Delta_{\bbS^{n-1}}\geq 0$ has eigenvalues
\begin{equation}
\lambda_{j}=j(j+n-2),\quad j\in\bbN_{0},
	\lb{2.31}
\end{equation}
each $\lambda_{j}$ has multiplicity
\begin{align}
m(\lambda_{j})=(2j+n-2)(j+n-2)^{-1}\binom{j+n-2}{n-2}.
	\lb{2.32}
\end{align}
Let $\varphi_{j,\ell}$, $j\in\bbN_{0}$ and $1\leq\ell\leq m(\lambda_{j})$, be an eigenfunction associated to $\lambda_{j}$ such that $\{\varphi_{j,\ell}:j\in\bbN_{0},\,1\leq\ell\leq m(\lambda_{j})\}$ is an orthonormal basis of $L^{2}(\bbS^{n-1};d^{n-1}\omega)$, where $d^{n-1}\omega$ denotes the usual volume measure on $\bbS^{n-1}$.
\end{notations}

By Explanation and Assumptions~\ref{eass2.2} we will assume that $\varphi_{j,\ell}$ is real-valued for all $j\in\bbN_{0}$ and $1\leq\ell\leq m(\lambda_{j})$.  In Sections~\ref{s3} and \ref{s4} we will apply the results in this preliminary chapter to the case when $S=\bbS^{n-1}$ so that $\{\psi_{j}\}_{j=1}^{\infty}=\{\varphi_{j,\ell}\}_{j\in\bbN_{0},\,1\leq\ell\leq m(\lambda_{j})}$ and $d^{n-1}\tau=d^{n-1}\omega$, (and therefore $F_{f, j}$ with $j\in\bbN$ would
become $F_{f, j, \ell}$ with $j\in\bbN_{0}$ and $\ell\in\{1,2,\ldots,m(\lambda_{j})\}$).

\section{Integrated Versions of the Higher-Order, Power-Weighted Hardy, Rellich, and Hardy--Rellich-Type Differential Identities}	\lb{s3}

In this section we present our first set of one-dimensional differential identities (Lemma~\ref{l3.1}, Theorems~\ref{t3.6} and \ref{t3.11}). We then show that multi-dimensional integral identities of Hardy, Rellich, and Hardy--Rellich types, and their higher-order analogues, are consequences of these differential identities (see Theorems~\ref{t3.3}, \ref{t3.7}, \ref{t3.12}, \ref{t3.17}, and \ref{t3.19}). The well-known Hardy, Rellich and Hardy--Rellich integral inequalities, and their higher-order analogues, then follow in Corollaries~\ref{c3.4a}, \ref{c3.8}, \ref{c3.14}, \ref{c3.21}, and \ref{c3.24}. 

\begin{lemma}	\lb{l3.1}
Let $\gamma\in\bbR$ and $f\in C^{\infty}\big((0,\infty)\big)$ real-valued. Then 
\begin{align}
\begin{split} 
x^{\gamma}|f'(x)|^{2}&=4^{-1}(1-\gamma)^{2}x^{\gamma-2}f(x)^{2}+x\left[d_x\big(x^{(\gamma-1)/2}f(x)\big)\right]^{2}    \\
&\quad+d_x\left(2^{-1}(1-\gamma)\big[x^{(\gamma-1)/2}f(x)\big]^{2}\right),\quad x>0.    \lb{3.1} 
\end{split} 
\end{align}
\end{lemma}
\begin{proof}
We have, for $x>0$,
\begin{align}
x^{\gamma}|f'(x)|^{2}&=x^{\gamma}\left|x^{(1-\gamma)/2}d_x\big(x^{(\gamma-1)/2}f(x)\big)+2^{-1}(1-\gamma)x^{-1}f(x)\right|^{2}\no\\
&=x\left[d_x\big(x^{(\gamma-1)/2}f(x)\big)\right]^{2}+4^{-1}(1-\gamma)^{2}x^{\gamma-2}|f(x)|^{2}\no\\
&\quad+(1-\gamma)x^{(\gamma-1)/2}f(x)d_x\big(x^{(\gamma-1)/2}f(x)\big)\no\\
&=x\left[d_x\big(x^{(\gamma-1)/2}f(x)\big)\right]^{2}+4^{-1}(1-\gamma)^{2}x^{\gamma-2}|f(x)|^{2}\no\\
&\quad+d_x\left(2^{-1}(1-\gamma)\big[x^{(\gamma-1)/2}f(x)\big]^{2}\right)
	\lb{3.2}
\end{align}
\end{proof}

\begin{corollary}	\lb{c3.2}
Let $\gamma\in\bbR$ and $f\in C_{0}^{\infty}\big((0,\infty)\big)$.  Then
\begin{align}
\begin{split}
&\int_{0}^{\infty}x^{\gamma}|f'(x)|^{2}\,dx     \\
&\quad=4^{-1}(1-\gamma)^{2}\int_{0}^{\infty}x^{\gamma-2}|f(x)|^{2}\,dx+\int_{0}^{\infty}x\left|d_x\big(x^{(\gamma-1)/2}f(x)\big)\right|^{2}\,dx.    \lb{3.3}
\end{split}
\end{align}
\end{corollary}
\begin{proof}
It suffices to prove \eqref{3.3} only for real-valued $f\in C_{0}^{\infty}\big((0,\infty)\big)$.  But for real-valued $f$ we can apply Lemma~\ref{l3.1} to obtain \eqref{3.3}.
\end{proof}

This leads to the following power-weighted Hardy differential identity in its integrated form:

\begin{theorem} [Integrated power-weighted Hardy differential identity] \lb{t3.3}
Let $n\in\bbN$, $n\geq 2$, $\gamma\in\bbR$, and $f\in C_{0}^{\infty}(\bbR^{n}\backslash \{0\})$.  Then
\begin{align}
&\int_{\bbR^{n}}|x|^{\gamma} \big|\big(\nabla f\big)(x)\big|^{2}\,d^{n}x\no\\
&\quad=4^{-1}(n+\gamma-2)^{2}\int_{\bbR^{n}}|x|^{\gamma-2}|f(x)|^{2}\,d^{n}x    \no \\
& \qquad +\int_{\bbR^{n}}|x|^{2-n}\left|\partial_r \big(|x|^{(n+\gamma-2)/2}f\big)(x)\right|^{2}\,d^{n}x 
+ \int_{\bbR^{n}}|x|^{\gamma-2}|(\nabla_{\bbS^{n-1}}f)(x)|^{2}\,d^{n}x     \no \\
&\quad=4^{-1}(n+\gamma-2)^{2}\int_{\bbR^{n}}|x|^{\gamma-2}|f(x)|^{2}\,d^{n}x   \no \\
&\qquad +\int_{\bbR^{n}}|x|^{2-n} 
\left|\big(\nabla\big(|x|^{(n+\gamma-2)/2}f\big)(x)\big)\right|^{2}\,d^{n}x.     \lb{3.4}
\end{align} 
\end{theorem}
\begin{proof}
We recall that for $f\in C_{0}^{\infty}(\bbR^{n}\backslash \{0\})$ we have, for all $x=(r,\theta)\in\bbR^{n}\backslash \{0\}$,
\begin{equation}
|(\nabla f)(x)|^{2}=\left|\left(\partial_r f\right)(r,\theta)\right|^{2}+r^{-2}|(\nabla_{\bbS^{n-1}}f(r,\cdot))(\theta)|^{2}.
	\lb{3.5}
\end{equation}
It suffices to prove \eqref{3.4} for real-valued $f\in C_{0}^{\infty}(\bbR^{n}\backslash \{0\})$.  For such $f$ we have
\begin{align}
&\int_{\bbR^{n}}|x|^{\gamma}|\nabla f|^{2}\,d^{n}x\no\\
&\quad=\int_{\bbS^{n-1}}\int_{0}^{\infty}r^{\gamma+n-1}\left|\left(\partial_r f\right)(r,\theta)\right|^{2}\,dr\,d^{n-1}\omega(\theta)\no\\
&\qquad+\int_{\bbS^{n-1}}\int_{0}^{\infty}r^{\gamma+n-3}|(\nabla_{\bbS^{n-1}}f(r,\cdot))(\theta)|^{2}\,dr\,d^{n-1}\omega(\theta)\no\\
&\quad=4^{-1}(\gamma+n-2)^{2}\int_{\bbS^{n-1}}\int_{0}^{\infty}r^{\gamma+n-3}|f(r,\theta)|^{2}\,dr\,d^{n-1}\omega(\theta)\no\\
&\qquad+\int_{\bbS^{n-1}}\int_{0}^{\infty}r\left|\partial_r\big(r^{(\gamma+n-2)/2}f\big)\right|^{2}\,dr\,d^{n-1}\omega(\theta)\no\\
&\qquad+\int_{\bbS^{n-1}}\int_{0}^{\infty}r^{\gamma+n-3}|(\nabla_{\bbS^{n-1}}f(r,\cdot))(\theta)|^{2}\,dr\,d^{n-1}\omega(\theta)\no\\
&\quad=4(\gamma+n-2)^{2}\int_{\bbR^{n}}|x|^{\gamma-2}|f(x)|^{2}\,d^{n}x+\int_{\bbR^{n}}|x|^{2-n}\left|\partial_r\big(|x|^{(\gamma+n-2)/2}f\big)\right|^{2}\,d^{n}x\no\\
&\qquad+\int_{\bbR^{n}}|x|^{\gamma-2}|(\nabla_{\bbS^{n-1}}f)|^{2}\,d^{n}x,
	\lb{3.6}
\end{align}
which gives the first equality of \eqref{3.4}.  The second equality of \eqref{3.4} follows by an application of \eqref{3.5}.
\end{proof}

\begin{remark}	\lb{r3.4}
If $\gamma=0$, the second equality of \eqref{3.4} appeared as eq.~(1.6) in \cite{Be12}.
\hfill$\diamond$
\end{remark}

This naturally yields the power-weighted Hardy inequality:

\begin{corollary}[Power-weighted Hardy inequality]	\lb{c3.4a}
Let $n\in\bbN$, $n\geq 2$, $\gamma\in\bbR$, and $f\in C_{0}^{\infty}(\bbR^{n}\backslash \{0\})$.  Then
\begin{align}
&\int_{\bbR^{n}}|x|^{\gamma}|(\nabla f)(x)|^{2}\,d^{n}x \geq 4^{-1}(n+\gamma-2)^{2}\int_{\bbR^{n}}|x|^{\gamma-2}|f(x)|^{2}\,d^{n}x.     
\end{align}
\end{corollary}

\begin{remark}	\lb{r3.4b}
As the literature on the multi-dimensional power-weighted Hardy inequality is enormous (not to mention the unweighted case $\gamma = 0$), we just refer to a few monographs in this context, see, for instance, \cite{ABG87}, \cite[Chs.~1--5]{BEL15}, \cite[p.~350--352]{EE18}, \cite[Parts~1--3]{GM13}, \cite[Ch.~6]{KLV21}, \cite[Chs.~3--10]{KMP07},  \cite[Chs.~2--6]{KR22},  \cite[Sects.~1.3, 2.7]{Ma11}, \cite[Chs.~1--3]{OK90}, and \cite[Ch.~2]{RS19}. 
\hfill$\diamond$
\end{remark}

Next, we turn to Rellich-type inequalities. 

\begin{lemma}	\lb{l3.5}
Let $n\in\bbN$, $n\geq 2$, $\gamma\in\bbR$, and $f\in C^{\infty}\big((0,\infty)\big)$ be real-valued.  Then, for all $r>0$,
\begin{align}
r^{\gamma+n-3}f''(r)f(r)&=2^{-1}(\gamma+n-3)(\gamma+n-4)r^{\gamma+n-5}f(r)^{2}-r^{\gamma+n-3}\big(f'(r)\big)^{2}\no\\
&\quad+d_r\Big(2^{-1}r^{\gamma+n-3}(f^{2})'-2^{-1}(\gamma+n-3)r^{\gamma+n-4}f^{2}\Big),
	\lb{3.7}\\
r^{\gamma+n-2}f''f'&=-2^{-1}(\gamma+n-2)r^{\gamma+n-3}(f')^{2}+d_r\Big(2^{-1}r^{\gamma+n-2}(f')^{2}\Big),
	\lb{3.8}\\
r^{\gamma+n-4}f'f&=-2^{-1}(\gamma+n-4)r^{\gamma+n-5}f^{2}+d_r\big(2^{-1}r^{\gamma+n-4}f^{2}\big).
	\lb{3.9}
\end{align}
\end{lemma}
\begin{proof}
By the product rule, we have
\begin{align}
r^{\gamma+n-3}f''f&=d_r\big(f'[r^{\gamma+n-3}f]\big)-f'\big[(\gamma+n-3)r^{\gamma+n-4}f+r^{\gamma+n-3}f'\big]\no\\
&=d_r\big(r^{\gamma+n-3}f'f\big)-(\gamma+n-3)r^{\gamma+n-4}f'f-r^{\gamma+n-3}(f')^{2}  \no \\
&=d_r\big(2^{-1}r^{\gamma+n-3}(f^{2})'\big)-2^{-1}(\gamma+n-3)r^{\gamma+n-4}(f^{2})'-r^{\gamma+n-3}(f')^{2}\no\\
&=d_r\big(2^{-1}r^{\gamma+n-3}(f^{2})'\big)-\bigg(d_r\big(f^{2}\big[2^{-1}(\gamma+n-3)r^{\gamma+n-4}\big]\big)\no\\
&\quad-2^{-1}(\gamma+n-3)(\gamma+n-4)r^{\gamma+n-5}f^{2}\bigg)-r^{\gamma+n-3}(f')^{2}\no\\
&=2^{-1}(\gamma+n-3)(\gamma+n-4)r^{\gamma+n-5}f^{2}-r^{\gamma+n-3}(f')^{2}\no\\
&\quad+d_r\big(2^{-1}r^{\gamma+n-3}(f^{2})'-2^{-1}(\gamma+n-3)r^{\gamma+n-4}f^{2}\big)
	\lb{3.10}
\end{align}
which gives \eqref{3.7}.  Both \eqref{3.8} and \eqref{3.9} follow by a direct application of the product rule.
\end{proof}

\begin{theorem}	\lb{t3.6}
Let $n\in\bbN$, $n\geq 2$, $\gamma\in\bbR$, $\lambda\geq 0$, and $f\in C^{\infty}\big((0,\infty)\big)$. Then 
\begin{align}
&r^{\gamma+n-1}\left|-r^{1-n}d_r\left(r^{n-1}d_r f\right)+\lambda r^{-2}f\right|^{2}\no\\
&\quad=|\lambda+C_{n,\gamma}|^{2}r^{\gamma+n-5}|f|^{2}+\big[2\lambda+4^{-1}(\gamma-n)^{2}\big]r\left|d_r\left(r^{(\gamma+n-4)/2}f\right)\right|^{2}\no\\
&\qquad+r\left|d_r\left(r^{(\gamma+n-2)/2}f'\right)\right|^{2}+d_r\Big(\big[\lambda(2-n)-2^{-1}(n-\gamma)C_{n,\gamma}\big]r^{\gamma+n-4}|f|^{2} \no\\
&\qquad+2^{-1}(n-\gamma)r^{\gamma+n-2}|f'|^{2}-\lambda r^{\gamma+n-3}\big(|f|^{2}\big)'\Big),
	\lb{3.11}
\end{align}
where, for $n\in\bbN$, $n\geq 2$, and $\gamma\in\bbR$, we write
\begin{equation}
C_{n,\gamma}=4^{-1}\big[(n-2)^{2}-(\gamma-2)^{2}\big].
	\lb{3.12}
\end{equation}
\end{theorem}
\begin{proof}
It suffices to prove \eqref{3.11} for real-valued $f\in C^{\infty}\big((0,\infty)\big)$.  For such an $f$ we have, by 
Lemma~\ref{l3.5}, 
\begin{align}
&r^{\gamma+n-1}\left[-r^{1-n}d_r\left(r^{n-1}d_r f\right)+\lambda r^{-2}f\right]^{2}\no\\
&\quad=r^{\gamma+n-1}\big[-f''-(n-1)r^{-1}f'+\lambda r^{-2}f\big]^{2}\no\\
&\quad=r^{\gamma+n-1}\big[(f'')^{2}+2(n-1)r^{-1}f''f'-2\lambda r^{-2}f''f+(n-1)^{2}r^{-2}(f')^{2}\no\\
&\qquad-2\lambda(n-1)r^{-3}f'f+\lambda^{2}r^{-4}f^{2}\big]\no\\
&\quad=r^{\gamma+n-1}(f'')^{2}+2(n-1)r^{\gamma+n-2}f''f'-2\lambda r^{\gamma+n-3}f''f+(n-1)^{2}r^{\gamma+n-3}(f')^{2}\no\\
&\qquad-2\lambda(n-1)r^{\gamma+n-4}f'f+\lambda^{2}r^{\gamma+n-5}f^{2}\no\\
&\quad=r^{\gamma+n-1}(f'')^{2}+2(n-1)d_r\big(2^{-1}r^{\gamma+n-2}(f')^{2}\big)\no\\
&\qquad-(n-1)(\gamma+n-2)r^{\gamma+n-3}(f')^{2}\no\\
&\qquad-2\lambda d_r\big(2^{-1}r^{\gamma+n-3}(f^{2})'-2^{-1}(\gamma+n-3)r^{\gamma+n-4}f^{2}\big)\no\\
&\qquad-\lambda(\gamma+n-3)(\gamma+n-4)r^{\gamma+n-5}f^{2}+2\lambda r^{\gamma+n-3}(f')^{2}+(n-1)^{2}r^{\gamma+n-3}(f')^{2}\no\\
&\qquad-2\lambda (n-1)d_r\big(2^{-1}r^{\gamma+n-4}f^{2}\big)+\lambda(n-1)(\gamma+n-4)r^{\gamma+n-5}f^{2}\no\\
&\qquad+\lambda^{2}r^{\gamma+n-5}f^{2}\no\\
&\quad=d_r\big(-\lambda r^{\gamma+n-3}(f^{2})'+\lambda(\gamma+n-3)r^{\gamma+n-4}f^{2}-\lambda(n-1)r^{\gamma+n-4}f^{2}\no\\
&\qquad+(n-1)r^{\gamma+n-2}(f')^{2}\big)+r^{\gamma+n-1}(f'')^{2}+\big(-(n-1)(\gamma+n-2)r^{\gamma+n-3}(f')^{2}\no\\
&\qquad+2\lambda r^{\gamma+n-3}(f')^{2}+(n-1)^{2}r^{\gamma+n-3}(f')^{2}\big)\no\\
&\qquad+\big(-\lambda(\gamma+n-3)(\gamma+n-4)r^{\gamma+n-5}f^{2}\no\\
&\qquad+\lambda(n-1)(\gamma+n-4)r^{\gamma+n-5}f^{2}+\lambda^{2}r^{\gamma+n-5}f^{2}\big)\no\\
&\quad=d_r\big(\lambda(\gamma-2)r^{\gamma+n-4}f^{2}+(n-1)r^{\gamma+n-2}(f')^{2}-\lambda r^{\gamma+n-3}(f^{2})'\big)+r^{\gamma+n-1}(f'')^{2}\no\\
&\qquad+\big(2\lambda+(n-1)(1-\gamma)\big)r^{\gamma+n-3}(f')^{2}+\big(\lambda^{2}+\lambda(2-\gamma)(\gamma+n-4)\big)r^{\gamma+n-5}f^{2}\no\\
&\quad=d_r\big[\lambda(\gamma-2)r^{\gamma+n-4}f^{2}+(n-1)r^{\gamma+n-2}(f')^{2}-\lambda r^{\gamma+n-3}(f^{2})'\big]\no\\
&\qquad+4^{-1}(\gamma+n-2)^{2}r^{\gamma+n-3}(f')^{2}+r\left|d_r\big(r^{(\gamma+n-2)/2}f'\big)\right|^{2}\no\\
&\qquad+d_r\big(2^{-1}(2-\gamma-n)\big|r^{(\gamma+n-2)/2}f'\big|^{2}\big)+\big[2\lambda+(n-1)(1-\gamma)\big]\no\\
&\qquad\quad \times\Bigg[4^{-1}(\gamma+n-4)^{2}r^{\gamma+n-5}f^{2}+r\left|d_r\big(r^{(\gamma+n-4)/2}f\big)\right|^{2}\no\\
&\qquad+d_r\big(2^{-1}(4-\gamma-n)\big|r^{(\gamma+n-4)/2}f\big|^{2}\big)\Bigg]\no\\
&\qquad+\big[\lambda^{2}+\lambda(2-\gamma)(\gamma+n-4)\big]r^{\gamma+n-5}f^{2} \no\\
&\quad=d_r\Big(\big[\lambda(\gamma-2)+2^{-1}\big(2\lambda+(n-1)(1-\gamma)\big)(4-\gamma-n)\big]r^{\gamma+n-4}f^{2}\no\\
&\qquad+2^{-1}(n-\gamma)r^{\gamma+n-2}(f')^{2}-\lambda r^{\gamma+n-3}(f^{2})'\Big)\no\\
&\qquad+4^{-1}(\gamma+n-2)^{2}\Bigg(4^{-1}(\gamma+n-4)^{2}r^{\gamma+n-5}f^{2}+r\Bigg[d_r\big(r^{(\gamma+n-4)/2}f\big)\Bigg]^{2}\no\\
&\qquad+d_r\big(2^{-1}(4-\gamma-n)\big|r^{(\gamma+n-4)/2}f\big|^{2}\big)\Bigg)+r\left|d_r\big(r^{(\gamma+n-2)/2}f'\big)\right|^{2}\no\\
&\qquad+\Big(4^{-1}\big[2\lambda+(n-1)(1-\gamma)\big](\gamma+n-4)^{2}+\lambda^{2}+\lambda(2-\gamma)(\gamma+n-4)\Big)\no\\
&\qquad\quad \times r^{\gamma+n-5}f^{2}+\big[2\lambda+(n-1)(1-\gamma)\big]r\left|d_r\big(r^{(\gamma+n-4)/2}f\big)\right|^{2}  \no\\
&\quad=d_r\Bigg[\big[\lambda(\gamma-2)+2^{-1}\big(2\lambda+(n-1)(1-\gamma)\big)(4-\gamma-n)\no\\
&\qquad+8^{-1}(\gamma+n-2)^{2}(4-\gamma-n)\big]r^{\gamma+n-4}f^{2}+2^{-1}(n-\gamma)r^{\gamma+n-2}(f')^{2}\no\\
&\qquad-\lambda r^{\gamma+n-3}(f^{2})'\Bigg]\no\\
&\qquad+\Big[16^{-1}(\gamma+n-2)^{2}(\gamma+n-4)^{2}+4^{-1}\big[2\lambda+(n-1)(1-\gamma)\big](\gamma+n-4)^{2}\no\\
&\qquad+\lambda^{2}+\lambda(2-\gamma)(\gamma+n-4)\Big]  r^{\gamma+n-5}f^{2}    \no\\
&\qquad +\big[4^{-1}(\gamma+n-2)^{2}+2\lambda+(n-1)(1-\gamma)\big]r\left|d_r\big(r^{(\gamma+n-4)/2}f\big)\right|^{2}\no\\
&\qquad+r\left|d_r\big(r^{(\gamma+n-2)/2}f'\big)\right|^{2}\no\\
&\quad=d_r\Big(\big[\lambda(2-n)-2^{-1}(n-\gamma)C_{n,\gamma}\big]r^{\gamma+n-4}f^{2}+2^{-1}(n-\gamma)r^{\gamma+n-2}(f')^{2}\no\\
&\qquad-\lambda r^{\gamma+n-3}(f^{2})'\Big)+(\lambda^{2}+2\lambda C_{n,\gamma}+C_{n,\gamma}^{2})r^{\gamma+n-5}f^{2}   \no\\
&\qquad +\big[2\lambda+4^{-1}(n-\gamma)^{2}\big] r\left|d_r\big(r^{(\gamma+n-4)/2}f\big)\right|^{2}+r\left|d_r\big(r^{(\gamma+n-2)/2}f'\big)\right|^{2}.
	\lb{3.13}
\end{align}
\end{proof}

As a consequence, one obtains the following integrated version of the power-weighted Rellich differential identity:

\begin{theorem}[Integrated power-weighted Rellich differential identity] \lb{t3.7}
Let $n\in\bbN$, $n\geq 2$, $\gamma\in\bbR$, and $f\in C_{0}^{\infty}(\bbR^{n}\backslash \{0\})$.  Then
\begin{align}
&\int_{\bbR^{n}}|x|^{\gamma}|(-\Delta f)(x)|^{2}\,d^{n}x\no\\
&\quad=\int_{\bbR^{n}}|x|^{\gamma-4}|C_{n,\gamma}f(x)+((-\Delta_{\bbS^{n-1}}f)(x))|^{2}\,d^{n}x\no\\
&\qquad+2\int_{\bbR^{n}}|x|^{2-n}\left|\left(\nabla_{\bbS^{n-1}}\big(\partial_r \big(|x|^{(\gamma+n-4)/2}f\big)\big)\right)(x)\right|^{2}\,d^{n}x\no\\
&\qquad+4^{-1}(n-\gamma)^{2}\int_{\bbR^{n}}|x|^{2-n}\left|\big(\partial_r \big(|x|^{(\gamma+n-4)/2}f\big)(x)\big)\right|^{2}\,d^{n}x\no\\
&\qquad+\int_{\bbR^{n}}|x|^{2-n}\left|\big(\partial_r \big(|x|^{(\gamma+n-2)/2} \partial_r f\big)\big)(x)\right|^{2}\,d^{n}x.  
\lb{3.14}
\end{align}
\end{theorem}
\begin{proof}
It suffices to prove \eqref{3.14} for real-valued $f\in C_{0}^{\infty}(\bbR^{n}\backslash \{0\})$.  For such an $f$ one has 
\begin{align}
& \int_{\bbR^{n}}|x|^{\gamma-4}\big|C_{n,\gamma}f+(-\Delta_{\bbS^{n-1}}f)\big|^{2}\,d^{n}x   \no \\ 
& \quad = \int_{\bbR^{n}}|x|^{\gamma-4}\Bigg|\sum\limits_{j=0}^{\infty}\sum\limits_{\ell=1}^{m(\lambda_{j})}C_{n,\gamma}F_{f,j,\ell}(r)\varphi_{j,\ell}(\theta)\no\\
&\qquad+\sum\limits_{j=0}^{\infty}\sum\limits_{\ell=1}^{m(\lambda_{j})}F_{-\Delta_{\bbS^{n-1}}f,j,\ell}(r)\varphi_{j,\ell}(\theta)\Bigg|^{2}\,d^{n}x\no\\
&\quad =\int_{0}^{\infty}r^{\gamma-4}\int_{\bbS^{n-1}}\Bigg|\sum\limits_{j=0}^{\infty}\sum\limits_{\ell=1}^{m(\lambda_{j})}\big[C_{n,\gamma}F_{f,j,\ell}(r)\no\\
&\hspace*{3.2cm} +\lambda_{j}F_{f,j,\ell}(r)\big]\varphi_{j,\ell}(\theta)\Bigg|^{2}\,d^{n-1}\omega(\theta)r^{n-1}\,dr\no\\
&\quad =\int_{0}^{\infty}r^{\gamma-4}\Bigg[\sum\limits_{j=0}^{\infty}\sum\limits_{\ell=1}^{m(\lambda_{j})}|C_{n,\gamma}+\lambda_{j}|^{2}F_{f,j,\ell}(r)^{2}\Bigg] r^{n-1}\,dr\no\\
&\quad =\sum\limits_{j=0}^{\infty}\sum\limits_{\ell=1}^{m(\lambda_{j})}|C_{n,\gamma}+\lambda_{j}|^{2}     
\int_{0}^{\infty}r^{\gamma+n-5}F_{f,j,\ell}(r)^{2}\,dr,    \lb{3.15} 
\end{align}
and   
\begin{align}
&\int_{\bbR^{n}}|x|^{2-n}\left|\nabla_{\bbS^{n-1}}\left( \partial_r \big[|x|^{(\gamma+n-4)/2}f\big]\right)\right|^{2}\,d^{n}x\no\\
&\quad=\int_{0}^{\infty}r^{2-n}\int_{\bbS^{n-1}}\left|\nabla_{\bbS^{n-1}}\left( \partial_r \big[|x|^{(\gamma+n-4)/2}f\big]\right)\right|^{2}\,d^{n-1}\omega(\theta)r^{n-1}\,dr\no\\
&\quad=\int_{0}^{\infty}r^{2-n}\int_{\bbS^{n-1}}\left[-\Delta_{\bbS^{n-1}}\left( \partial_r \big[|x|^{(\gamma+n-4)/2}f\big]\right)\right]\left[ \partial_r \big[|x|^{(\gamma+n-4)/2}f\big]\right]\no\\
&\qquad\quad \times d^{n-1}\omega(\theta)\,r^{n-1}\,dr\no\\
&\quad=\int_{0}^{\infty}r\int_{\bbS^{n-1}}\left[\sum\limits_{j=0}^{\infty}\sum\limits_{\ell=1}^{m(\lambda_{j})}F_{-\Delta_{\bbS^{n-1}}\left( \partial_r \big[|x|^{(\gamma+n-4)/2}f\big]\right),j,\ell}(r)\varphi_{j,\ell}(\theta)\right]\no\\
&\qquad\quad \times\left[\sum\limits_{j=0}^{\infty}\sum\limits_{\ell=1}^{m(\lambda_{j})}F_{ \partial_r \big[|x|^{(\gamma+n-4)/2}f\big],j,\ell}(r)\varphi_{j,\ell}(\theta)\right]\,d^{n-1}\omega(\theta)\,dr\no\\
&\quad=\int_{0}^{\infty}r \int_{\bbS^{n-1}} \left[\sum\limits_{j=0}^{\infty}\sum\limits_{\ell=1}^{m(\lambda_{j})}\lambda_{j}d_r\big[r^{(\gamma+n-4)/2}F_{f,j,\ell}(r)\big]\varphi_{j,\ell}(\theta)\right]\no\\
&\qquad\quad \times\left[\sum\limits_{j=0}^{\infty}\sum\limits_{\ell=1}^{m(\lambda_{j})}d_r\big[r^{(\gamma+n-4)/2}F_{f,j,\ell}(r)\big]\varphi_{j,\ell}(\theta)\right]\,d^{n-1}\omega(\theta)\,dr\no\\
&\quad=\int_{0}^{\infty}r\,\sum\limits_{j=0}^{\infty}\sum\limits_{\ell=1}^{m(\lambda_{j})}\lambda_{j}\left|d_r\big[r^{(\gamma+n-4)/2}F_{f,j,\ell}(r)\big]\right|^{2}\,dr   \no \\
&\quad=\sum\limits_{j=0}^{\infty}\sum\limits_{\ell=1}^{m(\lambda_{j})}\lambda_{j}\int_{0}^{\infty}r\left|d_r
\big[r^{(\gamma+n-4)/2}F_{f,j,\ell}(r)\right|^{2}\,dr
	\lb{3.16}
\end{align}
and
\begin{align}
&\int_{\bbR^{n}}|x|^{2-n}\left[ \partial_r \big[|x|^{(\gamma+n-4)/2}f\big]\right]^{2}\,d^{n}x\no\\
&\quad=\int_{0}^{\infty}r^{2-n}\int_{\bbS^{n-1}}\left[ \partial_r \big[|x|^{(\gamma+n-4)/2}f\big]\right]^{2}\,d^{n-1}\omega(\theta)r^{n-1}\,dr\no\\
&\quad=\int_{0}^{\infty}r\int_{\bbS^{n-1}}\left|\sum\limits_{j=0}^{\infty}\sum\limits_{\ell=1}^{m(\lambda_{j})}F_{ \partial_r \big[|x|^{(\gamma+n-4)/2}f\big],j,\ell}(r)\varphi_{j,\ell}(\theta)\right|^{2}\,d^{n-1}\omega(\theta)\,dr\no\\
&\quad=\int_{0}^{\infty}r\int_{\bbS^{n-1}}\left|\sum\limits_{j=0}^{\infty}\sum\limits_{\ell=1}^{m(\lambda_{j})}d_r\big[r^{(\gamma+n-4)/2}F_{f,j,\ell}(r)\big]\varphi_{j,\ell}(\theta)\right|^{2}\,d^{n-1}\omega(\theta)\,dr   \no\\
&\quad =\int_{0}^{\infty}r\, \left[\sum\limits_{j=0}^{\infty}\sum\limits_{\ell=1}^{m(\lambda_{j})}\left|d_r\big[r^{(\gamma+n-4)/2}F_{f,j,\ell}(r)\big]\right|^{2}\right] \,dr\no\\
&\quad=\sum\limits_{j=0}^{\infty}\sum\limits_{\ell=1}^{m(\lambda_{j})}\int_{0}^{\infty}r\left|d_r\big[r^{(\gamma+n-4)/2}F_{f,j,\ell}(r)\big]\right|^{2}\,dr
	\lb{3.17}
\end{align}
and
\begin{align}
&\int_{\bbR^{n}}|x|^{2-n}\left| \partial_r \left[|x|^{(\gamma+n-2)/2}\partial_r f\right]\right|^{2}\,d^{n}x\no\\
&\quad=\int_{0}^{\infty}r^{2-n}\int_{\bbS^{n-1}}\left| \partial_r\left[|x|^{(\gamma+n-2)/2}\partial_r f \right]\right|^{2}\,d^{n-1}\omega(\theta)r^{n-1}\,dr\no\\
&\quad=\int_{0}^{\infty}r^{2-n}\int_{\bbS^{n-1}}\Bigg|\sum\limits_{j=0}^{\infty}\sum\limits_{\ell=1}^{(m(\lambda_{j})}F_{ \partial_r \left[|x|^{(\gamma+n-2)/2}\partial_r f\right],j,\ell}(r)\varphi_{j,\ell}(\theta)\Bigg|^{2}\,d^{n-1}\omega(\theta) r^{n-1}\,dr\no\\
&\quad=\int_{0}^{\infty}r\int_{\bbS^{n-1}}\Bigg|\sum\limits_{j=0}^{\infty}\sum\limits_{\ell=1}^{m(\lambda_{j})}d_r\big[r^{(\gamma+n-2)/2}F_{f,j,\ell}'(r)\big]\varphi_{j,\ell}(\theta)\Bigg|^{2}\,d^{n-1}\omega(\theta)\,dr\no\\
&\quad=\int_{0}^{\infty}r\left[\sum\limits_{j=0}^{\infty}\sum\limits_{\ell=1}^{m(\lambda_{j})}\left|d_r\big[r^{(\gamma+n-2)/2}F_{f,j,\ell}'(r)\big]\right|^{2} \right]\,dr\no\\
&\quad=\sum\limits_{j=0}^{\infty}\sum\limits_{\ell=1}^{m(\lambda_{j})}\int_{0}^{\infty}r\left|d_r\big[r^{(\gamma+n-2)/2}F_{f,j,\ell}'(r)\big]\right|^{2}\,dr,
	\lb{3.18}
\end{align}
and
\begin{align}
&\int_{\bbR^{n}}x^{\gamma}\big|(-\Delta f)(x)\big|^{2}\,d^{n}x\no\\
&\quad=\int_{0}^{\infty}r^{\gamma}\int_{\bbS^{n-1}}\Bigg|\sum\limits_{j=0}^{\infty}\sum\limits_{\ell=1}^{m(\lambda_{j})}\Big(-r^{1-n}d_r\big[r^{n-1}F_{f,j,\ell}'(r)\big]\no\\
&\hspace*{2.9cm} +\lambda_{j}r^{-2}F_{f,j,\ell}(r)\Big)\varphi_{j,\ell}(\theta)\Bigg|^{2}\,d^{n-1}\omega(\theta)r^{n-1}\,dr\no\\
&\quad=\int_{0}^{\infty}r^{\gamma+n-1}\Bigg[\sum\limits_{j=0}^{\infty}\sum\limits_{\ell=1}^{m(\lambda_{j})}\Big|-r^{1-n}d_r\big[r^{n-1}F_{f,j,\ell}'(r)\big]+\lambda_{j}r^{-2}F_{f,j,\ell}(r)\Big|^{2}\Bigg]\,dr\no\\
&\quad=\sum\limits_{j=0}^{\infty}\sum\limits_{\ell=1}^{m(\lambda_{j})}\int_{0}^{\infty}r^{\gamma+n-1}\Big|-r^{1-n}d_r\big[r^{n-1}F_{f,j,\ell}'(r)\big]+\lambda_{j}r^{-2}F_{f,j,\ell}(r)\Big|^{2}\,dr\no\\
&\quad=\sum\limits_{j=0}^{\infty}\sum\limits_{\ell=1}^{m(\lambda_{j})}\int_{0}^{\infty}|\lambda_{j}+C_{n,\gamma}|^{2}r^{\gamma+n-5}F_{f,j,\ell}(r)^{2}\,dr\no\\
&\qquad+\big[2\lambda_{j}+4^{-1}(n-\gamma)^{2}\big]\int_{0}^{\infty}r\left|d_r\big[r^{(\gamma+n-4)/2}F_{f,j,\ell}(r)\big]\right|^{2}\,dr\no\\
&\qquad+\int_{0}^{\infty}r\left|d_r\big[r^{(\gamma+n-2)/2}F_{f,j,\ell}'(r)\big]\right|^{2}\,dr.
	\lb{3.19}
\end{align}
The theorem now follows from \eqref{3.15}, \eqref{3.16}, \eqref{3.17}, \eqref{3.18}, and \eqref{3.19}.
\end{proof}

This naturally yields the power-weighted Rellich inequality:

\begin{corollary}[Power-weighted Rellich inequality]	\lb{c3.8}
Let $n\in\bbN$, $n\geq 2$, $\gamma\in\bbR$, and $f\in C_{0}^{\infty}(\bbR^{n}\backslash \{0\})$.  Then
\begin{align}
\int_{\bbR^{n}}|x|^{\gamma}|(-\Delta f)(x)|^{2}\,d^{n}x\geq C(n,\gamma)\int_{\bbR^{n}}|x|^{\gamma-4}|f(x)|^{2}\,d^{n}x,
	\lb{3.21}
\end{align}
where
\begin{align}
C(n,\gamma)=\min\big\{|C_{n,\gamma}+\lambda_{j}|^{2} \, \big| \, j\in\bbN_{0}\big\}.
	\lb{3.22}
\end{align}
\end{corollary}
\begin{proof}
It suffices to prove \eqref{3.21} for real-valued $f\in C_{0}^{\infty}(\bbR^{n}\backslash \{0\})$.  For such an $f$ we have, by Theorem~\ref{t3.7} and \eqref{3.15},
\begin{align}
& \int_{\bbR^{n}}|x|^{\gamma}|(-\Delta f)(x)|^{2}\,d^{n}x\geq \int_{\bbR^{n}} \big[|x|^{\gamma-4} 
 |C_{n,\gamma} f+(-\Delta_{\bbS^{n-1}}f)|^{2}\big]\,d^{n}x \no\\
&\quad=\sum\limits_{j=0}^{\infty}\sum\limits_{\ell=1}^{m(\lambda_{j})}|\lambda_{j}+C_{n,\gamma}|^{2}\int_{0}^{\infty}r^{\gamma+n-5}|F_{f,j,\ell}(r)|^{2}\,dr\no\\
&\quad\geq\sum\limits_{j=0}^{\infty}\sum\limits_{\ell=1}^{m(\lambda_{j})}\underset{j\in\bbN_{0}}{\min}|\lambda_{j}+C_{n,\gamma}|^{2}\int_{0}^{\infty}r^{\gamma-4}|F_{f,j,\ell}(r)|^{2}\int_{\bbS^{n-1}}|\varphi_{j,\ell}(\theta)|^{2}\,d^{n-1}\omega(\theta)r^{n-1}\,dr\no\\
&\quad=C(n,\gamma)\int_{0}^{\infty}\int_{\bbS^{n-1}}\sum\limits_{j=0}^{\infty}\sum\limits_{\ell=1}^{m(\lambda_{j})}\big|r^{(\gamma-4)/2}F_{f,j,\ell}(r)\varphi_{j,\ell}(\theta)\big|^{2}\,d^{n-1}\omega(\theta)r^{n-1}\,dr\no\\
&\quad=C(n,\gamma)\int_{0}^{\infty}\int_{\bbS^{n-1}}\sum\limits_{j=0}^{\infty}\sum\limits_{\ell=1}^{m(\lambda_{j})}\big|F_{|x|^{(\gamma-4)/2}f,j,\ell}(r)\varphi_{j,\ell}(\theta)\big|^{2}\,d^{n-1}\omega(\theta)r^{n-1}\,dr\no\\
&\quad=C(n,\gamma)\int_{0}^{\infty}\int_{\bbS^{n-1}}\big[|x|^{(\gamma-4)/2}f(x)\big]^{2}\,d^{n-1}\omega(\theta)r^{n-1}\,dr\no\\
&\quad=C(n,\gamma)\int_{\bbR^{n}}|x|^{\gamma-4}|f(x)|^{2}\,d^{n}x.
	\lb{3.23}
\end{align}
\end{proof}

\begin{remark}	\lb{r3.9}
Corollary~\ref{c3.8}, the general multi-dimensional, power weighted Rellich inequality, was proved by Caldiroli and Musina \cite[Theorem~3.1]{CM12} in 2012.  They also showed that the constant $C(n,\gamma)$ in \eqref{3.21} is sharp; see also, 
Gesztesy, Pang, Parmentier, and Stanfill \cite[Theorem~3.11, Remark~3.12, Remark~A.7]{GPPS25}. In this context see also Adimurthi, Grossi, and Santra \cite{AGS06}, Ghoussoub and Moradifam \cite{GM11}, \cite[Sects.~6.3, 6.5, Ch.~7]{GM13}, and Tertikas and Zographopoulos \cite{TZ07}. The special unweighted case $\gamma =0$ was settled for $n \geq 5$ by Herbst \cite{He77} in 1977 and subsequently by Yafaev \cite{Ya99} in 1999 for $n \geq 3$, $n \neq 4$ (both authors consider much more general fractional inequalities).

Historically, the unweighted case $\gamma=0$ was famously established by F. Rellich in 1953, \cite{Re56}, see also \cite[Sect.~II.7]{Re69}. The more general version \eqref{3.21}, \eqref{3.22} was repeatedly studied under various conditions on $\gamma$, see, for instance, \cite{AS09}, \cite{Al76}, \cite{Av16}, \cite{Av16a}, \cite{Av18}, \cite{Av21},  \cite[Ch.~6]{BEL15}, \cite{BT06}, \cite{BT24}, \cite{Be89}, \cite{Be09}, \cite{BCG10}, \cite{CCF22}, \cite{Ca20}, \cite{Ca21}, \cite{CF24}, \cite{Co09}, \cite{DH98}, \cite{DHA12}, \cite{DLL24}, \cite{DLL22}, \cite{DLP21}, \cite{DLT19}, \cite{DLT20}, \cite{EE16}, \cite{EEL21}, \cite{Ev09}, \cite{EL05}, \cite{EL07}, \cite{Ga06}, \cite{GGS10}, \cite{GL18},  \cite{GMP24}, \cite{GPS24} \cite{Hi04}, \cite[Ch.~6]{KLV21}, \cite{KY17}, \cite{La18}, \cite{MOW17}, \cite[Sects.~1.3, 2.7]{Ma11}, \cite{MNSS21}, \cite{MSS15}, \cite{MSS16}, \cite{Mi00}, \cite{Mo12}, \cite{Mu14}, \cite{Mu14b}, \cite{Na22}, \cite[Ch.~2, Sect.~21]{OK90}, \cite{Ow99}, \cite{Pa91}, \cite{RS17}, \cite[Sects.~2.1.5, 2.3.1, 3.1, 3.3]{RS19}, \cite{RY20}, \cite{Sa22}, \cite{Sc72}, \cite{Si83}, \cite{TZ07}, \cite{Xi14}, \cite{XY09}, \cite{Ya99}, and the references cited therein.  
${}$ \hfill$\diamond$
\end{remark}

\begin{notations}	\lb{n3.10}
Let $n\in\bbN$, $n\geq 2$, $\gamma\in\bbR$.  We define $\alpha(n,\gamma,\lambda_{j})$, $j\in\bbN_{0}$, by
\begin{align}
\alpha(n,\gamma,\lambda_{j})&=\big[4^{-1}(\gamma+n-4)(n-\gamma)+\lambda_{j}\big]^{2}\big[4^{-1}(\gamma+n-4)^{2}+\lambda_{j}\big]^{\,-1},\quad j\in\bbN,\no\\
\alpha(n,\gamma,\lambda_{0})&=4^{-1}(n-\gamma)^{2},
	\lb{3.24}
\end{align}
and define
\begin{align}
A(n,\gamma)=\min\{\alpha(n,\gamma,\lambda_{j})\, | \, j\in\bbN_{0}\}.
	\lb{3.25}
\end{align}
\end{notations}

\begin{theorem}	\lb{t3.11}
Let $n\in\bbN$, $n\geq 2$, $\gamma\in\bbR$, $j\in\bbN_{0}$, and $f\in C^{\infty}\big((0,\infty)\big)$.  Then
\begin{align}
&r^{\gamma+n-1}\left|-r^{1-n}d_r\left[r^{n-1}d_r f\right]+\lambda_{j}r^{-2}f\right|^{2}\no\\
&\quad=A(n,\gamma)r^{\gamma+n-3}|f'|^{2}+\Big(4^{-1}(\gamma+n-4)^{2}\big[4^{-1}(n-\gamma)^{2}-A(n,\gamma)\big]+\lambda_{j}^{2}\no\\
&\qquad+2^{-1}\lambda_{j}(\gamma+n-4)(n-\gamma)\Big)r^{\gamma+n-5}|f|^{2}\no\\
&\qquad+\big(2\lambda_{j}+4^{-1}(n-\gamma)^{2}-A(n,\gamma)\big)r\left|d_r\big[r^{(\gamma+n-4)/2}f\big]\right|^{2}+r\left|d_r\big[r^{(\gamma+n-2)/2}f'\big]\right|^{2}\no\\
&\qquad+d_r\Bigg[\Big[\lambda_{j}(2-n)+2^{-1}(4-n-\gamma)\big(4^{-1}(n-\gamma)^{2}-A(n,\gamma)\big)\Big]r^{\gamma+n-4}|f|^{2}  \no\\
&\qquad+2^{-1}(n-\gamma)r^{\gamma+n-2}|f'|^{2}-\lambda_{j}r^{\gamma+n-3}(|f|^{2})'\Bigg]
	\lb{3.26}
\end{align}
\end{theorem}
\begin{proof}
It suffices to prove \eqref{3.26} for real-valued $f\in C^{\infty}\big((0,\infty)\big)$.  For such an $f$, by the 6th equality in \eqref{3.13}, one has 
\begin{align}
&r^{\gamma+n-1}\left|-r^{1-n}d_r\left[r^{n-1}d_r f\right]+\lambda_{j}r^{-2}f\right|^{2}\no\\
&\quad=d_r\Bigg[\lambda_{j}(\gamma-2)r^{\gamma+n-4}f^{2}+(n-1)r^{\gamma+n-2}(f')^{2}-\lambda_{j}r^{\gamma+n-3}(f^{2})'\Bigg]\no\\
&\qquad+r^{\gamma+n-1}(f'')^{2}\no\\
&\qquad+\big(2\lambda_{j}+(n-1)(1-\gamma)\big)r^{\gamma+n-3}(f')^{2}+\big(\lambda_{j}^{2}+\lambda_{j}(2-\gamma)(\gamma+n-4)\big)r^{\gamma+n-5}f^{2}\no\\
&\quad=d_r\Bigg[\lambda_{j}(\gamma-2)r^{\gamma+n-4}f^{2}+(n-1)r^{\gamma+n-2}(f')^{2}-\lambda_{j}r^{\gamma+n-3}(f^{2})'\Bigg]\no\\
&\qquad+4^{-1}(\gamma+n-2)^{2}r^{\gamma+n-3}(f')^{2}+r\left|d_r\big[r^{(\gamma+n-2)/2}f'\big]\right|^{2}\no\\
&\qquad+d_r\big[2^{-1}(2-\gamma-n)r^{\gamma+n-2}(f')^{2}\big]+\big(2\lambda_{j}+(n-1)(1-\gamma)\big)r^{\gamma+n-3}(f')^{2}\no\\
&\qquad+\big(\lambda_{j}^{2}+\lambda_{j}(2-\gamma)(\gamma+n-4)\big)r^{\gamma+n-5}f^{2}\no\\
&\quad=d_r\big[\lambda_{j}(\gamma-2)r^{\gamma+n-4}f^{2}+2^{-1}(n-\gamma)r^{\gamma+n-2}(f')^{2}-\lambda_{j}r^{\gamma+n-3}(f^{2})'\big]\no\\
&\qquad+\big(4^{-1}(\gamma+n-2)^{2}+2\lambda_{j}+(n-1)(1-\gamma)\big)r^{\gamma+n-3}(f')^{2}\no\\
&\qquad+\big(\lambda_{j}^{2}+\lambda_{j}(2-\gamma)(\gamma+n-4)\big)r^{\gamma+n-5}f^{2}+r\left|d_r\big[r^{(\gamma+n-2)/2}f'\big]\right|^{2}\no\\
&\quad=d_r\big[\lambda_{j}(\gamma-2)r^{\gamma+n-4}f^{2}+2^{-1}(n-\gamma)r^{\gamma+n-2}(f')^{2}-\lambda_{j}r^{\gamma+n-3}(f^{2})'\big]\no\\
&\qquad+A(n,\gamma)r^{\gamma+n-3}(f')^{2}+\big(2\lambda_{j}+4^{-1}(n-\gamma)^{2}-A(n,\gamma)\big)r^{\gamma+n-3}(f')^{2}\no\\
&\qquad+\big(\lambda_{j}^{2}+\lambda_{j}(2-\gamma)(\gamma+n-4)\big)r^{\gamma+n-5}f^{2}+r\left|d_r\big[r^{(\gamma+n-2)/2}f'\big]\right|^{2}\no\\
&\quad=d_r\big[\lambda_{j}(\gamma-2)r^{\gamma+n-4}f^{2}+2^{-1}(n-\gamma)r^{\gamma+n-2}(f')^{2}-\lambda_{j}r^{\gamma+n-3}(f^{2})'\big]\no\\
&\qquad+A(n,\gamma)r^{\gamma+n-3}(f')^{2}+\big(2\lambda_{j}+4^{-1}(n-\gamma)^{2}-A(n,\gamma)\big)\no\\
&\qquad\quad \times\Bigg[4^{-1}(\gamma+n-4)^{2}r^{\gamma+n-5}f^{2}+r\left|d_r\big[r^{(\gamma+n-4)/2}f\big]\right|^{2}\no\\
&\qquad+d_r\big[2^{-1}(4-\gamma-n)r^{\gamma+n-4}f^{2}\big]\Bigg]\no\\
&\qquad+\big(\lambda_{j}^{2}+\lambda_{j}(2-\gamma)(\gamma+n-4)\big)r^{\gamma+n-5}f^{2}+r\left|d_r\big[r^{(\gamma+n-2)/2}f'\big]\right|^{2} \no\\
&\quad=d_r\Bigg[\Big(\lambda_{j}(2-n)+2^{-1}(4-\gamma-n)\big(4^{-1}(n-\gamma)^{2}-A(n,\gamma)\big)\Big)r^{\gamma+n-4}f^{2}\no\\
&\qquad+2^{-1}(n-\gamma)r^{\gamma+n-2}(f')^{2}-\lambda_{j}r^{\gamma+n-3}(f^{2})'\Bigg]+A(n,\gamma)r^{\gamma+n-3}(f')^{2}\no\\
&\qquad+\Big(4^{-1}(\gamma+n-4)^{2}\big(4^{-1}(n-\gamma)^{2}-A(n,\gamma)\big)+\lambda_{j}^{2}\no\\
&\qquad+2^{-1}\lambda_{j}(\gamma+n-4)(n-\gamma)\Big)r^{\gamma+n-5}f^{2}\no\\
&\qquad+\big(2\lambda_{j}+4^{-1}(n-\gamma)^{2}-A(n,\gamma)\big)r\left|d_r\big[r^{(\gamma+n-4)/2}f\big]\right|^{2}+r\left|d_r\big[r^{(\gamma+n-2)/2}f'\big]\right|^{2}
	\lb{3.27}
\end{align}
\end{proof}

This implies the following integrated version of the power-weighted Hardy--Rellich differential identity:

\begin{theorem}[Integrated power-weighted Hardy--Rellich differential identity]	\lb{t3.12}
Let $n\in\bbN$, $n\geq 2$, $\gamma\in\bbR$, and $f\in C_{0}^{\infty}(\bbR^{n}\backslash \{0\})$.  Then
\begin{align}
&\int_{\bbR^{n}}|x|^{\gamma} |(-\Delta f)(x)|^{2}\,d^{n}x\no\\
&\quad=A(n,\gamma)\int_{\bbR^{n}}|x|^{\gamma-2}\left|(\partial_r f)(x)\right|^{2}\,d^{n}x\no\\
&\qquad+4^{-1}(\gamma+n-4)^{2}\big(4^{-1}(n-\gamma)^{2} - A(n,\gamma)\big)\int_{\bbR^{n}}|x|^{\gamma-4}|f(x)|^{2}\,d^{n}x\no\\
&\qquad+2^{-1}(\gamma+n-4)(n-\gamma)\int_{\bbR^{n}}|x|^{\gamma-4}|(\nabla_{\bbS^{n-1}}f)(x)|^{2}\,d^{n}x\no\\
&\qquad+\int_{\bbR^{n}}|x|^{\gamma-4}|(-\Delta_{\bbS^{n-1}}f)(x)|^{2}\,d^{n}x\no\\
&\qquad+\big(4^{-1}(n-\gamma)^{2}-A(n,\gamma)\big)\int_{\bbR^{n}}|x|^{2-n}\left|\big(\partial_r \big[|x|^{(\gamma+n-4)/2}  f\big]\big)(x)\right|^{2}\,d^{n}x\no\\
&\qquad+2\int_{\bbR^{n}}|x|^{2-n}\left|\big(\nabla_{\bbS^{n-1}}\big( \partial_r \big[|x|^{(\gamma+n-4)/2}f\big]\big)\big)(x)\right|^{2}\,d^{n}x\no\\
&\qquad+\int_{\bbR^{n}}|x|^{2-n}\left| \big(\partial_r \big[|x|^{(\gamma+n-2)/2}\partial_r f\big]\big)(x)\right|^{2}\,d^{n}x.  
\lb{3.28}
\end{align}
\end{theorem}
\begin{proof}
It suffices to prove \eqref{3.28} for real-valued $f\in C_{0}^{\infty}(\bbR^{n}\backslash \{0\})$.  For such an $f$, we have by the 3rd equality of \eqref{3.19},
\begin{align}
&\int_{\bbR^{n}}|x|^{\gamma}|-\Delta f|^{2}\,d^{n}x\no\\
&\quad=\sum\limits_{j=0}^{\infty}\sum\limits_{\ell=1}^{m(\lambda_{j})}\int_{0}^{\infty}r^{\gamma+n-1}\left|-r^{1-n}d_r\big[r^{n-1}F_{f,j,\ell}'(r)\big]+\lambda_{j}r^{-2}F_{f,j,\ell}(r)\right|^{2}\,dr   \no \\
&\quad=\sum\limits_{j=0}^{\infty}\sum\limits_{\ell=1}^{m(\lambda_{j})}A(n,\gamma)\int_{0}^{\infty}r^{\gamma+n-3}|F_{f,j,\ell}'(r)|^{2}\,dr+\Big(4^{-1}(\gamma+n-4)^{2}\big(4^{-1}(n-\gamma)^{2}\no\\
&\qquad-A(n,\gamma)\big)+\lambda_{j}^{2}+2^{-1}\lambda_{j}(\gamma+n-4)(n-\gamma)\Big)\int_{0}^{\infty}r^{\gamma+n-5}|F_{f,j,\ell}(r)|^{2}\,dr\no\\
&\qquad+\big(2\lambda_{j}+4^{-1}(n-\gamma)^{2}-A(n,\gamma)\big)\int_{0}^{\infty}r\left|d_r\big[r^{(\gamma+n-4)/2}F_{f,j,\ell}(r)\big]\right|^{2}\,dr\no\\
&\qquad+\int_{0}^{\infty}r\left|d_r\big[r^{(\gamma+n-2)/2}F_{f,j,\ell}'(r)\big]\right|^{2} \,dr\no\\
&\quad=A(n,\gamma)\int_{0}^{\infty}\int_{\bbS^{n-1}}\left[\sum\limits_{j=0}^{\infty}\sum\limits_{\ell=1}^{m(\lambda_{j})}F_{|x|^{(\gamma-2)/2}\partial_r f,j,\ell}(r)\varphi_{j,\ell}(\theta)\right]^{2}\,d^{n-1}\omega(\theta)r^{n-1}\,dr\no\\
&\qquad+4^{-1}(\gamma+n-4)^{2}\big(4^{-1}(n-\gamma)^{2}-A(n,\gamma)\big)\no\\
&\qquad \quad \times\int_{0}^{\infty}\int_{\bbS^{n-1}}\left[\sum\limits_{j=0}^{\infty}\sum\limits_{\ell=1}^{m(\lambda_{j})}F_{|x|^{(\gamma-4)/2}f,j,\ell}(r)\varphi_{j,\ell}(\theta)\right]^{2}\,d^{n-1}\omega(\theta)r^{n-1}\,dr\no\\
&\qquad+\int_{0}^{\infty}\int_{\bbS^{n-1}}\left[\sum\limits_{j=0}^{\infty}\sum\limits_{\ell=1}^{m(\lambda_{j})}F_{|x|^{(\gamma-4)/2}(-\Delta_{\bbS^{n-1}}f),j,\ell}(r)\varphi_{j,\ell}(\theta)\right]^{2}\,d^{n-1}\omega(\theta)r^{n-1}\,dr\no\\
&\qquad+2^{-1}(\gamma+n-4)(n-\gamma)\no\\
&\qquad\quad \times\int_{0}^{\infty}\int_{\bbS^{n-1}}\left[\sum\limits_{j=0}^{\infty}\sum\limits_{\ell=1}^{m(\lambda_{j})}F_{|x|^{(\gamma-4)/2}(-\Delta_{\bbS^{n-1}}f),j,\ell}(r)\varphi_{j,\ell}(\theta)\right]\no\\
&\qquad\quad \times\left[\sum\limits_{j=0}^{\infty}\sum\limits_{\ell=1}^{m(\lambda_{j})}F_{|x|^{(\gamma-4)/2}f,j,\ell}(r)\varphi_{j,\ell}(\theta)\right]\,d^{n-1}\omega(\theta)r^{n-1}\,dr\no\\
&\qquad+\big(4^{-1}(n-\gamma)^{2}-A(n,\gamma)\big)\no\\
&\qquad\quad \times\int_{0}^{\infty}\int_{\bbS^{n-1}}r^{2-n}\left[\sum\limits_{j=0}^{\infty}\sum\limits_{\ell=1}^{m(\lambda_{j})}F_{ \partial_r \big[|x|^{(\gamma+n-4)/2}f\big],j,\ell}(r)\varphi_{j,\ell}(\theta)\right]^{2}\no\\
&\qquad \quad \times d^{n-1}\omega(\theta)r^{n-1}\,dr\no\\
&\qquad+2\int_{0}^{\infty}\int_{\bbS^{n-1}}r^{2-n}\left[\sum\limits_{j=0}^{\infty}\sum\limits_{\ell=1}^{m(\lambda_{j})}F_{-\Delta_{\bbS^{n-1}}\left( \partial_r \big[|x|^{(\gamma+n-4)/2}f\big]\right),j,\ell}(r)\varphi_{j,\ell}(\theta)\right]   \no\\
&\qquad\quad \times\left[\sum\limits_{j=0}^{\infty}\sum\limits_{\ell=1}^{m(\lambda_{j})}F_{ \partial_r \big[|x|^{(\gamma+n-4)/2}f\big],j,\ell}(r)\varphi_{j,\ell}(\theta)\right]\,d^{n-1}\omega(\theta)r^{n-1}\,dr\no\\
&\qquad+\int_{0}^{\infty}\int_{\bbS^{n-1}}r^{2-n}\left[\sum\limits_{j=0}^{\infty}\sum\limits_{\ell=1}^{m(\lambda_{j})}F_{ \partial_r \left[|x|^{(\gamma+n-2)/2}\partial_r f\right],j,\ell}(r)\varphi_{j,\ell}(\theta)\right]^{2}\no\\
&\qquad \quad \times d^{n-1}\omega(\theta)r^{n-1}\,dr\no\\
&\quad=A(n,\gamma)\int_{\bbR^{n}}|x|^{\gamma-2}\left|\partial_r f\right|^{2}\,d^{n}x\no\\
&\qquad+4^{-1}(\gamma+n-4)^{2}\big(4^{-1}(n-\gamma)^{2}-A(n,\gamma)\big)\int_{\bbR^{n}}|x|^{\gamma-4}|f(x)|^{2}\,d^{n}x\no\\
&\qquad+\int_{\bbR^{n}}|x|^{\gamma-4}|-\Delta_{\bbS^{n-1}}f|^{2}\,d^{n}x+2^{-1}(\gamma+n-4)(n-\gamma)\no\\
&\qquad \quad \times\int_{0}^{\infty}\int_{\bbS^{n-1}}\big(-\Delta_{\bbS^{n-1}}\big[|x|^{(\gamma-4)/2}f\big]\big)\big[|x|^{(\gamma-4)/2}f\big]\,d^{n-1}\omega(\theta)r^{n-1}\,dr\no\\
&\qquad+\big(4^{-1}(n-\gamma)^{2}-A(n,\gamma)\big)\int_{\bbR^{n}}|x|^{2-n}\left| \partial_r \big[|x|^{(\gamma+n-4)/2}f\big]\right|^{2}\,d^{n}x\no\\
&\qquad+2\int_{0}^{\infty}\int_{\bbS^{n-1}}r^{2-n}\left[-\Delta_{\bbS^{n-1}}\left( \partial_r \big[|x|^{(\gamma+n-4)/2}f\big]\right)\right]\no\\
&\qquad \quad \times\left[ \partial_r \big[|x|^{(\gamma+n-4)/2}f\big]\right]\,d^{n-1}\omega(\theta)r^{n-1}\,dr\no\\
&\qquad+\int_{\bbR^{n}}|x|^{2-n}\left| \partial_r \left[|x|^{(\gamma+n-2)/2}\partial_r f\right]\right|^{2}\,d^{n}x.
	\lb{3.29}
\end{align}
The theorem now follows from the last equality of \eqref{3.29} since
\begin{align}
&\int_{0}^{\infty}\int_{\bbS^{n-1}}\big[-\Delta_{\bbS^{n-1}}\big[|x|^{(\gamma-4)/2}f\big]\big]|x|^{(\gamma-4)/2}f\,d^{n-1}\omega(\theta)r^{n-1}\,dr\no\\
&\quad=\int_{0}^{\infty}\int_{\bbS^{n-1}}r^{\gamma-4}(-\Delta_{\bbS^{n-1}}f)f\,d^{n-1}\omega(\theta)r^{n-1}\,dr\no\\
&\quad=\int_{0}^{\infty}\int_{\bbS^{n-1}}r^{\gamma-4}|\nabla_{\bbS^{n-1}}f|^{2}\,d^{n-1}\omega(\theta)r^{n-1}\,dr=\int_{\bbR^{n}}|x|^{\gamma-4}|\nabla_{\bbS^{n-1}}f|^{2}\,d^{n}x
	\lb{3.30}
\end{align}
and
\begin{align}
&\int_{0}^{\infty}\int_{\bbS^{n-1}}r^{2-n}\left[-\Delta_{\bbS^{n-1}}\left( \partial_r \big[|x|^{(\gamma+n-4)/2}f\big]\right)\right]\no\\
&\hspace*{2.5cm} \times\left[ \partial_r \big[|x|^{(\gamma+n-4)/2}f\big]\right]\,d^{n-1}\omega(\theta)r^{n-1}\,dr   \no\\
&\quad=\int_{0}^{\infty}\int_{\bbS^{n-1}}r^{2-n}\left|\nabla_{\bbS^{n-1}}\left( \partial_r \big[|x|^{(\gamma+n-4)/2}f\big]\right)\right|^{2}\,d^{n-1}\omega(\theta)r^{n-1}\,dr\no\\
&\quad=\int_{\bbR^{n}}|x|^{2-n}\left|\nabla_{\bbS^{n-1}}\left( \partial_r \big[|x|^{(\gamma+n-4)/2}f\big]\right)\right|^{2}\,d^{n}x.
	\lb{3.31}
\end{align}
\end{proof}

\begin{remark}	\lb{r3.13}
As a consequence of \eqref{3.24} and \eqref{3.25} one has for all $n\in\bbN$, $n\geq 2$, $\gamma\in\bbR$, and $j\in\bbN_{0}$, 
\begin{align}
\big(4^{-1}(\gamma+n-4)^{2}+\lambda_{j}\big)\alpha(n,\gamma,\lambda_{j})=\big(4^{-1}(\gamma+n-4)(n-\gamma)+\lambda_{j}\big)^{2},
	\lb{3.32}
\end{align}
hence,
\begin{align}
4^{-1}(\gamma+n-4)^{2}A(n,\gamma)\leq\big(4^{-1}(\gamma+n-4)(n-\gamma)+\lambda_{j}\big)^{2}-\lambda_{j}A(n,\gamma).
	\lb{3.33}
\end{align}
In addition one has
\begin{align}
4^{-1}(n-\gamma)^{2}-A(n,\gamma)=\alpha(n,\gamma,\lambda_{0})-A(n,\gamma)\geq 0.
	\lb{3.34}
\end{align}
\hfill$\diamond$
\end{remark}

This naturally implies the power-weighted Hardy--Rellich inequality:

\begin{corollary}[Power-weighted Hardy--Rellich inequality]	\lb{c3.14}
Let $n\in\bbN$, $n\geq 2$, $\gamma\in\bbR$, and $f\in C_{0}^{\infty}(\bbR^{n}\backslash \{0\})$.  Then
\begin{equation}
\int_{\bbR^{n}}|x|^{\gamma}|(-\Delta f)(x)|^{2}\,d^{n}x\geq A(n,\gamma)\int_{\bbR^{n}}|x|^{\gamma-2}|(\nabla f)(x)|^{2}\,d^{n}x.   \lb{3.35}
\end{equation} 
\end{corollary}
\begin{proof}
It suffices to prove \eqref{3.35} for real-valued $f\in C_{0}^{\infty}(\bbR^{n}\backslash \{0\})$.  For such an $f$ we have, by \eqref{3.34} and dropping the last three terms on the right side of \eqref{3.28},
\begin{align}
&\int_{\bbR^{n}}|x|^{\gamma}|-\Delta f|^{2}\,d^{n}x\no\\
&\quad\geq A(n,\gamma)\int_{\bbR^{n}}|x|^{\gamma-2}\left|\partial_r f\right|^{2}\,d^{n}x+4^{-1}(\gamma+n-4)^{2}\big(4^{-1}(n-\gamma)^{2}-A(n,\gamma)\big)\no\\
&\qquad \quad \times\int_{\bbR^{n}}|x|^{\gamma-4}|f|^{2}\,d^{n}x+2^{-1}(\gamma+n-4)(n-\gamma)\int_{\bbR^{n}}|x|^{\gamma-4}|\nabla_{\bbS^{n-1}}f|^{2}\,d^{n}x\no\\
&\qquad+\int_{\bbR^{n}}|x|^{\gamma-4}|-\Delta_{\bbS^{n-1}}f|^{2}\,d^{n}x\no\\
&\quad=\sum\limits_{j=0}^{\infty}\sum\limits_{\ell=1}^{m(\lambda_{j})}\Bigg[A(n,\gamma)\int_{0}^{\infty}r^{\gamma+n-3}|F_{f,j,\ell}'(r)|^{2}\,dr\no\\
&\qquad+4^{-1}(\gamma+n-4)^{2}\big(4^{-1}(n-\gamma)^{2}-A(n,\gamma)\big)\int_{0}^{\infty}r^{\gamma+n-5}|F_{f,j,\ell}(r)|^{2}\,dr   \no \\
&\qquad+2^{-1}(\gamma+n-4)(n-\gamma)\lambda_{j}\int_{0}^{\infty}r^{\gamma+n-5}|F_{f,j,\ell}(r)|^{2}\,dr\no\\
&\qquad+\lambda_{j}^{2}\int_{0}^{\infty}r^{\gamma+n-5}|F_{f,j,\ell}(r)|^{2}\,dr\Bigg]\no\\
&\quad=\sum\limits_{j=0}^{\infty}\sum\limits_{\ell=1}^{m(\lambda_{j})}\Bigg[A(n,\gamma)\int_{0}^{\infty}r^{\gamma+n-3}|F_{f,j,\ell}'(r)|^{2}\,dr\no\\
&\qquad+\Big(4^{-1}(\gamma+n-4)^{2}\big(4^{-1}(n-\gamma)^{2}+2\lambda_{j}-A(n,\gamma)\big)+\lambda_{j}^{2}\no\\
&\qquad+\lambda_{j}(\gamma+n-4)(2-\gamma)\Big)\int_{0}^{\infty}r^{\gamma+n-5}|F_{f,j,\ell}(r)|^{2}\,dr\Bigg]\no\\
&\quad\geq\sum\limits_{j=0}^{\infty}\sum\limits_{\ell=1}^{m(\lambda_{j})}\Bigg[A(n,\gamma)\int_{0}^{\infty}r^{\gamma+n-3}|F_{f,j,\ell}'(r)|^{2}\,dr\no\\
&\qquad+\Big(16^{-1}(\gamma+n-4)^{2}(n-\gamma)^{2}+2^{-1}\lambda_{j}(\gamma+n-4)^{2}\no\\
&\qquad-\big(4^{-1}(\gamma+n-4)(n-\gamma)+\lambda_{j}\big)^{2}\no\\
&\qquad+\lambda_{j}A(n,\gamma)+\lambda_{j}^{2}+\lambda_{j}(\gamma+n-4)(2-\gamma)\Big)\int_{0}^{\infty}r^{\gamma+n-5}|F_{f,j,\ell}(r)|^{2}\,dr\Bigg]\no\\
&\quad=\sum\limits_{j=0}^{\infty}\sum\limits_{\ell=1}^{m(\lambda_{j})}\Bigg[A(n,\gamma)\int_{0}^{\infty}r^{\gamma+n-3}|F_{f,j,\ell}'(r)|^{2}\,dr\no\\
&\qquad+\lambda_{j}A(n,\gamma)\int_{0}^{\infty}r^{\gamma+n-5}|F_{f,j,\ell}(r)|^{2}\,dr\Bigg]\no\\
&\quad=A(n,\gamma)\Bigg[\int_{0}^{\infty}\Bigg(\sum\limits_{j=0}^{\infty}\sum\limits_{\ell=1}^{m(\lambda_{j})}\big|r^{(\gamma-2)/2}F_{f,j,\ell}'(r)\big|^{2}\Bigg) r^{n-1}\,dr   \no\\
&\qquad+\int_{0}^{\infty} \Bigg(\sum\limits_{j=0}^{\infty} \sum\limits_{\ell=1}^{m(\lambda_{j})}\lambda_{j}r^{(\gamma-4)/2}F_{f,j,\ell}(r)r^{(\gamma-4)/2}
F_{f,j,\ell}(r)\Bigg) r^{n-1}\,dr\Bigg]\no\\
&\quad=A(n,\gamma)\Bigg[\int_{0}^{\infty}\int_{\bbS^{n-1}}\Bigg(\sum\limits_{j=0}^{\infty}\sum\limits_{\ell=1}^{m(\lambda_{j})}F_{|x|^{(\gamma-2)/2}\partial_r f,j,\ell}(r)\varphi_{j,\ell}(\theta)\Bigg)^{2}\,d^{n-1}\omega(\theta)r^{n-1}\,dr\no\\
&\qquad+\int_{0}^{\infty}\int_{\bbS^{n-1}}\Bigg(\sum\limits_{j=0}^{\infty}\sum\limits_{\ell=1}^{m(\lambda_{j})}F_{-\Delta_{\bbS^{n-1}}(|x|^{(\gamma-4)/2}f),j,\ell}(r)\varphi_{j,\ell}(\theta)\Bigg)\no\\
&\qquad\quad \times\Bigg(\sum\limits_{j=0}^{\infty}\sum\limits_{\ell=1}^{m(\lambda_{j})}F_{|x|^{(\gamma-4)/2}f,j,\ell}(r)\varphi_{j,\ell}(\theta)\Bigg)\,d^{n-1}\omega(\theta)r^{n-1}\,dr\Bigg]\no\\
&\quad=A(n,\gamma)\Bigg[\int_{\bbR^{n}}|x|^{\gamma-2}\left|\partial_r f\right|^{2}\,d^{n}x\no\\
&\qquad+\int_{0}^{\infty}\int_{\bbS^{n-1}}|x|^{\gamma-2}|x|^{-2}|\nabla_{\bbS^{n-1}}f|^{2}\,d^{n-1}\omega(\theta)r^{n-1}\,dr\Bigg]  \no\\
&\quad=A(n,\gamma)\Bigg[\int_{\bbR^{n}}|x|^{\gamma-2}\left|\partial_r f\right|^{2}\,d^{n}x+\int_{\bbR^{n}}|x|^{\gamma-2}|x|^{-2}|\nabla_{\bbS^{n-1}}f|^{2}\,d^{n}x\Bigg]\no\\
&\quad=A(n,\gamma)\int_{\bbR^{n}}|x|^{\gamma-2}\left(\left|\partial_r f\right|^{2}+|x|^{-2}|\nabla_{\bbS^{n-1}}f|^{2}\right)\,d^{n}x\no\\
&\quad=A(n,\gamma)\int_{\bbR^{n}}|x|^{\gamma-2}|\nabla f|^{2}\,d^{n}x.
	\lb{3.36}
\end{align}
\end{proof}

\begin{remark}	\lb{r3.15}
It was proved in \cite[Theorem~A.6]{GPPS25} that, excluding the two cases ($i$) $n=2$, $\gamma=2$ and ($ii$) $n=3$, $\gamma=1$, the constant $A(n,\gamma)$ in the power-weighted Hardy--Rellich-type inequality \eqref{3.35} is sharp. See also \cite{BC25}, \cite[Ch.~6]{GM13} and the references in Remark~3.9 for variants of inequality \eqref{3.35}.
\hfill$\diamond$
\end{remark}

Next, we turn to integrated higher-order, power-weighted Hardy and Rellich differential identities:

\begin{notations}	\lb{n3.16}
Let $n\in\bbN$, $n\geq 2$, $\gamma\in\bbR$, and $f\in C_{0}^{\infty}(\bbR^{n}\backslash \{0\})$.  We write
\begin{equation}
\big(L(n,\gamma)f\big)(x)=C_{n,\gamma}f(x)+(-\Delta_{\bbS^{n-1}}f)(x),\quad x\in\bbR^{n}\backslash \{0\}, 
	\lb{3.37}
\end{equation}
and
\begin{align}
M(n,\gamma)f&=2\int_{\bbR^{n}}|x|^{2-n}\left|\nabla_{\bbS^{n-1}}\left( \partial_r \big[|x|^{(\gamma+n-4)/2}f\big]\right)\right|^{2}\,d^{n}x\no\\
&\quad+4^{-1}(n-\gamma)^{2}\int_{\bbR^{n}}|x|^{2-n}\left| \partial_r \big[|x|^{(\gamma+n-4)/2}f\big]\right|^{2}\,d^{n}x\no\\
&\quad+\int_{\bbR^{n}}|x|^{2-n}\left| \partial_r \left[|x|^{(\gamma+n-2)/2}\partial_r f\right]\right|^{2}\,d^{n}x.
	\lb{3.38}
\end{align}
Then, by \eqref{3.14},
\begin{align}
\int_{\bbR^{n}}|x|^{\gamma}|-\Delta f|^{2}\,d^{n}x=\int_{\bbR^{n}}|x|^{\gamma-4}\left|\big(L(n,\gamma)f\big)(x)\right| ^{2}\,d^{n}x+M(n,\gamma)f.	\lb{3.39}
\end{align}
\end{notations}

We start with the integrated higher-order, power-weighted Rellich, respectively, higher even-order, power-weighted Hardy differential identities:

\begin{theorem}[Integrated higher even-order, power-weighted Hardy differential identities] \lb{t3.17}
Let $N,n\in\bbN$, $n\geq 2$, $\gamma\in\bbR$, and $f\in C_{0}^{\infty}(\bbR^{n}\backslash \{0\})$. Then 
\begin{align}
&\int_{\bbR^{n}}|x|^{\gamma} \big|\big((-\Delta)^{N}f\big)(x)\big|^{2}\,d^{n}x    \no \\ 
& \quad =\int_{\bbR^{n}}|x|^{\gamma-4N}\Bigg|\Bigg(\Bigg(\prod\limits_{j=1}^{N}L\big(n,\gamma-4(j-1)\big)\Bigg)f\Bigg)(x)\Bigg|^{2}\,d^{n}x\no\\
&\qquad+\sum\limits_{j=1}^{N}M\big(n,\gamma-4(j-1)\big) \Bigg((-\Delta)^{N-j}\left(\prod\limits_{k=1}^{j-1}L\big(n,\gamma-4(k-1)\big)\right)f\Bigg).
	\lb{3.40}
\end{align}
\end{theorem}
\begin{proof}
We prove \eqref{3.40} by induction on $N\in\bbN$.  By \eqref{3.39}, we see that \eqref{3.40} is true for $N=1$.  Suppose \eqref{3.40} holds for some $N\in\bbN$.  Then, 
\begin{align}
&\int_{\bbR^{n}}|x|^{\gamma}|(-\Delta)^{N+1}f|^{2}\,d^{n}x=\int_{\bbR^{n}}|x|^{\gamma}|(-\Delta)^{N}(-\Delta f)|^{2}\,d^{n}x\no\\
&\quad=\int_{\bbR^{n}}|x|^{\gamma-4N}\Bigg|\Bigg[\prod\limits_{j=1}^{N}L\big(n,\gamma-4(j-1)\big)\Bigg](-\Delta f)\Bigg|^{2}\,d^{n}x\no\\
&\qquad+\sum\limits_{j=1}^{N}M\big(n,\gamma-4(j-1)\big)(-\Delta)^{N-j}\left[\prod\limits_{k=1}^{j-1}L\big(n,\gamma-4(k-1)\big)\right](-\Delta f)\no\\
&\quad=\int_{\bbR^{n}}|x|^{\gamma-4N}\Bigg|-\Delta\Bigg(\Bigg[\prod\limits_{j=1}^{N}L\big(n,\gamma-4(j-1)\big)\Bigg]f\Bigg)\Bigg|^{2}\,d^{n}x\no\\
&\qquad+\sum\limits_{j=1}^{N}M\big(n,\gamma-4(j-1)\big)(-\Delta)^{N+1-j}\left[\prod\limits_{k=1}^{j-1}L\big(n,\gamma-4(k-1)\big)\right]f\no\\
&\quad=\int_{\bbR^{n}}|x|^{\gamma-4(N+1)}\Bigg|L(n,\gamma-4N)\Bigg(\Bigg[\prod\limits_{j=1}^{N}L\big(n,\gamma-4(j-1)\big)\Bigg]f\Bigg)\Bigg|^{2}\,d^{n}x\no\\
&\qquad+M(n,\gamma-4N)\Bigg[\prod\limits_{j=1}^{N}L\big(n,\gamma-4(j-1)\big)\Bigg]f\no\\
&\qquad+\sum\limits_{j=1}^{N}M\big(n,\gamma-4(j-1)\big)(-\Delta)^{N+1-j}\left[\prod\limits_{k=1}^{j-1}L\big(n,\gamma-4(k-1)\big)\right]f\no\\
&\quad=\int_{\bbR^{n}}|x|^{\gamma-4(N+1)}\Bigg|\Bigg[\prod\limits_{j=1}^{N+1}L\big(n,\gamma-4(j-1)\big)\Bigg]f\Bigg|^{2}\,d^{n}x\no\\
&\qquad+\sum\limits_{j=1}^{N+1}M\big(n,\gamma-4(j-1)\big)(-\Delta)^{N+1-j}\left[\prod\limits_{k=1}^{j-1}L\big(n,\gamma-4(k-1)\big)\right]f.
	\lb{3.41}
\end{align}
Thus \eqref{3.40} holds for $N+1$, completing the proof.
\end{proof}

\begin{notations}	\lb{n3.18}
Let $n\in\bbN$, $n\geq 2$, $\gamma\in\bbR$, and $f\in C_{0}^{\infty}(\bbR^{n}\backslash \{0\})$.  We write
\begin{equation}
P(n,\gamma,f)=\int_{\bbR^{n}}|x|^{2-n}\left| \partial_r \big[|x|^{(\gamma+n-2)/2}f\big]\right|^{2}\,d^{n}x.
	\lb{3.42}
\end{equation}
\end{notations}

Now we turn to integrated higher odd-order, power-weighted Hardy differential identities:

\begin{theorem}[Integrated, higher odd-order, power-weighted Hardy differential identities] \lb{t3.19}
Let $N,n\in\bbN$, $n\geq 2$, $\gamma\in\bbR$, and $f\in C_{0}^{\infty}(\bbR^{n}\backslash \{0\})$. Then 
\begin{align}
&\int_{\bbR^{n}}|x|^{\gamma} \big|\big(\nabla (-\Delta)^{N}f\big)(x)\big|^{2}\,d^{n}x\no\\
&\quad=4^{-1}(\gamma+n-2)^{2}\int_{\bbR^{n}}|x|^{\gamma-2-4N}\Bigg|\Bigg(\Bigg[\prod\limits_{j=1}^{N}L\big(n,\gamma-2-4(j-1)\big)\Bigg]f\Bigg)(x)\Bigg|^{2}\,d^{n}x\no\\
&\qquad+4^{-1}(\gamma+n-2)^{2}\no\\
&\qquad\quad \times\sum\limits_{j=1}^{N}M\big(n,\gamma-2-4(j-1)\big)\Bigg((-\Delta)^{N-j}\left[\prod\limits_{k=1}^{j-1}L\big(n,\gamma-2-4(k-1)\big)\right]f\Bigg)      \no\\
&\qquad+\int_{\bbR^{n}}|x|^{\gamma-2} \big|\big(\nabla_{\bbS^{n-1}}\big((-\Delta)^{N}f\big)\big)(x)\big|^{2}\,d^{n}x+P\big(n,\gamma,(-\Delta)^{N}f\big).
	\lb{3.43}
\end{align}
\end{theorem}
\begin{proof}
Applying \eqref{3.4} and \eqref{3.40} we obtain
\begin{align}
&\int_{\bbR^{n}}|x|^{\gamma}|\nabla((-\Delta)^{N}f)|^{2}\,d^{n}x\no\\
&\quad=4^{-1}(\gamma+n-2)^{2}\int_{\bbR^{n}}|x|^{\gamma-2}|(-\Delta)^{N}f|^{2}\,d^{n}x+\int_{\bbR^{n}}|x|^{\gamma-2}|\nabla_{\bbS^{n-1}}((-\Delta)^{N}f)|^{2}\,d^{n}x\no\\
&\qquad+P\big(n,\gamma,(-\Delta)^{N}f\big)\no\\
&\quad=4^{-1}(\gamma+n-2)^{2}\Bigg[\int_{\bbR^{n}}|x|^{\gamma-2-4N}\Bigg|\Bigg[\prod\limits_{j=1}^{N}L\big(n,\gamma-2-4(j-1)\big)\Bigg]f\Bigg|^{2}\,d^{n}x\no\\
&\qquad+\sum\limits_{j=1}^{N}M\big(n,\gamma-2-4(j-1)\big)(-\Delta)^{N-j}\left[\prod\limits_{k=1}^{j-1}L\big(n,\gamma-2-4(k-1)\big)\right]f\Bigg]\no\\
&\qquad+\int_{\bbR^{n}}|x|^{\gamma-2}|\nabla_{\bbS^{n-1}}((-\Delta)^{N}f)|^{2}\,d^{n}x+P\big(n,\gamma,(-\Delta)^{N}f\big),
	\lb{3.44}
\end{align}
which is \eqref{3.43}.
\end{proof}

\begin{lemma}	\lb{l3.20}
Let $n\in\bbN$, $n\geq 2$, $\gamma\in\bbR$, and $f\in C_{0}^{\infty}(\bbR^{n}\backslash \{0\})$. Then 
\begin{align}
\int_{\bbR^{n}}|x|^{\gamma}\big|L(n,\gamma)f\big|^{2}\,d^{n}x\geq C(n,\gamma)\int_{\bbR^{n}}|x|^{\gamma}|f(x)|^{2}\,d^{n}x,
	\lb{3.45}
\end{align}
where $C(n,\gamma)$ is as in \eqref{3.22}.
\end{lemma}
\begin{proof}
We have, writing $x=(r,\theta)$ for $x\in\bbR^{n}\backslash \{0\}$,
\begin{align}
\big(L(n,\gamma)f\big)(x)=C_{n,\gamma}f(x)+(-\Delta_{\bbS^{n-1}}f)(x)=\sum\limits_{j=0}^{\infty}\sum\limits_{\ell=1}^{m(\lambda_{j})}(C_{n,\gamma}+\lambda_{j})F_{f,j,\ell}(r)\varphi_{j,\ell}(\theta).
	\lb{3.46}
\end{align}
Thus,
\begin{align}
&\int_{\bbR^{n}}|x|^{\gamma}\big|L(n,\gamma)f\big|^{2}\,d^{n}x\no\\
&\quad=\int_{0}^{\infty}\int_{\bbS^{n-1}}r^{\gamma}\Bigg|\sum\limits_{j=0}^{\infty}\sum\limits_{\ell=1}^{m(\lambda_{j})}(C_{n,\gamma}+\lambda_{j})F_{f,j,\ell}(r)\varphi_{j,\ell}(\theta)\Bigg|^{2}\,d^{n-1}\omega(\theta)r^{n-1}\,dr\no\\
&\quad=\int_{0}^{\infty}r^{\gamma}\Bigg[\sum\limits_{j=0}^{\infty}\sum\limits_{\ell=1}^{m(\lambda_{j})}(C_{n,\gamma}+\lambda_{j})^{2}|F_{f,j,\ell}(r)|^{2}\Bigg]r^{n-1}\,dr\no\\
&\quad\geq C(n,\gamma)\int_{0}^{\infty}r^{\gamma}\Bigg[\sum\limits_{j=0}^{\infty}\sum\limits_{\ell=1}^{m(\lambda_{j})}|F_{f,j,\ell}(r)|^{2}\Bigg]r^{n-1}\,dr\no\\
&\quad=C(n,\gamma)\int_{0}^{\infty}\int_{\bbS^{n-1}}r^{\gamma}\Bigg|\sum\limits_{j=0}^{\infty}\sum\limits_{\ell=1}^{m(\lambda_{j})}F_{f,j,\ell}(r)\varphi_{j,\ell}(\theta)\Bigg|^{2}\,d^{n-1}\omega(\theta)r^{n-1}\,dr\no\\
&\quad=C(n,\gamma)\int_{\bbR^{n}}|x|^{\gamma}|f(x)|^{2}\,d^{n}x.
	\lb{3.47}
\end{align}
\end{proof}

This naturally yields the higher-order, power-weighted Hardy (and Rellich) inequalities in the form:

\begin{corollary}[Higher-order power-weighted Hardy inequalities]	\lb{c3.21}
Let $N,n\in\bbN$, $n\geq 2$, $\gamma\in\bbR$, and $f\in C_{0}^{\infty}(\bbR^{n}\backslash \{0\})$. Then 
\begin{align}
\int_{\bbR^{n}}|x|^{\gamma} \big|\big((-\Delta)^{N}f\big)(x)\big|^{2}\,d^{n}x\geq\Bigg[\prod\limits_{j=1}^{N}C\big(n,\gamma-4(j-1)\big)\Bigg]\int_{\bbR^{n}}|x|^{\gamma-4N}|f(x)|^{2}\,d^{n}x,     \lb{3.48}
\end{align}
and
\begin{align}
&\int_{\bbR^{n}}|x|^{\gamma} \big|\big(\nabla (-\Delta)^{N}f\big)(x)\big|^{2}\,d^{n}x    \lb{3.49} \\
&\quad\geq 4^{-1}(\gamma+n-2)^{2}\Bigg[\prod\limits_{j=1}^{N}C\big(n,\gamma-2-4(j-1)
\big)\Bigg]\int_{\bbR^{n}}|x|^{\gamma-2-4N}|f(x)|^{2}\,d^{n}x.     \no 
\end{align}
\end{corollary}
\begin{proof}
This corollary follows directly from \eqref{3.40}, \eqref{3.43}, \eqref{3.37}, \eqref{3.38}, \eqref{3.42}, and \eqref{3.45}.
\end{proof}

\begin{remark}	\lb{r3.22}
Corollary~\ref{c3.21} was proved in \cite[Theorems~4.7 and 4.8]{GP25}. For variants of the higher-order, power-weighted Hardy-type inequalities \eqref{3.48} and \eqref{3.49} see also \cite{Ba07},  \cite{Be09}, \cite{DH98}, \cite{Ga06}, \cite{GM11}, \cite[Part~2]{GM13}, \cite{Mu14}, \cite{Ow99}, \cite{TZ07}, and the literature cited therein. 
\hfill$\diamond$
\end{remark}

Finally, we also state the following higher-order power-weighted Hardy--Rellich-type inequalities:

\begin{corollary}[Higher-order power-weighted Hardy--Rellich-type inequalities]	\lb{c3.24}
Let $M, N,n\in\bbN$, $n\geq 2$, $M < N$, $\gamma\in\bbR$, and $f\in C_{0}^{\infty}(\bbR^{n}\backslash \{0\})$. Then 
\begin{align}
& \int_{\bbR^{n}}|x|^{\gamma} \big|\big((-\Delta)^{N}f\big)(x)\big|^{2}\,d^{n}x     \lb{3.50} \\
& \quad \geq\Bigg[\prod\limits_{j=1}^{N-M}C\big(n,\gamma-4(j-1)\big)\Bigg]\int_{\bbR^{n}}|x|^{\gamma-4(N-M)} \big|\big((-\Delta)^Mf\big)(x)\big|^{2}\,d^{n}x,    \no \\
&\int_{\bbR^{n}}|x|^{\gamma} \big|\big((-\Delta)^{N}f\big)(x)\big|^{2}\,d^{n}x    \no\\
&\quad\geq \Bigg[\prod\limits_{j=1}^{N-M-1}C\big(n,\gamma-4(j-1)
\big)\Bigg] A(n,\gamma-4(N-M-1))    \no \\
& \qquad \, \times \int_{\bbR^{n}}|x|^{\gamma-4(N-M)+2} \big|\big(\nabla (-\Delta)^M f\big)(x)\big|^{2}\,d^{n}x,   \lb{3.51} \\
\intertext{and} 
&\int_{\bbR^{n}}|x|^{\gamma} \big|\big(\nabla(-\Delta)^{N}f\big)(x)\big|^{2}\,d^{n}x    \no\\
&\quad\geq 4^{-1} (n+\gamma-2)^2 \Bigg[\prod\limits_{j=1}^{N-M-1}C\big(n,\gamma-2-4(j-1)
\big)\Bigg] A(n,\gamma-4(N-M)+2)    \no \\
& \qquad \, \times \int_{\bbR^{n}}|x|^{\gamma-4(N-M)} \big|\big(\nabla (-\Delta)^M f\big)(x)\big|^{2}\,d^{n}x.   \lb{3.52} 
\end{align}
\end{corollary}
\begin{proof}
Applying \eqref{3.48} with $f$ replaced by $(-\Delta)^Mf$ yields
\begin{align}
& \int_{\bbR^n} |x|^{\gamma} \big|(-\Delta)^Nf\big|^2 \, d^n x 
= \int_{\bbR^n} |x|^{\gamma} \big|(-\Delta)^{N-M}\big((-\Delta)^M f\big)\big|^2 \, d^n x    \no \\
& \quad \geq \Bigg[\prod_{j=1}^{N-M} C(n,\gamma-4(j-1))\Bigg] 
\int_{\bbR^n} |x|^{\gamma-4(N-M)} \big|(-\Delta)^Mf\big|^2 \, d^n x,
\end{align}
implying \eqref{3.50}. 

Next, consider 
\begin{align}
& \int_{\bbR^n} |x|^{\gamma} \big|(-\Delta)^Nf\big|^2 \, d^n x 
= \int_{\bbR^n} |x|^{\gamma} \big|(-\Delta)^{N-M-1}\big((-\Delta)^{M+1} f\big)\big|^2 \, d^n x    \no \\
& \quad \geq \Bigg[\prod_{j=1}^{N-M-1} C(n,\gamma-4(j-1))\Bigg] 
\int_{\bbR^n} |x|^{\gamma-4(N-M-1)} \big|(-\Delta)\big((-\Delta)^Mf\big)\big|^2 \, d^n x     \no\\
& \quad \geq \Bigg[\prod_{j=1}^{N-M-1} C(n,\gamma-4(j-1))\Bigg] A(n,\gamma-4(N-M)+4)   \no \\
& \qquad \, \times \int_{\bbR^n} |x|^{\gamma-4(N-M)+2} \big|\nabla \big((-\Delta)^Mf\big)\big|^2 \, d^n x,  
\end{align}
which yields \eqref{3.51}. 

To prove \eqref{3.52} one combines Corollary~\ref{c3.4a} and \eqref{3.51} to obtain 
\begin{align}
& \int_{\bbR^n} |x|^{\gamma} \big|\nabla(-\Delta)^Nf\big|^2 \, d^n x 
\geq 4^{-1} (n+\gamma-2)^2 \int_{\bbR^n} |x|^{\gamma-2} \big|(-\Delta)^N f\big|^2 \, d^n x    \no \\
& \quad \geq 4^{-1} (n+\gamma-2)^2 \Bigg[\prod_{j=1}^{N-M-1} C(n,\gamma-2-4(j-1))\Bigg] A(n,\gamma-4(N-M)+2)   \no \\
& \qquad \times \int_{\bbR^n} |x|^{\gamma-4(N-M)} \big|\nabla (-\Delta)^Mf\big|^2 \, d^n x,  
\end{align}
which is \eqref{3.52}. 
\end{proof}

\section{Integrated Versions of the Higher-Order, Power-Weighted Machihara--Ozawa--Wadade-Type Differential Identities}	\lb{s4}

In this section we present our second set of one-dimensional differential identities (Theorems~\ref{t4.3}, \ref{t4.11}, \ref{t4.21}, \ref{t4.25}, and \ref{t4.28}). Using the differential identity in Theorem~\ref{t4.3}, we extend some integral identities and integral inequalities proved for the Laplacian by Machihara, Ozawa, and Wadade in \cite[Theorem~1.2 and Corollary~1.3]{MOW17} to all dimensions $n \geq 2$ (the cases $n=2,3,4$ are new) and to the power-weighted case (see Theorem~\ref{t4.4} and Corollary~\ref{c4.6}). Using a well-known result in the field of hyper-Bessel operators (see, for example, \cite[ p.~984]{Ki14}), we then prove the differential identities in Theorems~\ref{t4.11}, \ref{t4.21}, \ref{t4.25}, and \ref{t4.28}. These differential identities enable us to prove higher-order and power-weighted analogues of the integral identities and integral inequalities in \cite[Theorem~1.2 and Corollary~1.3]{MOW17}. 

\begin{lemma}	\lb{l4.1} ${}$ \\[1mm] 
$(i)$ \, Let $\nu,\,\mu,\,w\in C^{\infty}\big((0,\infty)\big)$ satisfy
	\begin{align}
	\nu(r)>0,\,\mu(r)>0,\,w(r)>0,\quad r>0.
		\lb{4.1}
	\end{align}
	Then, for all real-valued $g\in C^{\infty}\big((0,\infty)\big)$,
	\begin{align}
	g'(\nu g)'\mu w=d_r\big[2^{-1}g^{2}\nu'\mu w\big]-2^{-1}g^{2}d_r[\nu'\mu w]+\nu(g')^{2}\mu w.
		\lb{4.2}
	\end{align}
$(ii)$ Let $n\in\bbN$, $n\geq 2$, and $\gamma\in\bbR$.  Then, for all real-valued $g\in C^{\infty}\big((0,\infty)\big)$,
	\begin{align}
	g'\big(r^{\gamma-2}g\big)'r^{n-1}&=d_r\big[2^{-1}(2-n)r^{\gamma+n-4}g^{2}\big]+4^{-1}(\gamma+n-4)(n-\gamma)r^{\gamma+n-5}g^{2}\no\\
	&\quad+r\left|d_r\big[r^{(\gamma+n-4)/2}g\big]\right|^{2}.
		\lb{4.3}
	\end{align}
$(iii)$~Let $n\in\bbN$, $n\geq 2$, and $\gamma\in\bbR$.  Then, for all real-valued $g\in C^{\infty}\big((0,\infty)\big)$,
	\begin{align}
	&r^{\gamma+n-1}\left[-r^{1-n}d_r\left[r^{n-1} d_r g\right]\right](r^{-2}g)\no\\
	&\quad=d_r\big[2^{-1}(2-n)r^{\gamma+n-4}g^{2}-r^{\gamma+n-3}gg'\big]+4^{-1}(\gamma+n-4)(n-\gamma)r^{\gamma+n-5}g^{2}\no\\
	&\qquad+r\left|d_r\big[r^{(\gamma+n-4)/2} g \big]\right|^{2}.
		\lb{4.4}
	\end{align}
\end{lemma}
\begin{proof}
Let $g\in C^{\infty}\big((0,\infty)\big)$ be real-valued.  Then
\begin{align}
gg'\nu'\mu w&=d_r\big[g(g\nu'\mu w)\big]-gd_r\big[g\nu'\mu w\big]\no\\
&=d_r\big[g^{2}\nu'\mu w\big]-g\left[g'\nu'\mu w+gd_r\big[\nu'\mu w\big]\right]\no\\
&=d_r\big[g^{2}\nu'\mu w\big]-gg'\nu'\mu w-g^{2}d_r\big[\nu'\mu w\big].
	\lb{4.5}
\end{align}
Therefore,
\begin{align}
2gg'\nu'\mu w=d_r\big[g^{2}\nu'\mu w\big]-g^{2}d_r\big[\nu'\mu w\big],
	\lb{4.6}
\end{align}
and hence,
\begin{align}
g'(\nu g)'\mu w&=g'(\nu' g+\nu g')\mu w=gg'\nu'\mu w+\nu(g')^{2}\mu w\no\\
&=d_r\big[2^{-1}g^{2}\nu'\mu w\big]-2^{-1}g^{2}d_r\big[\nu'\mu w\big]+\nu(g')^{2}\mu w.
	\lb{4.7}
\end{align}
To prove \eqref{4.3} we put
\begin{align}
w(r)=r^{n-\gamma-1},\,\mu(r)=r^{\gamma},\,\nu(r)=r^{\gamma-2},\quad r>0,
	\lb{4.8}
\end{align}
in \eqref{4.2}:
\begin{align}
g'\big(r^{\gamma-2}g\big)'r^{n-1}&=d_r\big[2^{-1}g^{2}(\gamma-2)r^{\gamma+n-4}\big]-2^{-1}g^{2}d_r\big[(\gamma-2)r^{\gamma+n-4}\big]\no\\
&\qquad+(g')^{2}r^{\gamma+n-3}\no\\
&=d_r\big[2^{-1}(\gamma-2)g^{2}r^{\gamma+n-4}\big]-2^{-1}(\gamma-2)(\gamma+n-4)g^{2}r^{\gamma+n-5}\no\\
&\quad+4^{-1}(\gamma+n-4)^{2}r^{\gamma+n-5}g^{2}+r\left|d_r\big[r^{(\gamma+n-4)/2}g\big]\right|^{2}\no\\
&\quad+d_r\big[2^{-1}(4-\gamma-n)r^{\gamma+n-4}g^{2}\big]\no\\
&=d_r\big[2^{-1}(2-n)r^{\gamma+n-4}g^{2}\big]+4^{-1}(\gamma+n-4)(n-\gamma)r^{\gamma+n-5}g^{2}\no\\
&\quad+r\left|d_r\big[r^{(\gamma+n-4)/2}g\big]\right|^{2}.
	\lb{4.9}
\end{align}
To prove \eqref{4.4}, one has, by \eqref{4.3},
\begin{align}
&r^{\gamma+n-1}\left[-r^{1-n}d_r\big[r^{n-1}g'\big]\right]\big(r^{-2}g\big)=-d_r\big[r^{n-1}g'\big]\big(r^{\gamma-2}g\big)\no\\
&\quad=-d_r\big[r^{\gamma+n-3}gg'\big]+g'\big(r^{\gamma-2}g\big)'r^{n-1}  \no\\
&\quad=d_r\big[2^{-1}(2-n)r^{\gamma+n-4}g^{2}-r^{\gamma+n-3}gg'\big]+4^{-1}(\gamma+n-4)(n-\gamma)r^{\gamma+n-5}g^{2}\no\\
&\qquad+r\left|d_r\big[r^{(\gamma+n-4)/2}g\big]\right|^{2}.
	\lb{4.10}
\end{align}
\end{proof}

\begin{notations}	\lb{n4.2}
Let $n\in\bbN$, $n\geq 2$.  Then we write
\begin{equation}
(-\Delta_{R,1}f)(r)=-r^{1-n}d_r\left[r^{n-1}d_r f\right],\quad f\in C^{\infty}\big((0,\infty)\big),\; r>0,
	\lb{4.11}
\end{equation}
and
\begin{equation}
(-\Delta_{R}f)(r,\theta)=-r^{1-n} \partial_r \left[r^{n-1}\partial_r f\right],\quad 
f \in C^{\infty}(\bbR^{n}\backslash \{0\}), \; (r,\theta)\in\bbR^{n}\backslash \{0\}. 
	\lb{4.12}
\end{equation}
\end{notations}

\begin{theorem}	\lb{t4.3}
Let $n\in\bbN$, $n\geq 2$, $\gamma\in\bbR$, $\lambda\geq 0$, and $f\in C^{\infty}\big((0,\infty)\big)$ be real-valued.  Then
\begin{align}
&r^{\gamma+n-1}|(-\Delta_{R,1}f)+\lambda r^{-2}f|^{2}\no\\
&\quad=r^{\gamma+n-1}\Big((-\Delta_{R,1}f)^{2}+\lambda^{2}\big(r^{-2}f\big)^{2}\Big)\no\\
&\qquad+2\lambda\Bigg[d_r\big[2^{-1}(2-n)r^{\gamma+n-4}f^{2}-r^{\gamma+n-3}ff'\big]\no\\
&\qquad+4^{-1}(\gamma+n-4)(n-\gamma)r^{\gamma+n-5}f^{2}+r\left|d_r\big[r^{(\gamma+n-4)/2}f\big]\right|^{2}\Bigg].
	\lb{4.13}
\end{align}
\end{theorem}
\begin{proof}
\eqref{4.13} follows directly from \eqref{4.4}.
\end{proof}

We are thus led to the following integrated version of the power-weighted Machi-- hara--Ozawa--Wadade differential identity: 

\begin{theorem}[Integrated power-weighted Machihara--Ozawa--Wadade differential identity]	\lb{t4.4}
Let $n\in\bbN$, $n\geq 2$, $\gamma\in\bbR$, and $f\in C_{0}^{\infty}(\bbR^{n}\backslash \{0\})$. Then 
\begin{align}
& \int_{\bbR^{n}}|x|^{\gamma}|(-\Delta f)(x)|^{2}\,d^{n}x = \int_{\bbR^{n}}|x|^{\gamma}|(-\Delta_{R}f)(x)|^{2}\,d^{n}x \no \\
& \quad +\int_{\bbR^{n}}|x|^{\gamma}\big|r^{-2}(-\Delta_{\bbS^{n-1}}f)(x)\big|^{2}\,d^{n}x\no\\
&\quad+2^{-1}(\gamma+n-4)(n-\gamma)\int_{\bbR^{n}}|x|^{\gamma-4}|(\nabla_{\bbS^{n-1}}f)(x)|^{2}\,d^{n}x\no\\
&\quad+2\int_{\bbR^{n}}|x|^{2-n}\left|\left(\nabla_{\bbS^{n-1}}\left( \partial_r \big[|x|^{(\gamma+n-4)/2} 
f\big]\right)\right)(x)\right|^{2}\,d^{n}x.   \lb{4.14}
\end{align}
\end{theorem}
\begin{proof}
It suffices to prove \eqref{4.14} for real-valued $f\in C_{0}^{\infty}(\bbR^{n}\backslash \{0\})$.  For such an $f$ we have
\begin{align}
& \int_{\bbR^{n}}|x|^{\gamma}|-\Delta f|^{2}\,d^{n}x=\int_{\bbR^{n}}|x|^{\gamma}\big|-\Delta_{R}f+r^{-2}(-\Delta_{\bbS^{n-1}}f)\big|^{2}\,d^{n}x  \no\\
&\quad =\int_{\bbR^{n}}|x|^{\gamma}|-\Delta_{R}f|^{2}\,d^{n}x+\int_{\bbR^{n}}|x|^{\gamma}\big|r^{-2}(-\Delta_{\bbS^{n-1}}f)\big|^{2}\,d^{n}x\no\\
&\qquad+2\int_{\bbR^{n}}|x|^{\gamma}(-\Delta_{R}f)\big(r^{-2}(-\Delta_{\bbS^{n-1}}f)\big)\,d^{n}x.
	\lb{4.15}
\end{align}
By Corollary~\ref{c2.6} one has
\begin{align}
&\int_{\bbR^{n}}|x|^{\gamma}(-\Delta_{R}f)\big(r^{-2}(-\Delta_{\bbS^{n-1}}f)\big)\,d^{n}x\no\\
&\quad=\int_{0}^{\infty}\int_{\bbS^{n-1}}r^{\gamma}\Bigg[\sum\limits_{j=0}^{\infty}\sum\limits_{\ell=1}^{m(\lambda_{j})}(-\Delta_{R,1}F_{f,j,\ell})\varphi_{j,\ell}\Bigg]\no\\
&\hspace*{2.9cm} \times r^{-2}\Bigg[\sum\limits_{j=0}^{\infty}\sum\limits_{\ell=1}^{m(\lambda_{j})}\lambda_{j}F_{f,j,\ell}\varphi_{j,\ell}\Bigg]\,d^{n-1}\omega(\theta)r^{n-1}\,dr\no\\
&\quad=\int_{0}^{\infty}\sum\limits_{j=0}^{\infty}\sum\limits_{\ell=1}^{m(\lambda_{j})}\lambda_{j}r^{\gamma+n-1}(-\Delta_{R,1}F_{f,j,\ell})\big(r^{-2}F_{f,j,\ell}\big)\,dr.
	\lb{4.16}
\end{align}
Now
\begin{align}
&\int_{0}^{\infty}\sum\limits_{j=0}^{\infty}\sum\limits_{\ell=1}^{m(\lambda_{j})}\big|\lambda_{j}r^{\gamma+n-1}(-\Delta_{R,1}F_{f,j,\ell})\big(r^{-2}F_{f,j,\ell}\big)\big|\,dr\no\\
&\quad\leq\int_{0}^{\infty}r^{\gamma-2}\Bigg[\sum\limits_{j=0}^{\infty}\sum\limits_{\ell=1}^{m(\lambda_{j})}|-\Delta_{R,1}F_{f,j,\ell}|^{2}\Bigg]^{1/2}\Bigg[\sum\limits_{j=0}^{\infty}\sum\limits_{\ell=1}^{m(\lambda_{j})}|\lambda_{j}F_{f,j,\ell}|^{2}\Bigg]^{1/2}r^{n-1}\,dr\no\\
&\quad\leq\int_0^{\infty}r^{\gamma-2}\no\\
&\qquad\quad \times\Bigg(2^{-1}\Bigg[\sum\limits_{j=0}^{\infty}\sum\limits_{\ell=1}^{m(\lambda_{j})}|-\Delta_{R,1}F_{f,j,\ell}|^{2}\Bigg]+2^{-1}\Bigg[\sum\limits_{j=0}^{\infty}\sum\limits_{\ell=1}^{m(\lambda_{j})}|\lambda_{j}F_{f,j,\ell}|^{2}\Bigg]\Bigg)r^{n-1}\,dr\no\\
&\quad=2^{-1}\int_{0}^{\infty}\int_{\bbS^{n-1}}r^{\gamma-2}\Bigg|\sum\limits_{j=0}^{\infty}\sum\limits_{\ell=1}^{m(\lambda_{j})}(-\Delta_{R,1}F_{f,j,\ell})\varphi_{j,\ell}\Bigg|^{2}\,d^{n-1}\omega(\theta)r^{n-1}\,dr\no\\
&\qquad+2^{-1}\int_{0}^{\infty}\int_{\bbS^{n-1}}r^{\gamma-2}\Bigg|\sum\limits_{j=0}^{\infty}\sum\limits_{\ell=1}^{m(\lambda_{j})}\lambda_{j}F_{f,j,\ell}\varphi_{j,\ell}\Bigg|^{2}\,d^{n-1}\omega(\theta)r^{n-1}\,dr\no\\
&\quad=2^{-1}\int_{\bbR^{n}}|x|^{\gamma-2}|-\Delta_{R}f|^{2}\,d^{n}x+2^{-1}\int_{\bbR^{n}}|x|^{\gamma-2}|-\Delta_{\bbS^{n-1}}f|^{2}\,d^{n}x<\infty.
	\lb{4.17}
\end{align}
Thus we can change the order of integration and summation in the last line of \eqref{4.16} and apply \eqref{4.4} to obtain
\begin{align}
&\int_{\bbR^{n}}|x|^{\gamma}(-\Delta_{R}f)\big(r^{-2}(-\Delta_{\bbS^{n-1}}f)\big)\,d^{n}x\no\\
&\quad=\sum\limits_{j=0}^{\infty}\sum\limits_{\ell=1}^{m(\lambda_{j})}\lambda_{j}\int_{0}^{\infty}r^{\gamma+n-1}(-\Delta_{R,1}F_{f,j,\ell})\big(r^{-2}F_{f,j,\ell}\big)\,dr\no\\
&\quad=\sum\limits_{j=0}^{\infty}\sum\limits_{\ell=1}^{m(\lambda_{j})}\lambda_{j}\int_{0}^{\infty}\Bigg[4^{-1}(\gamma+n-4)(n-\gamma)r^{\gamma+n-5}F_{f,j,\ell}^{2}\no\\
&\qquad+r\left|d_r\big[r^{(\gamma+n-4)/2}F_{f,j,\ell}\big]\right|^{2}\Bigg]\,dr\no\\
&\quad=4^{-1}(\gamma+n-4)(n-\gamma)\int_{0}^{\infty}\sum\limits_{j=0}^{\infty}\sum\limits_{\ell=1}^{m(\lambda_{j})}\lambda_{j}r^{\gamma+n-5}F_{f,j,\ell}^{2}\,dr\no\\
&\qquad+\int_{0}^{\infty}\sum\limits_{j=0}^{\infty}\sum\limits_{\ell=1}^{m(\lambda_{j})}\lambda_{j}r\left|d_r\big[r^{(\gamma+n-4)/2}F_{f,j,\ell}\big]\right|^{2}\,dr\no\\
&\quad=4^{-1}(\gamma+n-4)(n-\gamma)\int_{0}^{\infty}\int_{\bbS^{n-1}}r^{\gamma-4}\Bigg[\sum\limits_{j=0}^{\infty}\sum\limits_{\ell=1}^{m(\lambda_{j})}\lambda_{j}F_{f,j,\ell}\varphi_{j,\ell}\Bigg]\no\\
&\qquad\quad \times\Bigg[\sum\limits_{j=0}^{\infty}\sum\limits_{\ell=1}^{m(\lambda_{j})}F_{f,j,\ell}\varphi_{j,\ell}\Bigg]\,d^{n-1}\omega(\theta)r^{n-1}\,dr\no\\
&\qquad+\int_{0}^{\infty}\int_{\bbS^{n-1}}r^{2-n}\Bigg[\sum\limits_{j=0}^{\infty}\sum\limits_{\ell=1}^{m(\lambda_{j})}\lambda_{j}\left(d_r\big[r^{(\gamma+n-4)/2}F_{f,j,\ell}\big]\right)\varphi_{j,\ell}\Bigg]\no\\
&\qquad\quad \times\Bigg[\sum\limits_{j=0}^{\infty}\sum\limits_{\ell=1}^{m(\lambda_{j})}\left(d_r\big[r^{(\gamma+n-4)/2}F_{f,j,\ell}\big]\right)\varphi_{j,\ell}\Bigg]\,d^{n-1}\omega(\theta)r^{n-1}\,dr\no\\
&\quad=4^{-1}(\gamma+n-4)(n-\gamma)\int_{0}^{\infty}\int_{\bbS^{n-1}}r^{\gamma-4}(-\Delta_{\bbS^{n-1}}f)f\,d^{n-1}\omega(\theta)r^{n-1}\,dr\no\\
&\qquad+\int_{0}^{\infty}\int_{\bbS^{n-1}}r^{2-n}\left|-\Delta_{\bbS^{n-1}}\left( \partial_r \big[r^{(\gamma+n-4)/2}f\big]\right)\left( \partial_r \big[r^{(\gamma+n-4)/2}f\big]\right)\right|\no\\
&\qquad\times d^{n-1}\omega(\theta)r^{n-1}\,dr\no\\
&\quad=4^{-1}(\gamma+n-4)(n-\gamma)\int_{\bbR^{n}}|x|^{\gamma-4}|\nabla_{\bbS^{n-1}}f|^{2}\,d^{n}x\no\\
&\qquad+\int_{\bbR^{n}}|x|^{2-n}\left|\nabla_{\bbS^{n-1}}\left( \partial_r \big[r^{(\gamma+n-4)/2}f\big]\right)\right|^{2}\,d^{n}x.
	\lb{4.18}
\end{align}
The theorem now follows from \eqref{4.15} and \eqref{4.18}.
\end{proof}

\begin{remark}	\lb{r4.5}
If $\gamma=0$ and $n\geq 5$, then an integrated differential identity similar to \eqref{4.14} was proved in \cite[Theorem~1.2]{MOW17}.
\hfill$\diamond$
\end{remark}

Theorem~\ref{t4.4} naturally implies the following inequality:

\begin{corollary}	\lb{c4.6}
Let $n\in\bbN$, $n\geq 2$, $\gamma\in[4-n,n]$, and $f\in C_{0}^{\infty}(\bbR^{n}\backslash \{0\})$. Then 
\begin{equation}
\int_{\bbR^{n}}|x|^{\gamma}|(-\Delta f)(x)|^{2}\,d^{n}x\geq\int_{\bbR^{n}}|x|^{\gamma}|(-\Delta_{R}f)(x)|^{2}\,d^{n}x. 
\lb{4.19}
\end{equation} 
\end{corollary}
\begin{proof}
If $\gamma\in[4-n,n]$, then $(\gamma+n-4)(n-\gamma)\geq 0$.  Thus, all terms on the right side of \eqref{4.14} are non-negative and \eqref{4.19} follows.
\end{proof}

\begin{remark}	\lb{r4.7}
If $\gamma=0$ and $n\geq 5$, then \eqref{4.19} was proved in \cite[Corollary~1.3]{MOW17}.
\hfill$\diamond$
\end{remark}

We next develop one-dimensional differential identities which will lead to higher-order and power-weighted analogues of Theorem~\ref{t4.4} and Corollary~\ref{c4.6} above. First, we need a result from the field of hyper-Bessel operators:
\begin{lemma}[see {\cite[p.~984]{Ki14}}]	\lb{l4.8}
Let $N\in\bbN$, $N\geq 2$, and $\alpha_{0},\alpha_{1},\ldots,\alpha_{N}\in\bbR$.  Put
\begin{align}
\beta=N-(\alpha_{0}+\alpha_{1}+\ldots+\alpha_{N}),
	\lb{4.20}
\end{align}
and, for $1\leq k\leq N$, put
\begin{align}
P_{k}=\alpha_{k}+\ldots+\alpha_{N}-N+k.
	\lb{4.21}
\end{align}
Then
\begin{align}
r^{\alpha_{0}}d_rr^{\alpha_{1}}d_r\ldots r^{\alpha_{N-1}}d_r r^{\alpha_{N}}=r^{-\beta}\left(rd_r+P_{1}\right)\left(rd_r+P_{2}\right)\ldots\left(rd_r+P_{N}\right).
	\lb{4.22}
\end{align}
\end{lemma}

\begin{lemma}	\lb{l4.9}
Let $a,b\in\bbR$, and $f\in C^{\infty}\big((0,\infty)\big)$. Then 
\begin{align}
\left(rd_r+a\right)\left(rd_r+b\right)f=\left(rd_r+b\right)\left(rd_r+a\right)f.
	\lb{4.23}
\end{align}
\end{lemma}
\begin{proof}
By direct computation one infers
\begin{align}
\left(rd_r+a\right)\left(rd_r+b\right)f&=\left(rd_r+b\right)\left(rd_r+a\right)f\no\\
&=r^{2}f''+(a+b+1)rf'+abf.
	\lb{4.24}
\end{align}
\end{proof}

\begin{corollary}	\lb{c4.10}
Let $n\in\bbN$, $n\geq 2$, $\gamma\in\bbR$, and $f\in C^{\infty}\big((0,\infty)\big)$ real-valued. Then 
\begin{align}
d_r\big[r^{-2}f\big]&=r^{-3}\left(rd_r-2\right)f,
	\lb{4.25}\\
-\Delta_{R,1}f&=-r^{-2}\left(rd_r+n-2\right)\left(rd_r\right)f,
	\lb{4.26}\\
d_r\big[-\Delta_{R,1}f\big]&=-r^{-3}\left(rd_r+n-2\right)\left(rd_r\right)\left(rd_r-2\right)f\no\\
&=r^{-1}(-\Delta_{R,1})\left(rd_r-2\right)f,
	\lb{4.27}
\end{align}
and
\begin{align}
&r^{\gamma+n-1}\left(d_r\big[-\Delta_{R,1}f\big]\right)\left(d_r\big[r^{-2}f\big]\right)\no\\
&\quad=d_r\Big\{2^{-1}(2-n)r^{\gamma+n-6}\left[\left(rd_r-2\right)f\right]^{2}\no\\
&\qquad-r^{\gamma+n-5}\left[\left(rd_r-2\right)f\right]\left[d_r\left(rd_r-2\right)f\right]\Big\}\no\\
&\qquad+4^{-1}(\gamma+n-6)(n+2-\gamma)r^{\gamma+n-7}\left[\left(rd_r-2\right)f\right]^{2}\no\\
&\qquad+r\left|d_r\left[r^{(\gamma+n-6)/2}\left[\left(rd_r-2\right)f\right]\right]\right|^{2}.
	\lb{4.28}
\end{align}
\end{corollary}
\begin{proof}
\eqref{4.25} is clear.  To prove \eqref{4.26} we apply Lemma~\ref{l4.8} to
\begin{align}
-\Delta_{R,1}=-r^{1-n}d_rr^{n-1}d_rr^{0},
	\lb{4.29}
\end{align}
with
\begin{align}
N=2,\,\alpha_{0}=1-n,\,\alpha_{1}=n-1,\,\alpha_{2}=0.
	\lb{4.30}
\end{align}
Then,
\begin{align}
\beta&=2-(1-n+n-1+0)=2,\no\\
P_{1}&=n-1+0-2+1=n-2,\no\\
P_{2}&=0-2+2=0.
	\lb{4.31}
\end{align}
Hence,
\begin{align}
-\Delta_{R,1}=-r^{-2}\left(rd_r+n-2\right)\left(rd_r\right).
	\lb{4.32}
\end{align}
To prove \eqref{4.27} we apply Lemma~\ref{l4.8} to
\begin{align}
d_r\big[-\Delta_{R,1}\big]=-r^{0}d_rr^{1-n}d_rr^{n-1}d_rr^{0},
	\lb{4.33}
\end{align}
with
\begin{align}
N=3,\,\alpha_{0}=0,\,\alpha_{1}=1-n,\,\alpha_{2}=n-1,\,\alpha_{3}=0.
	\lb{4.34}
\end{align}
Then,
\begin{align}
\beta&=3-(0+1-n+n-1+0)=3,\no\\
P_{1}&=1-n+n-1+0-3+1=-2,\no\\
P_{2}&=n-1+0-3+2=n-2,\no\\
P_{3}&=0-3+3=0.
	\lb{4.35}
\end{align}
Hence,
\begin{align}
d_r\big[-\Delta_{R,1}\big]&=-r^{-3}\left(rd_r-2\right)\left(rd_r+n-2\right)\left(rd_r\right)\no\\
&=-r^{-1}\left[r^{-2}\left(rd_r+n-2\right)\left(rd_r\right)\right]\left(rd_r-2\right)\no\\
&=r^{-1}(-\Delta_{R,1})\left(rd_r-2\right).
	\lb{4.36}
\end{align}
To prove \eqref{4.28} let $f\in C^{\infty}\big((0,\infty)\big)$ and put
\begin{align}
g=\left(rd_r-2\right)f.
	\lb{4.37}
\end{align}
Applying \eqref{4.25}, \eqref{4.26}, \eqref{4.27}, and \eqref{4.4}, one gets
\begin{align}
&r^{\gamma+n-1}\left[d_r(-\Delta_{R,1}f)\right]\left[d_r\big(r^{-2}f\big)\right]\no\\
&\quad=r^{\gamma+n-1}\left[r^{-1}(-\Delta_{R,1})\left(rd_r-2\right)f\right]r^{-3}\left(rd_r-2\right)f\no\\
&\quad=r^{(\gamma-2)+n-1}(-\Delta_{R,1}g)\big(r^{-2}g\big)\no\\
&\quad=d_r\Big[2^{-1}(2-n)r^{\gamma+n-6}g^{2}-r^{\gamma+n-5}gg'\Big]+4^{-1}(\gamma+n-6)(n+2-\gamma)r^{\gamma+n-7}g^{2}\no\\
&\qquad+r\left|d_r\big[r^{(\gamma+n-6)/2}g\big]\right|^{2},
	\lb{4.38}
\end{align}
which is \eqref{4.28}.
\end{proof}

\begin{theorem}	\lb{t4.11}
Let $n\in\bbN$, $n\geq 2$, $\gamma\in\bbR$, $\lambda\geq 0$, and $f\in C^{\infty}\big((0,\infty)\big)$ real-valued. Then 
\begin{align}
&r^{\gamma+n-1}\left|d_r\big[-\Delta_{R,1}f\big]+\lambda d_r\big[r^{-2}f\big]\right|^{2}\no\\
&\quad=r^{\gamma+n-1}\left|d_r\big[-\Delta_{R,1} f\big]\right|^{2}+\lambda^{2}r^{\gamma+n-1}\left|d_r\big[r^{-2}f\big]\right|^{2}\no\\
&\qquad+2\lambda d_r\Big[2^{-1}(2-n)r^{\gamma+n-6}\left[\left(rd_r-2\right)f\right]^{2}\no\\
&\qquad-r^{\gamma+n-5}\left[\left(rd_r-2\right)f\right]\left[d_r\left(rd_r-2\right)f\right]\Big]\no\\
&\qquad+2^{-1}\lambda(\gamma+n-6)(n+2-\gamma)r^{\gamma+n-7}\left[\left(rd_r-2\right)f\right]^{2}\no\\
&\qquad+2\lambda r\left|d_r\left(r^{(\gamma+n-6)/2}\left[\left(rd_r-2\right) f\right]\right)\right|^{2}.
	\lb{4.39}
\end{align}
\end{theorem}
\begin{proof}
This follows from \eqref{4.28} and:
\begin{align}
&r^{\gamma+n-1}\left|d_r\big[-\Delta_{R,1}f\big]+\lambda d_r\big[r^{-2}f\big]\right|^{2}\no\\
&\quad=r^{\gamma+n-1}\left|d_r\big[-\Delta_{R,1}f\big]\right|^{2}+\lambda^{2}r^{\gamma+n-1}\left|d_r\big[r^{-2}f\big]\right|^{2}\no\\
&\qquad+2\lambda r^{\gamma+n-1}\left[d_r\big(-\Delta_{R,1}f\big)\right]\left[d_r\big(r^{-2}f\big)\right].
	\lb{4.40}
\end{align}
\end{proof}

This implies the following third-order integrated version of the power-weighted Machihara--Ozawa--Wadade differential identity: 

\begin{theorem} [Third-order version of the integrated power-weighted Machihara-- Ozawa--Wadade differential identity] \lb{t4.12}
Suppose that $n\in\bbN$, $n\geq 2$, $\gamma\in\bbR$, and $f\in C_{0}^{\infty}(\bbR^{n}\backslash \{0\})$. Then  
\begin{align}
&\int_{\bbR^{n}}|x|^{\gamma}|(\nabla(-\Delta f)(x))|^{2}\,d^{n}x\no\\
&\quad=\int_{\bbR^{n}}|x|^{\gamma}\left| (\partial_r (-\Delta_{R}f)(x))\right|^{2}\,d^{n}x+\int_{\bbR^{n}}|x|^{\gamma}\left| \big(\partial_r \big[r^{-2}(-\Delta_{\bbS^{n-1}}f)\big]\big)(x)\right|^{2}\,d^{n}x\no\\
&\qquad+\int_{\bbR^{n}}|x|^{\gamma-2}|(\nabla_{\bbS^{n-1}}(-\Delta f))(x)|^{2}\,d^{n}x\no\\
&\qquad+2^{-1}(\gamma+n-6)(n+2-\gamma)\int_{\bbR^{n}}|x|^{\gamma-6} |(\nabla_{\bbS^{n-1}}((r \partial_r -2)f))(x)|^{2}\,d^{n}x\no\\
&\qquad+2\int_{\bbR^{n}}|x|^{2-n}\left|\Big(\nabla_{\bbS^{n-1}}\left( \partial_r \left(|x|^{(\gamma+n-6)/2}\left[\left(r \partial_r -2\right)f\right]\Big)\right)\right)(x)\right|^{2}\,d^{n}x.
	\lb{4.41}
\end{align}
\end{theorem}
\begin{proof}
It suffices to prove \eqref{4.41} for real-valued $f\in C_{0}^{\infty}(\bbR^{n}\backslash \{0\})$.  For such an $f$ one obtains
\begin{align}
&\int_{\bbR^{n}}|x|^{\gamma}\left( \partial_r [-\Delta_{R}f]\right)\left( \partial_r \big[r^{-2}(-\Delta_{\bbS^{n-1}}f)\big]\right)\,d^{n}x\no\\
&\quad=\int_{0}^{\infty}\int_{\bbS^{n-1}}r^{\gamma}\Bigg[\sum\limits_{j=0}^{\infty}\sum\limits_{\ell=1}^{m(\lambda_{j})}\left(d_r\big[-\Delta_{R,1}F_{f,j,\ell}\big]\right)\varphi_{j,\ell}\Bigg]\no\\
&\qquad\quad \times\Bigg[\sum\limits_{j=0}^{\infty}\sum\limits_{\ell=1}^{m(\lambda_{j})}\lambda_{j}\left(d_r\big[r^{-2}F_{f,j,\ell}\big]\right)\varphi_{j,\ell}\Bigg]\,d^{n-1}\omega(\theta)r^{n-1}\,dr\no\\
&\quad=\int_{0}^{\infty}r^{\gamma} \Bigg[
\sum\limits_{j=0}^{\infty}\sum\limits_{\ell=1}^{m(\lambda_{j})}\lambda_{j}\left(d_r\big[-\Delta_{R,1}F_{f,j,\ell}\big]\right)\left(d_r\big[r^{-2}F_{f,j,\ell}\big]\right) \Bigg] r^{n-1}\,dr.
	\lb{4.42}
\end{align}
Now
\begin{align}
&\int_{0}^{\infty}r^{\gamma} \Bigg[\sum\limits_{j=0}^{\infty}\sum\limits_{\ell=1}^{m(\lambda_{j})}\left|\lambda_{j}\left(d_r\big[-\Delta_{R,1}F_{f,j,\ell}\big]\right)\left(d_r\big[r^{-2}F_{f,j,\ell}\big]\right)\right| \Bigg] r^{n-1}\,dr\no\\
&\quad\leq\int_{0}^{\infty}r^{\gamma}\Bigg[\sum\limits_{j=0}^{\infty}\sum\limits_{\ell=1}^{m(\lambda_{j})}\left|d_r\big[-\Delta_{R,1}F_{f,j,\ell}\big]\right|^{2}\Bigg]^{1/2}\no\\
&\qquad\quad \times\Bigg[\sum\limits_{j=0}^{\infty}\sum\limits_{\ell=1}^{m(\lambda_{j})}\left|\lambda_{j}d_r\big[r^{-2}F_{f,j,\ell}\big]\right|^{2}\Bigg]^{1/2}r^{n-1}\,dr\no\\
&\quad\leq 2^{-1}\int_{0}^{\infty}r^{\gamma}\left[\sum\limits_{j=0}^{\infty}\sum\limits_{\ell=1}^{m(\lambda_{j})}\left|d_r\big[-\Delta_{R,1}F_{f,j,\ell}\big]\right|^{2}\right]r^{n-1}\,dr\no\\
&\qquad+2^{-1}\int_{0}^{\infty}r^{\gamma}\Bigg[\sum\limits_{j=0}^{\infty}\sum\limits_{\ell=1}^{m(\lambda_{j})}\left|\lambda_{j}d_r\big[r^{-2}F_{f,j,\ell}\big]\right|^{2}\Bigg]r^{n-1}\,dr\no\\
&\quad=2^{-1}\int_{0}^{\infty}\int_{\bbS^{n-1}}r^{\gamma}\Bigg[\sum\limits_{j=0}^{\infty}\sum\limits_{\ell=1}^{m(\lambda_{j})}\left(d_r\big[-\Delta_{R,1}F_{f,j,\ell}\big]\right)\varphi_{j,\ell}\Bigg]^{2}\,d^{n-1}\omega(\theta)r^{n-1}\,dr \no\\
&\qquad+2^{-1}\int_{0}^{\infty}\int_{\bbS^{n-1}}r^{\gamma}\Bigg[\sum\limits_{j=0}^{\infty}\sum\limits_{\ell=1}^{m(\lambda_{j})}\lambda_{j}\left(d_r\big[r^{-2}F_{f,j,\ell}\big]\right)\varphi_{j,\ell}\Bigg]^{2}\,d^{n-1}\omega(\theta)r^{n-1}\,dr\no\\
&\quad=2^{-1}\int_{0}^{\infty}\int_{\bbS^{n-1}}r^{\gamma}\Bigg[\sum\limits_{j=0}^{\infty}\sum\limits_{\ell=1}^{m(\lambda_{j})}F_{ \partial_r (-\Delta_{R}f),j,\ell}\varphi_{j,\ell}\Bigg]^{2}\,d^{n-1}\omega(\theta)r^{n-1}\,dr\no\\
&\qquad+2^{-1}\int_{0}^{\infty}\int_{\bbS^{n-1}}r^{\gamma}\Bigg[\sum\limits_{j=0}^{\infty}\sum\limits_{\ell=1}^{m(\lambda_{j})}F_{ \partial_r \big[r^{-2}(-\Delta_{\bbS^{n-1}}f)\big],j,\ell}\varphi_{j,\ell}\Bigg]^{2}\,d^{n-1}\omega(\theta)r^{n-1}\,dr\no\\
&\quad=2^{-1}\int_{\bbR^{n}}|x|^{\gamma}\left| \partial_r \big[-\Delta_{R}f\big]\right|^{2}\,d^{n}x\no\\
&\qquad+2^{-1}\int_{\bbR^{n}}|x|^{\gamma}\left| \partial_r \big[r^{-2}(-\Delta_{\bbS^{n-1}}f)\big]\right|^{2}\,d^{n}x<\infty.
	\lb{4.43}
\end{align}
Thus we may change the order of integration and summation in the last line of \eqref{4.42} and apply \eqref{4.28} to get
\begin{align}
& \int_{\bbR^{n}}|x|^{\gamma}\left[ \partial_r \big(-\Delta_{R}f\big)\right]\left[ \partial_r \big[r^{-2}(-\Delta_{\bbS^{n-1}}f)\big]\right]\,d^{n}x    \no \\
&\quad=\sum\limits_{j=0}^{\infty}\sum\limits_{\ell=1}^{m(\lambda_{j})}\lambda_{j}\int_{0}^{\infty}r^{\gamma}\left(d_r\big[-\Delta_{R,1}F_{f,j,\ell}\big]\right)\left(d_r\big[r^{-2}F_{f,j,\ell}\big]\right)r^{n-1}\,dr\no\\
&\quad=\sum\limits_{j=0}^{\infty}\sum\limits_{\ell=1}^{m(\lambda_{j})}\lambda_{j}4^{-1}(\gamma+n-6)(n+2-\gamma)\int_{0}^{\infty}r^{\gamma+n-7}\left[\left(rd_r-2\right)F_{f,j,\ell}\right]^{2}\,dr\no\\
&\qquad+\sum\limits_{j=0}^{\infty}\sum\limits_{\ell=1}^{m(\lambda_{j})}\int_{0}^{\infty}\lambda_{j}r\left|d_r\left[r^{(\gamma+n-6)/2}\left(\left(rd_r-2\right)F_{f,j,\ell}\right)\right]\right|^{2}\,dr\no\\
&\quad=4^{-1}(\gamma+n-6)(n+2-\gamma)\int_{0}^{\infty}r^{\gamma+n-7} \Bigg[ \sum\limits_{j=0}^{\infty}\sum\limits_{\ell=1}^{m(\lambda_{j})}\left(\lambda_{j}\left(\left(rd_r-2\right)F_{f,j,\ell}\right)\right)\no\\
&\qquad\quad \times\left(\left(rd_r-2\right)F_{f,j,\ell}\right) \Bigg]\,dr\no\\
&\qquad+\int_{0}^{\infty}r\sum\limits_{j=0}^{\infty}\sum\limits_{\ell=1}^{m(\lambda_{j})}\left(\lambda_{j}\left(d_r\left[r^{(\gamma+n-6)/2}\left(\left(rd_r-2\right)F_{f,j,\ell}\right)\right]\right)\right)\no\\
&\qquad\quad \times\left(d_r\left[r^{(\gamma+n-6)/2}\left(\left(rd_r-2\right)F_{f,j,\ell}\right)\right]\right)\,dr\no\\
&\quad=4^{-1}(\gamma+n-6)(n+2-\gamma)\no\\
&\qquad\quad \times\int_{0}^{\infty}r^{\gamma+n-7} \sum\limits_{j=0}^{\infty}\sum\limits_{\ell=1}^{m(\lambda_{j})}F_{-\Delta_{\bbS^{n-1}}\left[r \partial_r -2\right]f,j,\ell}F_{\left[r \partial_r -2\right]f,j,\ell} ,dr\no\\
&\qquad+\int_{0}^{\infty}r\no\\
&\qquad\quad \times\sum\limits_{j=0}^{\infty}\sum\limits_{\ell=1}^{m(\lambda_{j})}F_{-\Delta_{\bbS^{n-1}}\left( \partial_r \left[r^{(\gamma+n-6)/2}\left(\left(r \partial_r -2\right)f\right)\right]\right),j,\ell}F_{ \partial_r \left[r^{(\gamma+n-6)/2}\left(\left(r \partial_r -2\right)f\right)\right],j,\ell}\,dr\no\\
&\quad=4^{-1}(\gamma+n-6)(n+2-\gamma)\int_{0}^{\infty}\int_{\bbS^{n-1}}r^{\gamma-6}\Bigg[\sum\limits_{j=0}^{\infty}\sum\limits_{\ell=1}^{m(\lambda_{j})}F_{-\Delta_{\bbS^{n-1}}\left[r \partial_r -2\right]f,j,\ell}\varphi_{j,\ell}\Bigg]\no\\
&\qquad\quad \times\Bigg[\sum\limits_{j=0}^{\infty}\sum\limits_{\ell=1}^{m(\lambda_{j})}F_{\left[r \partial_r -2\right]f,j,\ell}\varphi_{j,\ell}\Bigg]\,d^{n-1}\omega(\theta)r^{n-1}\,dr\no\\
&\qquad+\int_{0}^{\infty}\int_{\bbS^{n-1}}r^{2-n}\Bigg[\sum\limits_{j=0}^{\infty}\sum\limits_{\ell=1}^{m(\lambda_{j})}F_{-\Delta_{\bbS^{n-1}}\left[ \partial_r \left[r^{(\gamma+n-6)/2}\left(\left(r \partial_r -2\right)f\right)\right]\right],j,\ell}\varphi_{j,\ell}\Bigg]\no\\
&\qquad\quad \times\Bigg[\sum\limits_{j=0}^{\infty}\sum\limits_{\ell=1}^{m(\lambda_{j})}F_{ \partial_r \left[r^{(\gamma+n-6)/2}\left(\left(r \partial_r -2\right)f\right)\right],j,\ell}\varphi_{j,\ell}\Bigg]\,d^{n-1}\omega(\theta)r^{n-1}\,dr  \no \\
&\quad=4^{-1}(\gamma+n-6)(n+2-\gamma)\no\\
&\qquad\quad \times\int_{\bbR^{n}}|x|^{\gamma-6}\left(-\Delta_{\bbS^{n-1}}\left[\left(r \partial_r -2\right)f\right]\right)\left(\left(r \partial_r -2\right)f\right)\,d^{n}x\no\\
&\qquad+\int_{\bbR^{n}}|x|^{2-n}\left(-\Delta_{\bbS^{n-1}}\left[ \partial_r \left[r^{(\gamma+n-6)/2}\left(\left(r \partial_r -2\right)f\right)\right]\right]\right)\no\\
&\qquad\quad \times\left( \partial_r \left[r^{(\gamma+n-6)/2}\left(\left(r \partial_r -2\right)f\right)\right]\right)\,d^{n}x\no\\
&\quad=4^{-1}(\gamma+n-6)(n+2-\gamma)\int_{\bbR^{n}}|x|^{\gamma-6}\left|\nabla_{\bbS^{n-1}}\left[\left(r \partial_r -2\right)f\right]\right|^{2}\,d^{n}x\no\\
&\qquad+\int_{\bbR^{n}}|x|^{2-n}\left|\nabla_{\bbS^{n-1}}\left[ \partial_r \left[r^{(\gamma+n-6)/2}\left(\left(r \partial_r -2\right)f\right)\right]\right]\right|^{2}\,d^{n}x. 
	\lb{4.44}
\end{align}
The theorem now follows from \eqref{4.44} and
\begin{align}
&\int_{\bbR^{n}}|x|^{\gamma}|\nabla(-\Delta f)|^{2}\,d^{n}x\no\\
&\quad=\int_{\bbR^{n}}|x|^{\gamma}\Big[\left| \partial_r \big[-\Delta f\big]\right|^{2}+|x|^{-2}|\nabla_{\bbS^{n-1}}(-\Delta f)|^{2}\Big]\,d^{n}x\no\\
&\quad=\int_{\bbR^{n}}|x|^{\gamma}\left| \partial_r \big[-\Delta_{R}f+r^{-2}(-\Delta_{\bbS^{n-1}}f)\big]\right|^{2}\,d^{n}x\no\\
&\qquad+\int_{\bbR^{n}}|x|^{\gamma-2}|\nabla_{\bbS^{n-1}}(-\Delta f)|^{2}\,d^{n}x\no\\
&\quad=\int_{\bbR^{n}}|x|^{\gamma}\left| \partial_r \big[-\Delta_{R}f\big]+ \partial_r \big[r^{-2}(-\Delta_{\bbS^{n-1}}f)\big]\right|^{2}\,d^{n}x\no\\
&\qquad+\int_{\bbR^{n}}|x|^{\gamma-2}|\nabla_{\bbS^{n-1}}(-\Delta f)|^{2}\,d^{n}x\no\\
&\quad=\int_{\bbR^{n}}|x|^{\gamma}\left| \partial_r \big[-\Delta_{R}f\big]\right|^{2}\,d^{n}x+\int_{\bbR^{n}}|x|^{\gamma}\left| \partial_r \big[r^{-2}(-\Delta_{\bbS^{n-1}}f)\big]\right|^{2}\,d^{n}x\no\\
&\qquad+2\int_{\bbR^{n}}|x|^{\gamma}\left( \partial_r \big[-\Delta_{R}f\big]\right)\left( \partial_r \big[r^{-2}(-\Delta_{\bbS^{n-1}}f)\big]\right)\,d^{n}x\no\\
&\qquad+\int_{\bbR^{n}}|x|^{\gamma-2}|\nabla_{\bbS^{n-1}}(-\Delta f)|^{2}\,d^{n}x.
	\lb{4.45}
\end{align}
\end{proof}

As a consequence, one obtains the following third-order integrated version of the power-weighted Machihara--Ozawa--Wadade inequality: 

\begin{corollary} [Integrated third-order, power-weighted Machihara--Ozawa--Wa-- dade-type inequality] 	\lb{c4.13}
Let $n\in\bbN$, $n\geq 2$, $\gamma\in[6-n,n+2]$, and $f\in C_{0}^{\infty}(\bbR^{n}\backslash \{0\})$. Then 
\begin{equation}
\int_{\bbR^{n}}|x|^{\gamma}|(\nabla(-\Delta f))(x)|^{2}\,d^{n}x 
\geq \int_{\bbR^{n}}|x|^{\gamma}\left|(\partial_r (-\Delta_{R}f))(x)\right|^{2}\,d^{n}x.
	\lb{4.46}
\end{equation}
\end{corollary}
\begin{proof}
If $\gamma\in[6-n,n+2]$, then $(\gamma+n-6)(n+2-\gamma)\geq 0$.  Thus all terms on the right side of \eqref{4.41} are non-negative and \eqref{4.46} follows.
\end{proof}

\begin{lemma}	\lb{l4.14}
Let $n\in\bbN$, $n\geq 2$, $N\in\bbN_{0}$, and $f\in C^{\infty}\big((0,\infty)\big)$ real-valued. Then 
\begin{align}
(-\Delta_{R,1})^{N+2}f=r^{-2}(-\Delta_{R,1})^{N+1}\left[-\left(rd_r+n-4-2N\right)\left(rd_r-2-2N\right)f\right].
	\lb{4.47}
\end{align}
\end{lemma}
\begin{proof}
Applying Lemma~\ref{l4.8} with $N$ replaced by $2N+2$ and
\begin{align}
\alpha_{0}=1-n,\,\alpha_{1}=n-1,\,\alpha_{2}=1-n,\ldots,\alpha_{2N}=1-n,\,\alpha_{2N+1}=n-1,\,\alpha_{2N+2}=0,
	\lb{4.48}
\end{align}
we obtain
\begin{align}
(-\Delta_{R,1})^{N+1}&=(-1)^{N+1}r^{\alpha_{0}}d_rr^{\alpha_{1}}d_r\ldots r^{\alpha_{2N}}d_rr^{\alpha_{2N+1}}d_rr^{\alpha_{2N+2}}\no\\
&=(-1)^{N+1}r^{-(2N+2)}\left(rd_r+P_{1}\right)\ldots\left(rd_r+P_{2N+2}\right),
	\lb{4.49}
\end{align}
where
\begin{align}
P_{k}=
\begin{cases}
k-(2N+2),\quad&k\text{ even},\\
n-1+k-(2N+2),\quad&k\text{ odd},
\end{cases}
\quad 1\leq k\leq 2N+2.
	\lb{4.50}
\end{align}
Applying Lemma~\ref{l4.8} with $N$ replaced by $2N+4$, and
\begin{align}
\alpha_{0}=1-n,\,\alpha_{1}=n-1,\,\alpha_{2}=1-n,\ldots,\alpha_{2N+3}=n-1,\,\alpha_{2N+4}=0,
	\lb{4.51}
\end{align}
we obtain
\begin{align}
(-\Delta_{R,1})^{N+2}&=(-1)^{N+2}r^{\alpha_{0}}d_rr^{\alpha_{1}}d_r\ldots r^{\alpha_{2N+2}}d_rr^{\alpha_{2N+3}}d_rr^{\alpha_{2N+4}}\no\\
&=(-1)^{N+2}r^{-(2N+4)}\left(rd_r+\wti{P}_{1}\right)\ldots\left(rd_r+\wti{P}_{2N+4}\right),
	\lb{4.52}
\end{align}
where
\begin{align}
\wti{P}_{k}=
\begin{cases}
k-(2N+4),\quad&k\text{ even},\\
n-1+k-(2N+4),\quad&k\text{ odd},
\end{cases}
\quad 1\leq k\leq 2N+4.
	\lb{4.53}
\end{align}
Noting that $\wti{P}_{k}=P_{k-2}$ for $3\leq k\leq 2N+4$, we see from \eqref{4.49}, \eqref{4.52}, and Lemma~\ref{l4.9} that
\begin{align}
&(-\Delta_{R,1})^{N+2}\no\\
&\quad=(-1)^{N+2}r^{-2}r^{-(2N+2)}\left(rd_r+\wti{P}_{1}\right)\left(rd_r+\wti{P}_{2}\right)\no\\
&\qquad\times\left(rd_r+P_{1}\right)\ldots\left(rd_r+P_{2N+2}\right)\no\\
&\quad=-r^{-2}\Bigg[(-1)^{N+1}r^{-(2N+2)}\left(rd_r+P_{1}\right)\ldots\left(rd_r+P_{2N+2}\right)\Bigg]\no\\
&\qquad\times\left(rd_r+\wti{P}_{1}\right)\left(rd_r+\wti{P}_{2}\right)\no\\
&\quad=r^{-2}(-\Delta_{R,1})^{N+1}\left[-\left(rd_r+n-(2N+4)\right)\left(rd_r-(2N+2)\right)\right].
	\lb{4.54}
\end{align}
\end{proof}

\begin{lemma}	\lb{l4.15}
Let $n\in\bbN$, $n\geq 2$, $N\in\bbN_{0}$, and $f\in C^{\infty}\big((0,\infty)\big)$ real-valued. Then 
\begin{align}
&(-\Delta_{R,1})^{N+1}\big[r^{-2}f\big]\no\\
&\quad=r^{-2}(-\Delta_{R,1})^{N}\left(r^{-2}\left[-\left(rd_r+n-4-2N\right)\left(rd_r-2-2N\right)f\right]\right).
	\lb{4.55}
\end{align}
\end{lemma}
\begin{proof}
Applying Lemma~\ref{l4.8} with $N$ replaced by $2N+2$, and with
\begin{align}
\alpha_{0}=1-n,\,\alpha_{1}=n-1,\,\alpha_{2}=1-n,\ldots,\alpha_{2N+1}=n-1,\,\alpha_{2N+2}=-2,
	\lb{4.56}
\end{align}
we get
\begin{align}
(-\Delta_{R,1})^{N+1}\big[r^{-2}f\big]&=(-1)^{N+1}r^{\alpha_{0}}d_rr^{\alpha_{1}}d_r\ldots r^{\alpha_{2N}}d_rr^{\alpha_{2N+1}}d_rr^{\alpha_{2N+2}}f\no\\
&=(-1)^{N+1}r^{-(2N+4)}\left(rd_r+P_{1}\right)\ldots\left(rd_r+P_{2N+2}\right)f,
	\lb{4.57}
\end{align}
where
\begin{align}
P_{k}=
\begin{cases}
k-2-(2N+2)\quad&k\text{ even},\\
n-3+k-(2N+2)\quad&k\text{ odd},
\end{cases}
\quad 1\leq k\leq 2N+2.
	\lb{4.58}
\end{align}
We first consider the case $N=0$.  By \eqref{4.57}, the left side of \eqref{4.55} equals
\begin{align}
-r^{-4}\left(rd_r+n-4\right)\left(rd_r-2\right)f,
	\lb{4.59}
\end{align}
which is the right side of \eqref{4.55}.  Next, we consider the case $N\in\bbN$.  Applying Lemma~\ref{l4.8} with $N$ replaced by $2N$ and with
\begin{align}
\alpha_{0}=1-n,\,\alpha_{1}=n-1,\ldots,\alpha_{2N-2}=1-n,\,\alpha_{2N-1}=n-1,\,\alpha_{2N}=-2,
	\lb{4.60}
\end{align}
we get
\begin{align}
(-\Delta_{R,1})^{N}\big[r^{-2}f\big]&=(-1)^{N}r^{\alpha_{0}}d_rr^{\alpha_{1}}d_r\ldots r^{\alpha_{2N-2}}d_rr^{\alpha_{2N-1}}d_rr^{\alpha_{2N}}f\no\\
&=(-1)^{N}r^{-(2N+2)}\left(rd_r+\wti{P}_{1}\right)\ldots\left(rd_r-\wti{P}_{2N}\right)f,
	\lb{4.61}
\end{align}
where
\begin{align}
\wti{P}_{k}=
\begin{cases}
k-2-2N,\quad&k\text{ even},\\
n-3+k-2N,\quad&k\text{ odd},
\end{cases}
\quad 1\leq k\leq 2N.
	\lb{4.62}
\end{align}
Noting that $P_{k}=\wti{P}_{k-2}$ for $3\leq k\leq 2N$, we have, from \eqref{4.57} and \eqref{4.61},
\begin{align}
&(-\Delta_{R,1})^{N+1}\big[r^{-2}f\big]\no\\
&\quad=(-1)^{N+1}r^{-2}r^{-(2N+2)}\no\\
&\qquad\times\left(rd_r+P_{1}\right)\left(rd_r+P_{2}\right)\left(rd_r+\wti{P}_{1}\right) \dots \left(rd_r+\wti{P}_{2N}\right)f\no\\
&\quad=r^{-2}\left[(-1)^{N}r^{-(2N+2)}\left(rd_r+\wti{P}_{1}\right)\ldots\left(rd_r+\wti{P}_{2N}\right)\right]\no\\
&\qquad\times\left[-\left(rd_r+P_{1}\right)\left(rd_r+P_{2}\right)f\right]\no\\
&\quad=r^{-2}(-\Delta_{R,1})^{N}\left(r^{-2}\left[-\left(rd_r+n-4-2N\right)\left(rd_r-2-2N\right)f\right]\right).
	\lb{4.63}
\end{align}
\end{proof}

\begin{lemma}	\lb{l4.16}
Let $n\in\bbN$, $n\geq 2$, $N\in\bbN_{0}$, and $f\in C^{\infty}\big((0,\infty)\big)$ real-valued. Then 
\begin{align}
&d_r(-\Delta_{R,1})^{N+2}f\no\\
&\quad=r^{-2}d_r(-\Delta_{R,1})^{N+1}\left(-\left(rd_r-4-2N\right)\left(rd_r+n-4-2N\right)f\right).
	\lb{4.64}
\end{align}
\end{lemma}
\begin{proof}
Applying Lemma~\ref{l4.8} with $N$ replaced by $2N+3$, and with
\begin{align}
\alpha_{0}=0,\,\alpha_{1}=1-n,\,\alpha_{2}=n-1,\ldots,\alpha_{2N+1}=1-n,\,\alpha_{2N+2}=n-1,\,\alpha_{2N+3}=0,
	\lb{4.65}
\end{align}
we get
\begin{align}
d_r(-\Delta_{R,1})^{N+1}f&=(-1)^{N+1}r^{\alpha_{0}}d_rr^{\alpha_{1}}d_rr^{\alpha_{2}}d_r\ldots r^{\alpha_{2N+2}}d_rr^{\alpha_{2N+3}}f\no\\
&=(-1)^{N+1}r^{-(2N+3)}\left(rd_r+P_{1}\right)\ldots\left(rd_r+P_{2N+3}\right)f,
	\lb{4.66}
\end{align}
where
\begin{align}
P_{k}=
\begin{cases}
n-1+k-(2N+3),\quad&k\text{ even},\\
k-(2N+3),\quad&k\text{ odd},
\end{cases}
\quad 1\leq k\leq 2N+3.
	\lb{4.67}
\end{align}
Applying Lemma~\ref{l4.8} with $N$ replaced by $2N+5$, and with
\begin{align}
\alpha_{0}=0,\,\alpha_{1}=1-n,\,\alpha_{2}=n-1,\ldots,\alpha_{2N+3}=1-n,\,\alpha_{2N+4}=n-1,\,\alpha_{2N+5}=0,
	\lb{4.68}
\end{align}
we get
\begin{align}
d_r(-\Delta_{R,1})^{N+2}f&=(-1)^{N+2}r^{\alpha_{0}}d_rr^{\alpha_{1}}d_r\ldots r^{\alpha_{2N+4}}d_rr^{\alpha_{2N+5}}f   \no \\
&=(-1)^{N+2}r^{-(2N+5)}\left(rd_r+\wti{P}_{1}\right)\ldots\left(rd_r+\wti{P}_{2N+5}\right)f,     \lb{4.69}
\end{align}
where
\begin{align}
\wti{P}_{k}=
\begin{cases}
n-1+k-(2N+5),\quad&k\text{ even},\\
k-(2N+5),\quad&k\text{ odd},
\end{cases}
\quad 1\leq k\leq 2N+5.
	\lb{4.70}
\end{align}
Noting that
\begin{align}
\wti{P}_{k}=P_{k-2},\quad 3\leq k\leq 2N+5,
	\lb{4.71}
\end{align}
we have, from \eqref{4.66} and \eqref{4.69},
\begin{align}
&d_r(-\Delta_{R,1})^{N+2}f\no\\
&\quad=(-1)^{N+2}r^{-2}r^{-(2N+3)}\left(rd_r+\wti{P}_{1}\right)\left(rd_r+\wti{P}_{2}\right)\no\\
&\qquad\times\left(rd_r+P_{1}\right)\ldots\left(rd_r+P_{2N+3}\right)f\no\\
&\quad=r^{-2}\Big[(-1)^{N+1}r^{-(2N+3)}\left(rd_r+P_{1}\right)\ldots\left(rd_r+P_{2N+3}\right)\Big]\no\\
&\qquad\times\left[-\left(rd_r+\wti{P}_{1}\right)\left(rd_r+\wti{P}_{2}\right)f\right]\no\\
&\quad=r^{-2}d_r(-\Delta_{R,1})^{N+1}\left(-\left(rd_r-4-2N\right)\left(rd_r+n-4-2N\right)f\right).
	\lb{4.72}
\end{align}
\end{proof}

\begin{lemma}	\lb{l4.17}
Let $n\in\bbN$, $n\geq 2$, $N\in\bbN_{0}$, and $f\in C^{\infty}\big((0,\infty)\big)$ real-valued. Then 
\begin{align}
&d_r(-\Delta_{R,1})^{N+1}\big[r^{-2}f\big]\no\\
&\quad=r^{-2}d_r(-\Delta_{R,1})^{N}\left(r^{-2}\left[-\left(rd_r-4-2N\right)\left(rd_r+n-4-2N\right)f\right]\right).
	\lb{4.73}
\end{align}
\end{lemma}
\begin{proof}
Applying Lemma~\ref{l4.8} with $N$ replaced by $2N+1$, and with
\begin{align}
\alpha_{0}=0,\,\alpha_{1}=1-n,\,\alpha_{2}=n-1,\ldots,\alpha_{2N-1}=1-n,\,\alpha_{2N}=n-1,\,\alpha_{2N+1}=-2,
	\lb{4.74}
\end{align}
we get
\begin{align}
d_r(-\Delta_{R,1})^{N}\big[r^{-2}f\big]&=(-1)^{N}r^{\alpha_{0}}d_rr^{\alpha_{1}}d_r\ldots r^{\alpha_{2N-1}}d_rr^{\alpha_{2N}}d_rr^{\alpha_{2N+1}}f\no\\
&=(-1)^{N}r^{-(2N+3)}\left(rd_r+P_{1}\right)\ldots\left(rd_r+P_{2N+1}\right)f,
	\lb{4.75}
\end{align}
where
\begin{align}
P_{k}=
\begin{cases}
n-3+k-(2N+1),\quad&k\text{ even},\\
k-2-(2N+1),\quad&k\text{ odd},
\end{cases}
\quad 1\leq k\leq 2N+1.
	\lb{4.76}
\end{align}
Applying Lemma~\ref{l4.8} with $N$ replaced by $2N+3$, and with
\begin{align}
\alpha_{0}=0,\,\alpha_{1}=1-n,\,\alpha_{2}=n-1,\ldots,\alpha_{2N+1}=1-n,\,\alpha_{2N+2}=n-1,\,\alpha_{2N+3}=-2,
	\lb{4.77}
\end{align}
we get
\begin{align}
& d_r(-\Delta_{R,1})^{N+1}\big[r^{-2}f\big]=(-1)^{N+1}r^{\alpha_{0}}d_rr^{\alpha_{1}}d_r\ldots r^{\alpha_{2N+1}}d_rr^{\alpha_{2N+2}}d_rr^{\alpha_{2N+3}}f\no\\
&\quad =(-1)^{N+1}r^{-(2N+5)}\left(rd_r+\wti{P}_{1}\right)\ldots\left(rd_r+\wti{P}_{2N+3}\right)f,
	\lb{4.78}
\end{align}
where
\begin{align}
\wti{P}_{k}=
\begin{cases}
n-3+k-(2N+3),\quad&k\text{ even},\\
k-2-(2N+3),\quad&k\text{ odd},
\end{cases}
\quad 1\leq k\leq 2N+3.
	\lb{4.79}
\end{align}
Noting that $\wti{P}_{k}=P_{k-2}$ for $3\leq k\leq 2N+3$, we see from \eqref{4.75} and \eqref{4.78} that
\begin{align}
&d_r(-\Delta_{R,1})^{N+1}\big[r^{-2}f\big]\no\\
&\quad=(-1)^{N+1}r^{-2}r^{-(2N+3)}\left(rd_r+\wti{P}_{1}\right)\left(rd_r+\wti{P}_{2}\right)\no\\
&\qquad\quad\times\left(rd_r+P_{1}\right)\ldots\left(rd_r+P_{2N+1}\right)f\no\\
&\quad=r^{-2}\Big[(-1)^{N}r^{-(2N+3)}\left(rd_r+P_{1}\right)\ldots\left(rd_r+P_{2N+1}\right)\Big]\no\\
&\qquad \times\left[-\left(rd_r+\wti{P}_{1}\right)\left(rd_r+\wti{P}_{2}\right)f\right]\no\\
&\quad=r^{-2}d_r(-\Delta_{R,1})^{N}\left(r^{-2}\left[-\left(rd_r-4-2N\right)\left(rd_r+n-4-2N\right)f\right]\right).
	\lb{4.80}
\end{align}
\end{proof}

\begin{lemma}	\lb{l4.18}
Let $n\in\bbN$, $n\geq 2$, $N\in\bbN_{0}$, and $f\in C^{\infty}\big((0,\infty)\big)$ real-valued. Then 
\begin{align}
d_r(-\Delta_{R,1})^{N+1}f=r^{-1}(-\Delta_{R,1})^{N+1}\left(rd_r-2-2N\right)f.
	\lb{4.81}
\end{align}
\end{lemma}
\begin{proof}
By \eqref{4.66}, one has
\begin{align}
d_r(-\Delta_{R,1})^{N+1}f=(-1)^{N+1}r^{-(2N+3)}\left(rd_r+P_{1}\right)\ldots\left(rd_r+P_{2N+3}\right)f,
	\lb{4.82}
\end{align}
where
\begin{align}
P_{k}=
\begin{cases}
n-4+k-2N,\quad&k\text{ even},\\
k-3-2N,\quad&k\text{ odd},
\end{cases}
\quad 1\leq k\leq 2N+3.
	\lb{4.83}
\end{align}
By \eqref{4.49} we have
\begin{align}
(-\Delta_{R,1})^{N+1}f=(-1)^{N+1}r^{-(2N+2)}\left(rd_r+Q_{1}\right)\ldots\left(rd_r+Q_{2N+2}\right)f,
	\lb{4.84}
\end{align}
where
\begin{align}
Q_{k}=
\begin{cases}
k-2-2N,\quad&k\text{ even},\\
n-3+k-2N,\quad&k\text{ odd},
\end{cases}
\quad 1\leq k\leq 2N+2.
	\lb{4.85}
\end{align}
Noting that
\begin{align}
P_{k}=Q_{k-1},\quad 2\leq k\leq 2N+3,
	\lb{4.86}
\end{align}
we see, from \eqref{4.82} and \eqref{4.84}, that
\begin{align}
&d_r(-\Delta_{R,1})^{N+1}f\no\\
&\quad=r^{-1}\Big[(-1)^{N+1}r^{-(2N+2)}\left(rd_r+Q_{1}\right)\ldots\left(rd_r+Q_{2N+2}\right)\Big]\left(rd_r+P_{1}\right)f\no\\
&\quad=r^{-1}(-\Delta_{R,1})^{N+1}\left(rd_r-2-2N\right)f.
	\lb{4.87}
\end{align}
\end{proof}

\begin{lemma}	\lb{l4.19}
Let $n\in\bbN$, $n\geq 2$, $N\in\bbN_{0}$, and $f\in C^{\infty}\big((0,\infty)\big)$ real-valued. Then 
\begin{align}
d_r(-\Delta_{R,1})^{N}\big[r^{-2}f\big]=r^{-1}(-\Delta_{R,1})^{N}\left(r^{-2}\left[\left(rd_r-2-2N\right)f\right]\right).
	\lb{4.88}
\end{align}
\end{lemma}
\begin{proof}
Clearly \eqref{4.88} is true for $N=0$.  So we assume that $N\in\bbN$.  Applying Lemma~\ref{l4.8} with $N$ replaced by $2N+1$, and with
\begin{align}
\alpha_{0}=0,\,\alpha_{1}=1-n,\,\alpha_{2}=n-1,\ldots,\alpha_{2N-1}=1-n,\,\alpha_{2N}=n-1,\,\alpha_{2N+1}=-2,
	\lb{4.89}
\end{align}
we get
\begin{align}
d_r(-\Delta_{R,1})^{N}\big[r^{-2}f\big]&=(-1)^{N}r^{\alpha_{0}}d_rr^{\alpha_{1}}d_r\ldots r^{\alpha_{2N-1}}d_rr^{\alpha_{2N}}d_rr^{\alpha_{2N+1}}f\no\\
&=(-1)^{N}r^{-(2N+3)}\left(rd_r+P_{1}\right)\ldots\left(rd_r+P_{2N+1}\right)f,
	\lb{4.90}
\end{align}
where
\begin{align}
P_{k}=
\begin{cases}
n-3+k-(2N+1),\quad&k\text{ even},\\
k-2-(2N+1),\quad&k\text{ odd},
\end{cases}
\quad 1\leq k\leq 2N+1.
	\lb{4.91}
\end{align}
By \eqref{4.61}, we have
\begin{align}
(-\Delta_{R,1})^{N}\big[r^{-2}f\big]=(-1)^{N}r^{-(2N+2)}\left(rd_r+Q_{1}\right)\ldots\left(rd_r+Q_{2N}\right)f,
	\lb{4.92}
\end{align}
where
\begin{align}
Q_{k}=
\begin{cases}
k-2-2N,\quad&k\text{ even},\\
n-3+k-2N,\quad&k\text{ odd},
\end{cases}
\quad 1\leq k\leq 2N.
	\lb{4.93}	
\end{align}
Noting that
\begin{align}
P_{k}=Q_{k-1},\quad 2\leq k\leq 2N+1,
	\lb{4.94}
\end{align}
we see, from \eqref{4.90} and \eqref{4.92}, that 
\begin{align}
&d_r(-\Delta_{R,1})^{N}\big[r^{-2}f\big]\no\\
&\quad=r^{-1}\Big[(-1)^{N}r^{-(2N+2)}\left(rd_r+Q_{1}\right)\ldots\left(rd_r+Q_{2N}\right)\Big]\left(rd_r+P_{1}\right)f\no\\
&\quad=r^{-1}(-\Delta_{R,1})^{N}\left(r^{-2}\left[\left(rd_r-2-2N\right)f\right]\right).
	\lb{4.95}
\end{align}
\end{proof}

\begin{notations} \lb{n4.20}
For $n\in\bbN$, $n\geq 2$, $\gamma\in\bbR$, and $k \in\bbN_{0}$, we write
\begin{align}
D_{k,1}f=-\left(rd_r+n-4-2k \right)\left(rd_r-2-2k \right)f,\quad f\in C^{\infty}\big((0,\infty)\big)
	\lb{4.96}
\end{align}
and
\begin{align}
\begin{split} 
D_{-1}f &= f,   \\
D_{k}f &=-\left(r \partial_r +n-4-2k\right)\left(r \partial_r -2-2k\right)f; \quad f\in C^{\infty}(\bbR^{n}\backslash \{0\}).  
\lb{4.97}
\end{split} 
\end{align}
We define 
\begin{equation} 
G(n,\gamma): \begin{cases} 
C^{\infty}\big((0,\infty)\big)\to C^{\infty}\big((0,\infty)\big),    \\
G(n,\gamma)(f)=d_r\big[2^{-1}(2-n)r^{\gamma+n-4}f^{2}-r^{\gamma+n-3}ff'\big],      \\ 
\hspace*{5.45cm} f\in C^{\infty}\big((0,\infty)\big).
\end{cases} 
	\lb{4.98}
\end{equation}
\end{notations}

\begin{theorem}	\lb{t4.21}
Let $N, n\in\bbN$, $n\geq 2$, $\gamma\in\bbR$, and $f\in C^{\infty}\big((0,\infty)\big)$ real-valued. Then 
\begin{align}
&r^{\gamma+n-1}\big[(-\Delta_{R,1})^{N+1}f\big]\big[(-\Delta_{R,1})^{N}\big[r^{-2}f\big]\big]\no\\
&\quad=G(n,\gamma-4N)(D_{0,1}\ldots D_{N-1,1}f)\no\\
&\qquad+4^{-1}\big(\gamma-4(N+1)+n\big)(n+4N-\gamma)r^{\gamma-4(N+1)+n-1}(D_{0,1}\ldots D_{N-1,1}f)^{2}\no\\
&\qquad+r\left|d_r\big[r^{(\gamma-4(N+1)+n)/2}(D_{0,1}\ldots D_{N-1,1}f)\big]\right|^{2}.
	\lb{4.99}
\end{align}
\end{theorem}
\begin{proof}
We will prove \eqref{4.99} by induction on $N\in\bbN$.  For $N=1$, we have, by \eqref{4.4} and Lemmas~\ref{l4.14} and \ref{l4.15},
\begin{align}
&r^{\gamma+n-1}\big[(-\Delta_{R,1})^{2}f\big]\big[(-\Delta_{R,1})\big(r^{-2}f\big)\big]\no\\
&\quad=r^{\gamma+n-1}\big[r^{-2}(-\Delta_{R,1})(D_{0,1}f)\big]\big[r^{-4}(D_{0,1}f)\big]\no\\
&\quad=r^{(\gamma-4)+n-1}\big[-\Delta_{R,1}(D_{0,1}f)\big]\big[r^{-2}(D_{0,1}f)\big]\no\\
&\quad=d_r\big[2^{-1}(2-n)r^{(\gamma-4)+n-4}(D_{0,1}f)^{2}-r^{(\gamma-4)+n-3}(D_{0,1}f)(D_{0,1}f)'\big]\no\\
&\qquad+4^{-1}\big((\gamma-4)+n-4\big)\big(n-(\gamma-4)\big)r^{(\gamma-4)+n-5}(D_{0,1}f)^{2}\no\\
&\qquad+r\left|d_r\big[r^{((\gamma-4)+n-4)/2}(D_{0,1}f)\big]\right|^{2}   \no \\
&\quad=G(n,\gamma-4)(D_{0,1}f)+4^{-1}(\gamma-8+n)(n+4-\gamma)r^{\gamma+n-9}(D_{0,1}f)^{2}\no\\
&\qquad+r\left|d_r\big[r^{(\gamma-8+n)/2}(D_{0,1}f)\big]\right|^{2},
	\lb{4.100}
\end{align}
which is \eqref{4.99} with $N=1$.  Next, suppose \eqref{4.99} holds for $N=m\in\bbN$.  Then, by Lemmas~\ref{l4.14} and \ref{l4.15},
\begin{align}
&r^{\gamma+n-1}\big[(-\Delta_{R,1})^{(m+1)+1}f\big]\big[(-\Delta_{R,1})^{m+1}\big(r^{-2}f\big)\big]\no\\
&\quad=r^{\gamma+n-1}\big[r^{-2}(-\Delta_{R,1})^{m+1}(D_{m,1}f)\big]\big[r^{-2}(-\Delta_{R,1})^{m}\big(r^{-2}(D_{m,1}f)\big)\big]\no\\
&\quad=r^{(\gamma-4)+n-1}\big[(-\Delta_{R,1})^{m+1}(D_{m,1}f)\big]\big[(-\Delta_{R,1})^{m}\big(r^{-2}(D_{m,1}f)\big)\big]\no\\
&\quad=G\big(n,(\gamma-4)-4m\big)(D_{0,1}\ldots D_{m-1,1}D_{m,1}f)\no\\
&\qquad+4^{-1}\big((\gamma-4) -4(m+1)+n\big)\big(n+4m-(\gamma-4)\big)r^{(\gamma-4)-4(m+1)+n-1}\no\\
&\qquad\quad \times(D_{0,1}\ldots D_{m-1,1}D_{m,1}f)^{2}\no\\
&\qquad+r\left|d_r\big[r^{((\gamma-4)-4(m+1)+n)/2}(D_{0,1}\ldots D_{m-1,1}D_{m,1}f)\big]\right|^{2}     \no \\
&\quad=G\big(n,\gamma-4(m+1)\big)(D_{0,1}\ldots D_{(m+1)-1,1}f)\no\\
&\qquad+4^{-1}\big(\gamma-4((m+1)+1)+n\big)\big(n+4(m+1)-\gamma\big)r^{\gamma-4((m+1)+1)+n-1}\no\\
&\qquad\quad \times(D_{0,1}\ldots D_{(m+1)-1,1}f)^{2}\no\\
&\qquad+r\left|d_r\big[r^{(\gamma-4((m+1)+1)+n)/2}(D_{0,1}\ldots D_{(m+1)-1,1}f)\big]\right|^{2},
	\lb{4.101}
\end{align}
hence \eqref{4.99} holds for $N=m+1$.
\end{proof}

This leads to the following integrated versions of the higher even-order, power-weighted Machihara--Ozawa--Wadade-type differential identities:

\begin{theorem}[Integrated even-order, power-weighted Machihara--Ozawa--Wada-- de-type differential identities] \lb{t4.22}
Let $N,n\in\bbN$, $n\geq 2$, $\gamma\in\bbR$, and $f\in C_{0}^{\infty}(\bbR^{n}\backslash \{0\})$. Then 
\begin{align}
&\int_{\bbR^{n}}|x|^{\gamma}\big|\big((-\Delta)^{N}f\big)(x)\big|^{2}\,d^{n}x\no\\
&\quad=\int_{\bbR^{n}}|x|^{\gamma}\big|\big((-\Delta_{R})^{N}f\big)(x)\big|^{2}\,d^{n}x\no\\
&\qquad+\sum\limits_{j=1}^{N}\int_{\bbR^{n}}|x|^{\gamma}\left|\Big((-\Delta_{R})^{j-1}\big[r^{-2}\big(-\Delta_{\bbS^{n-1}}\big[(-\Delta)^{N-j}f\big]\big)\big]\Big)(x)\right|^{2}\,d^{n}x\no\\
&\qquad+2\sum\limits_{j=1}^{N}\int_{\bbR^{n}}|x|^{2-n}\no\\
&\qquad\quad \times\left|\Big(\nabla_{\bbS^{n-1}}\left( \partial_r \Big[|x|^{(\gamma+n-4j)/2}(D_{-1}D_{0}\ldots D_{j-2})\big((-\Delta)^{N-j}f\big)\Big]\right)\Big)(x)\right|^{2}\,d^{n}x\no\\
&\qquad+\sum\limits_{j=1}^{N}2^{-1}(\gamma+n-4j)(n-4-\gamma+4j)\no\\
&\qquad\quad \times\int_{\bbR^{n}}|x|^{\gamma-4j}\left|\big(\nabla_{\bbS^{n-1}}\left((D_{-1}D_{0}\ldots D_{j-2})\big((-\Delta)^{N-j}f\big)\right)\big)(x)\right|^{2}\,d^{n}x.
	\lb{4.102}
\end{align} 
\end{theorem}
\begin{proof}
It suffices to prove \eqref{4.102} for real-valued $f\in C_{0}^{\infty}(\bbR^{n}\backslash \{0\})$.  By Theorem~\ref{t4.4}, \eqref{4.102} is true for $N=1$.  Suppose \eqref{4.102} holds for some $N\in\bbN$.  Then
\begin{align}
&\int_{\bbR^{n}}|x|^{\gamma}\big|(-\Delta)^{N+1}f\big|^{2}\,d^{n}x=\int_{\bbR^{n}}|x|^{\gamma}\big|(-\Delta)^{N}(-\Delta f)\big|^{2}\,d^{n}x\no\\
&\quad=\int_{\bbR^{n}}|x|^{\gamma}\big|(-\Delta_{R})^{N}(-\Delta f)\big|^{2}\,d^{n}x\no\\
&\qquad+\sum\limits_{j=1}^{N}\int_{\bbR^{n}}|x|^{\gamma}\left|(-\Delta_{R})^{j-1}\left[r^{-2}\big(-\Delta_{\bbS^{n-1}}\big[(-\Delta)^{N-j}(-\Delta f)\big]\big)\right]\right|^{2}\,d^{n}x\no\\
&\qquad+2\sum\limits_{j=1}^{N}\int_{\bbR^{n}}|x|^{2-n}\no\\
&\qquad\quad \times\left|\nabla_{\bbS^{n-1}}\left( \partial_r \big[|x|^{(\gamma+n-4j)/2}(D_{-1}D_{0}\ldots D_{j-2})\big((-\Delta)^{N-j}(-\Delta f)\big)\big]\right)\right|^{2}\,d^{n}x\no\\
&\qquad+\sum\limits_{j=1}^{N}2^{-1}(\gamma+n-4j)(n-4-\gamma+4j)\no\\
&\qquad\quad \times\int_{\bbR^{n}}|x|^{\gamma-4j}\left|\nabla_{\bbS^{n-1}}\left((D_{-1}D_{0}\ldots D_{j-2})\big((-\Delta)^{N-j}(-\Delta f)\big)\right)\right|^{2}\,d^{n}x.
	\lb{4.104}
\end{align}
Consider
\begin{align}
&\int_{\bbR^{n}}|x|^{\gamma}\big|(-\Delta_{R})^{N}(-\Delta f)\big|^{2}\,d^{n}x\no\\
&\quad=\int_{\bbR^{n}}|x|^{\gamma}\big|(-\Delta_{R})^{N}\big(-\Delta_{R}f+r^{-2}(-\Delta_{\bbS^{n-1}}f)\big)\big|^{2}\,d^{n}x\no\\
&\quad=\int_{\bbR^{n}}|x|^{\gamma}\big|(-\Delta_{R})^{N+1}f+(-\Delta_{R})^{N}\big(r^{-2}(-\Delta_{\bbS^{n-1}}f)\big)\big|^{2}\,d^{n}x\no\\
&\quad=\int_{\bbR^{n}}|x|^{\gamma}\big|(-\Delta_{R})^{N+1}f\big|^{2}\,d^{n}x+\int_{\bbR^{n}}|x|^{\gamma}\big|(-\Delta_{R})^{N}\big(r^{-2}(-\Delta_{\bbS^{n-1}}f)\big)\big|^{2}\,d^{n}x\no\\
&\qquad+2\int_{\bbR^{n}}|x|^{\gamma}\big[(-\Delta_{R})^{N+1}f\big]\big[(-\Delta_{R})^{N}\big(r^{-2}(-\Delta_{\bbS^{n-1}}f)\big)\big]\,d^{n}x,
	\lb{4.105}
\end{align}
so we consider 
\begin{align}
&\int_{\bbR^{n}}|x|^{\gamma}\big[(-\Delta_{R})^{N+1}f\big]\big[(-\Delta_{R})^{N}\big(r^{-2}(-\Delta_{\bbS^{n-1}}f)\big)\big]\,d^{n}x\no\\
&\quad=\int_{0}^{\infty}\int_{\bbS^{n-1}}r^{\gamma}\Bigg[\sum\limits_{j=0}^{\infty}\sum\limits_{\ell=1}^{m(\lambda_{j})}\big((-\Delta_{R,1})^{N+1}F_{f,j,\ell}\big)\varphi_{j,\ell}\Bigg]\no\\
&\qquad\quad \times\Bigg[\sum\limits_{j=0}^{\infty}\sum\limits_{\ell=1}^{m(\lambda_{j})}\lambda_{j}\big((-\Delta_{R,1})^{N}\big(r^{-2}F_{f,j,\ell}\big)\big)\varphi_{j,\ell}\Bigg]\,d^{n-1}\omega(\theta)r^{n-1}\,dr\no\\
&\quad=\int_{0}^{\infty}r^{\gamma}\sum\limits_{j=0}^{\infty}\sum\limits_{\ell=1}^{m(\lambda_{j})}\lambda_{j}\big[(-\Delta_{R,1})^{N+1}F_{f,j,\ell}\big]\big[(-\Delta_{R,1})^{N}\big(r^{-2}F_{f,j,\ell}\big)\big]r^{n-1}\,dr.
	\lb{4.106}
\end{align}
We note that
\begin{align}
&\int_{0}^{\infty}\sum\limits_{j=0}^{\infty}\sum\limits_{\ell=1}^{m(\lambda_{j})}\Big|r^{\gamma+n-1}\lambda_{j}\big[(-\Delta_{R,1})^{N+1}F_{f,j,\ell}\big]\big[(-\Delta_{R,1})^{N}\big(r^{-2}F_{f,j,\ell}\big)\big]\Big|\,dr\no\\
&\quad\leq\int_{0}^{\infty}r^{\gamma}\Bigg[\sum\limits_{j=0}^{\infty}\sum\limits_{\ell=1}^{m(\lambda_{j})}\big|(-\Delta_{R,1})^{N+1}F_{f,j,\ell}\big|^{2}\Bigg]^{1/2}\no\\
&\qquad\quad \times\Bigg[\sum\limits_{j=0}^{\infty}\sum\limits_{\ell=1}^{m(\lambda_{j})}\big|\lambda_{j}(-\Delta_{R,1})^{N}\big(r^{-2}F_{f,j,\ell}\big)\big|^{2}\Bigg]^{1/2}r^{n-1}\,dr\no\\
&\quad\leq 2^{-1}\int_{0}^{\infty}r^{\gamma}\Bigg\{\bigg[\sum\limits_{j=0}^{\infty}\sum\limits_{\ell=1}^{m(\lambda_{j})}\big|(-\Delta_{R,1})^{N+1}F_{f,j,\ell}\big|^{2}\bigg]\no\\
&\qquad+\bigg[\sum\limits_{j=0}^{\infty}\sum\limits_{\ell=1}^{m(\lambda_{j})}\big|\lambda_{j}(-\Delta_{R,1})^{N}\big(r^{-2}F_{f,j,\ell}\big)\big|^{2}\bigg]\Bigg\}r^{n-1}\,dr\no\\
&\quad=2^{-1}\int_{0}^{\infty}\int_{\bbS^{n-1}}r^{\gamma}\Bigg|\sum\limits_{j=0}^{\infty}\sum\limits_{\ell=1}^{m(\lambda_{j})}\big((-\Delta_{R,1})^{N+1}F_{f,j,\ell}\big)\varphi_{j,\ell}\Bigg|^{2}\,d^{n-1}\omega(\theta)r^{n-1}\,dr\no\\
&\qquad+2^{-1}\int_{0}^{\infty}\int_{\bbS^{n-1}}r^{\gamma}\Bigg|\sum\limits_{j=0}^{\infty}\sum\limits_{\ell=1}^{m(\lambda_{j})}\lambda_{j}\big((-\Delta_{R,1})^{N}\big(r^{-2}F_{f,j,\ell}\big)\big)\varphi_{j,\ell}\Bigg|^{2}\,d^{n-1}\omega(\theta)r^{n-1}\,dr\no\\
&\quad=2^{-1}\int_{\bbR^{n}}|x|^{\gamma}\big|(-\Delta_{R})^{N+1}f\big|^{2}\,d^{n}x\no\\
&\qquad+2^{-1}\int_{\bbR^{n}}|x|^{\gamma}\big|(-\Delta_{R})^{N}\big(r^{-2}(-\Delta_{\bbS^{n-1}}f)\big)\big|^{2}\,d^{n}x< \infty.
	\lb{4.107}
\end{align}
Thus, we can change the order of integration and summation in the last line of \eqref{4.106} and apply Theorem~\ref{t4.21} to obtain
\begin{align}
&\int_{\bbR^{n}}|x|^{\gamma}\big[(-\Delta_{R})^{N+1}f\big]\big[(-\Delta_{R})^{N}\big(r^{-2}(-\Delta_{\bbS^{n-1}}f)\big)\big]\,d^{n}x\no\\
&\quad=\sum\limits_{j=0}^{\infty}\sum\limits_{\ell=1}^{m(\lambda_{j})}\lambda_{j}\int_{0}^{\infty}r^{\gamma+n-1}\big[(-\Delta_{R,1})^{N+1}F_{f,j,\ell}\big]\big[(-\Delta_{R,1})^{N}\big(r^{-2}F_{f,j,\ell}\big)\big]\,dr\no\\
&\quad=\sum\limits_{j=0}^{\infty}\sum\limits_{\ell=1}^{m(\lambda_{j})}\lambda_{j}\Bigg[\int_{0}^{\infty}4^{-1}\big(\gamma+n-4(N+1)\big)(n+4N-\gamma)r^{\gamma-4(N+1)+n-1}\no\\
&\qquad\quad \times(D_{0,1}\ldots D_{N-1,1}F_{f,j,\ell})^{2}\no\\
&\qquad+r\left|d_r\big[r^{(\gamma+n-4(N+1))/2} (D_{0,1}\ldots D_{N-1,1}F_{f,j,\ell})\big]\right|^{2}\,dr\Bigg]\no\\
&\quad=4^{-1}\big(\gamma+n-4(N+1)\big)(n+4N-\gamma)\no\\
&\qquad\quad \times\int_{0}^{\infty}r^{\gamma+n-1-4(N+1)}\sum\limits_{j=0}^{\infty}\sum\limits_{\ell=1}^{m(\lambda_{j})}\lambda_{j}(D_{0,1}\ldots D_{N-1,1}F_{f,j,\ell})^{2}\,dr\no\\
&\qquad+\int_{0}^{\infty}\sum\limits_{j=0}^{\infty}\sum\limits_{\ell=1}^{m(\lambda_{j})}\lambda_{j}r\left|d_r\big[r^{(\gamma+n-4(N+1))/2}(D_{0,1}\ldots D_{N-1,1}F_{f,j,\ell})\big]\right|^{2}\,dr\no\\
&\quad=4^{-1}\big(\gamma+n-4(N+1)\big)(n+4N-\gamma)\no\\
&\qquad\quad \times\int_{0}^{\infty}\int_{\bbS^{n-1}}r^{\gamma+n-1-4(N+1)}\Bigg[\sum\limits_{j=0}^{\infty}\sum\limits_{\ell=1}^{m(\lambda_{j})}\lambda_{j}(D_{0,1}\ldots D_{N-1,1}F_{f,j,\ell})\varphi_{j,\ell}\Bigg]\no\\
&\qquad\quad \times\Bigg[\sum\limits_{j=0}^{\infty}\sum\limits_{\ell=1}^{m(\lambda_{j})}(D_{0,1}\ldots D_{N-1,1}F_{f,j,\ell})\varphi_{j,\ell}\Bigg]\,d^{n-1}\omega(\theta)\,dr\no\\
&\qquad+\int_{0}^{\infty}\int_{\bbS^{n-1}}r\no\\
&\qquad\quad \times\Bigg[\sum\limits_{j=0}^{\infty}\sum\limits_{\ell=1}^{m(\lambda_{j})}\lambda_{j}d_r\big[r^{(\gamma+n-4(N+1))/2}(D_{0,1}\ldots D_{N-1,1}F_{f,j,\ell})\big]\varphi_{j,\ell}\Bigg]\no\\
&\qquad\quad \times\Bigg[\sum\limits_{j=0}^{\infty}\sum\limits_{\ell=1}^{m(\lambda_{j})}\Bigg(d_r\big[r^{(\gamma+n-4(N+1))/2}(D_{0,1}\ldots D_{N-1,1}F_{f,j,\ell})\big]\Bigg)\varphi_{j,\ell}\Bigg]\no\\
&\qquad\quad \times d^{n-1}\omega(\theta)\,dr    \no\\
&\quad=4^{-1}\big(\gamma+n-4(N+1)\big)(n+4N-\gamma)\no\\
&\qquad\quad \times\int_{0}^{\infty}\int_{\bbS^{n-1}}r^{\gamma-4(N+1)}\Bigg[\sum\limits_{j=0}^{\infty}\sum\limits_{\ell=1}^{m(\lambda_{j})}F_{-\Delta_{\bbS^{n-1}}(D_{0}\ldots D_{N-1}f),j,\ell}\varphi_{j,\ell}\Bigg]\no\\
&\qquad\quad \times\Bigg[\sum\limits_{j=0}^{\infty}\sum\limits_{\ell=1}^{m(\lambda_{j})}F_{D_{0}\ldots D_{N-1}f,j,\ell}\varphi_{j,\ell}\Bigg]\,d^{n-1}\omega(\theta)r^{n-1}\,dr\no\\
&\qquad+\int_{0}^{\infty}\int_{\bbS^{n-1}}r^{2-n}\Bigg[\sum\limits_{j=0}^{\infty}\sum\limits_{\ell=1}^{m(\lambda_{j})}F_{-\Delta_{\bbS^{n-1}}\left( \partial_r \big[r^{(\gamma+n-4(N+1))/2}D_{0}\ldots D_{N-1}f\big]\right),j,\ell}\varphi_{j,\ell}\Bigg]
\no\\
&\qquad\quad \times\Bigg[\sum\limits_{j=0}^{\infty}\sum\limits_{\ell=1}^{m(\lambda_{j})}F_{ \partial_r \big[r^{(\gamma+n-4(N+1))/2}D_{0}\ldots D_{N-1}f\big],j,\ell}\varphi_{j,\ell}\Bigg]\,d^{n-1}\omega(\theta)r^{n-1}\,dr\no\\
&\quad=4^{-1}\big(\gamma+n-4(N+1)\big)(n+4N-\gamma)\no\\
&\qquad\quad \times\int_{\bbR^{n}}|x|^{\gamma-4(N+1)}\big(-\Delta_{\bbS^{n-1}}[D_{0}\ldots D_{N-1}f]\big)\big(D_{0}\ldots D_{N-1}f\big)\,d^{n}x\no\\
&\qquad+\int_{\bbR^{n}}|x|^{2-n}\left(-\Delta_{\bbS^{n-1}}\left[ \partial_r \big[r^{(\gamma+n-4(N+1))/2}(D_{0}\ldots D_{N-1}f)\big]\right]\right)\no\\
&\qquad\quad \times\left( \partial_r \big[r^{(\gamma+n-4(N+1))/2}(D_{0}\ldots D_{N-1}f)\big]\right)\,d^{n}x\no\\
&\quad=4^{-1}\big(\gamma+n-4(N+1)\big)(n+4N-\gamma)\no\\
&\qquad\quad \times\int_{\bbR^{n}}|x|^{\gamma-4(N+1)}|\nabla_{\bbS^{n-1}}(D_{0}\ldots D_{N-1}f)|^{2}\,d^{n}x\no\\
&\qquad+\int_{\bbR^{n}}|x|^{2-n}\left|\nabla_{\bbS^{n-1}}\left( \partial_r \big[r^{(\gamma+n-4(N+1))/2}(D_{0}\ldots D_{N-1}f)\big]\right)\right|^{2}\,d^{n}x.
	\lb{4.108}
\end{align}
From \eqref{4.108} and \eqref{4.105}, we get
\begin{align}
&\int_{\bbR^{n}}|x|^{\gamma}\big|(-\Delta_{R})^{N}(-\Delta f)\big|^{2}\,d^{n}x\no\\
&\quad=\int_{\bbR^{n}}|x|^{\gamma}\big|(-\Delta_{R})^{N+1}f\big|^{2}\,d^{n}x+\int_{\bbR^{n}}|x|^{\gamma}\big|(-\Delta_{R})^{N}\big(r^{-2}(-\Delta_{\bbS^{n-1}}f)\big)\big|^{2}\,d^{n}x\no\\
&\qquad+2^{-1}\big(\gamma+n-4(N+1)\big)(n+4N-\gamma)\no\\
&\qquad\quad \times\int_{\bbR^{n}}|x|^{\gamma-4(N+1)}|\nabla_{\bbS^{n-1}}(D_{0}\ldots D_{N-1}f)|^{2}\,d^{n}x\no\\
&\qquad+2\int_{\bbR^{n}}|x|^{2-n}\left|\nabla_{\bbS^{n-1}}\left( \partial_r \big[r^{(\gamma+n-4(N+1))/2}(D_{0}\ldots D_{N-1}f)\big]\right)\right|^{2}\,d^{n}x.
	\lb{4.109}
\end{align}
Substituting \eqref{4.109} into \eqref{4.104}, we get
\begin{align}
&\int_{\bbR^{n}}|x|^{\gamma}\big|(-\Delta)^{N+1}f\big|^{2}\,d^{n}x\no\\
&\quad=\int_{\bbR^{n}}|x|^{\gamma}\big|(-\Delta_{R})^{N+1}f\big|^{2}\,d^{n}x+\int_{\bbR^{n}}|x|^{\gamma}\big|(-\Delta_{R})^{N}\big(|x|^{-2}(-\Delta_{\bbS^{n-1}}f)\big)\big|^{2}\,d^{n}x\no\\
&\qquad+2^{-1}\big(\gamma+n-4(N+1)\big)(n+4N-\gamma)\no\\
&\qquad\quad \times\int_{\bbR^{n}}|x|^{\gamma-4(N+1)}|\nabla_{\bbS^{n-1}}(D_{-1}D_{0}\ldots D_{(N+1)-2}f)|^{2}\,d^{n}x\no\\
&\qquad+2\int_{\bbR^{n}}|x|^{2-n}\left|\nabla_{\bbS^{n-1}}\left( \partial_r \big[|x|^{(\gamma+n-4(N+1))/2}(D_{-1}D_{0}\ldots D_{(N+1)-2}f)\big]\right)\right|^{2}\,d^{n}x\no\\
&\qquad+\sum\limits_{j=1}^{N}\int_{\bbR^{n}}|x|^{\gamma}\big|(-\Delta_{R})^{j-1}\big(|x|^{-2}\big(-\Delta_{\bbS^{n-1}}\big[(-\Delta)^{N+1-j}f\big]\big)\big)\big|^{2}\,d^{n}x\no\\
&\qquad+2\sum\limits_{j=1}^{N}\int_{\bbR^{n}}|x|^{2-n}\no\\
&\qquad\quad \times\left|\nabla_{\bbS^{n-1}}\left( \partial_r \big[|x|^{(\gamma+n-4j)/2}(D_{-1}D_{0}\ldots D_{j-2})\big((-\Delta)^{N+1-j}f\big)\big]\right)\right|^{2}\,d^{n}x\no\\
&\qquad+\sum\limits_{j=1}^{N}2^{-1}(\gamma+n-4j)\big(n+4(j-1)-\gamma\big)\no\\
&\qquad\quad \times\int_{\bbR^{n}}|x|^{\gamma-4j}\big|\nabla_{\bbS^{n-1}}\big((D_{-1}D_{0}\ldots D_{j-2})\big((-\Delta)^{N+1-j}f\big)\big)\big|^{2}\,d^{n}x\no\\
&\quad=\int_{\bbR^{n}}|x|^{\gamma}\big|(-\Delta_{R})^{N+1}f\big|^{2}\,d^{n}x\no\\
&\qquad+\sum\limits_{j=1}^{N+1}\int_{\bbR^{n}}|x|^{\gamma}\Big|(-\Delta_{R})^{j-1}\big(|x|^{-2}\big(-\Delta_{\bbS^{n-1}}\big[(-\Delta)^{N+1-j}f\big]\big)\big)\Big|^{2}\,d^{n}x\no\\
&\qquad+2\sum\limits_{j=1}^{N+1}\int_{\bbR^{n}}|x|^{2-n}\no\\
&\qquad\quad \times\left|\nabla_{\bbS^{n-1}}\left( \partial_r \big[|x|^{(\gamma+n-4j)/2}(D_{-1}D_{0}\ldots D_{j-2})\big((-\Delta)^{N+1-j}f\big)\big]\right)\right|^{2}\,d^{n}x\no\\
&\qquad+\sum\limits_{j=1}^{N+1}2^{-1}(\gamma+n-4j)\big(n+4(j-1)-\gamma\big)\no\\
&\qquad\quad \times\int_{\bbR^{n}}|x|^{\gamma - 4j}\big|\nabla_{\bbS^{n-1}}(D_{-1}D_{0}\ldots D_{j-2})\big((-\Delta)^{N+1-j}f\big)\big|^{2}\,d^{n}x.
	\lb{4.110}
\end{align}
The theorem now follows by induction.
\end{proof}

As a natural consequence of the integrated higher even-order, power-weighted Machi-- hara--Ozawa--Wadade-type differential identities in Theorem~\ref{t4.22} one obtains the following inequalities:

\begin{corollary} [Integrated even-order, power-weighted Machihara--Ozawa--Wada-- de-type inequalities] \lb{c4.23}
Let $N,n\in\bbN$, $n\geq 2$, $\gamma\in[4N-n,n]$, and $f\in C_{0}^{\infty}(\bbR^{n}\backslash \{0\})$. Then 
\begin{equation}
\int_{\bbR^{n}}|x|^{\gamma}\big|\big((-\Delta)^{N}f\big)(x)\big|^{2}\,d^{n}x\geq\int_{\bbR^{n}}|x|^{\gamma} 
\big|\big((-\Delta_{R})^{N}f\big)(x)\big|^{2}\,d^{n}x.
	\lb{4.111}
\end{equation}
\end{corollary}
\begin{proof}
If $\gamma\in[4N-n,n]$, then, for $1\leq j\leq N$,
\begin{align}
\gamma+n-4j\geq 0\quad\text{and}\quad n-4-\gamma+4j\geq 0.
	\lb{4.112}
\end{align}
Hence, the last term on the right side of \eqref{4.102} is non-negative, and \eqref{4.111} follows from \eqref{4.102}.
\end{proof}

\begin{notations}	\lb{n4.24}
Let $n\in\bbN$, $n\geq 2$, $\gamma\in\bbR$, and $k \in\bbN_{0}$.  Then we write
\begin{align}
E_{k,1}f=-\left(rd_r-4-2k\right)\left(rd_r+n-4-2k\right)f, \quad f\in C^{\infty}\big((0,\infty)\big),
	\lb{4.113}
\end{align}
and
\begin{align}
\begin{split} 
E_{-1} f &=f, \\
E_{k}f &=-\left(r \partial_r -4-2k\right)\left(r \partial_r +n-4-2k\right)f;\quad f\in C^{\infty}(\bbR^{n}\backslash \{0\}).  
\lb{4.114}
\end{split}
\end{align}
We define 
\begin{align}
H(n,\gamma)(f)&=G(n,\gamma-2)\left(\left(rd_r-2\right)f\right)\no\\
&=d_r\Bigg[2^{-1}(2-n)r^{\gamma+n-6}\left(\left(rd_r-2\right)f\right)^{2}\no\\
&\quad-r^{\gamma+n-5}\left(\left(rd_r-2\right)f\right)\left(d_r\left[rd_r-2\right]f\right)\Bigg],\quad f\in C^{\infty}\big((0,\infty)\big).
	\lb{4.115}
\end{align}
\end{notations}

\begin{theorem}	\lb{t4.25}
Let $N, n\in\bbN$, $n\geq 2$, $\gamma\in\bbR$, and $f\in C^{\infty}\big((0,\infty)\big)$ real-valued. Then 
\begin{align}
&r^{\gamma+n-1}\left(d_r\big[(-\Delta_{R,1})^{N+1}f\big]\right)\left(d_r\big[(-\Delta_{R,1})^{N}\big[r^{-2}f\big]\big]\right)\no\\
&\quad=H(n,\gamma-4N)(E_{0,1}\ldots E_{N-1,1}f)\no\\
&\qquad+4^{-1}(\gamma-4N+n-6)(n+2-\gamma+4N)r^{\gamma-4N+n-7}\no\\
&\qquad\quad \times\left(\left(rd_r-2\right)(E_{0,1}\ldots E_{N-1,1}f)\right)^{2}\no\\
&\qquad+r\left|d_r\left[r^{(\gamma-4N+n-6)/2}\left(rd_r-2\right)(E_{0,1}\ldots E_{N-1,1}f)\right]\right|^{2}.
	\lb{4.116}
\end{align}
\end{theorem}
\begin{proof}
If $N=1$, then by Lemmas~\ref{l4.16} and \ref{l4.17} and \eqref{4.28}, one has
\begin{align}
&r^{\gamma+n-1}\left(d_r\big[(-\Delta_{R,1})^{2}f\big]\right)\left(d_r\big[(-\Delta_{R,1})\big[r^{-2}f\big]\big]\right)\no\\
&\quad=r^{\gamma+n-1}\left(r^{-2}d_r\big[(-\Delta_{R,1})(E_{0,1}f)\big]\right)\left(r^{-2}d_r\big[r^{-2}E_{0,1}f\big]\right)\no\\
&\quad=r^{(\gamma-4)+n-1}\left(d_r\big[(-\Delta_{R,1})(E_{0,1}f)\big]\right)\left(d_r\big[r^{-2}E_{0,1}f\big]\right)\no\\
&\quad=H(n,\gamma-4)(E_{0,1}f)\no\\
&\qquad+4^{-1}\big((\gamma-4)+n-6\big)\big(n+2-(\gamma-4)\big)r^{(\gamma-4)+n-7}\left(\left(rd_r-2\right)(E_{0,1}f)\right)^{2}\no\\
&\qquad+r\left|d_r\left[r^{((\gamma-4)+n-6)/2}\left(\left(rd_r-2\right)(E_{0,1}f)\right)\right]\right|^{2},
	\lb{4.117}
\end{align}
which is \eqref{4.116} with $N=1$.  Next suppose \eqref{4.116} holds for some $N\in\bbN$.  Then
\begin{align}
&r^{\gamma+n-1}\left(d_r\big[(-\Delta_{R,1})^{(N+1)+1}f\big]\right)\left(d_r\big[(-\Delta_{R,1})^{N+1}\big(r^{-2}f\big)\big]\right)\no\\
&\quad=r^{\gamma+n-1}\left(r^{-2}d_r\big[(-\Delta_{R,1})^{N+1}(E_{N,1}f)\big]\right)\left(r^{-2}d_r\big[(-\Delta_{R,1})^{N}\big(r^{-2}E_{N,1}f\big)\big]\right)\no\\
&\quad=r^{(\gamma-4)+n-1}\left(d_r\big[(-\Delta_{R,1})^{N+1}(E_{N,1}f)\big]\right)\left(d_r\big[(-\Delta_{R,1})^{N}\big(r^{-2}E_{N,1}f\big)\big]\right)\no\\
&\quad=H(n,\gamma-4-4N)(E_{0,1}\ldots E_{N-1,1}E_{N,1}f)\no\\
&\qquad+4^{-1}\big((\gamma-4)-4N+n-6\big)\big(n+2-(\gamma-4)+4N\big)r^{(\gamma-4)-4N+n-7}\no\\
&\qquad\quad \times\left(\left(rd_r-2\right)(E_{0,1}\ldots E_{N-1,1}E_{N,1}f)\right)^{2}\no\\
&\qquad+r\left|d_r\left[r^{((\gamma-4)-4N+n-6)/2}\left(rd_r-2\right)(E_{0,1}\ldots E_{N-1,1}E_{N,1}f)\right]\right|^{2}\no\\
&\quad=H\big(n,\gamma-4(N+1)\big)(E_{0,1}\ldots E_{(N+1)-1,1}f)\no\\
&\qquad+4^{-1}\big(\gamma-4(N+1)+n-6\big)\big(n+2-\gamma+4(N+1)\big)r^{\gamma-4(N+1)+n-7}\no\\
&\qquad\quad \times\left(\left(rd_r-2\right)(E_{0,1}\ldots E_{(N+1)-1,1}f)\right)^{2}\no\\
&\qquad+r\left|d_r\left[r^{(\gamma-4(N+1)+n-6)/2}\left(rd_r-2\right)(E_{0,1}\ldots E_{(N+1)-1,1}f)\right]\right|^{2}.
	\lb{4.118}
\end{align}
Hence \eqref{4.116} holds for $N+1$ and the theorem follows by induction.
\end{proof}

This implies the following integrated versions of the higher odd-order, power-weighted Machihara--Ozawa--Wadade-type differential identities:

\begin{theorem}[Integrated odd-order, power-weighted Machihara--Ozawa--Wadade \\ -type differential identities] \lb{t4.26}
Let $N,n\in\bbN$, $n\geq 2$, $\gamma\in\bbR$, and $f \in C_{0}^{\infty}(\bbR^{n}\backslash \{0\})$. Then 
\begin{align}
&\int_{\bbR^{n}}|x|^{\gamma}\big|\big(\nabla\big((-\Delta)^{N}f\big)\big)(x)\big|^{2}\,d^{n}x\no\\
&\quad=\int_{\bbR^{n}}|x|^{\gamma}\left| \big(\partial_r \big[(-\Delta_{R})^{N}f\big]\big)(x)\right|^{2}\,d^{n}x+\int_{\bbR^{n}}|x|^{\gamma-2}\big|\big(\nabla_{\bbS^{n-1}}\big((-\Delta)^{N}f\big)\big)(x)\big|^{2}\,d^{n}x\no\\
&\qquad+\sum\limits_{j=1}^{N}2^{-1}(\gamma-2+n-4j)\big(n-\gamma+2+4(j-1)\big)\no\\
&\qquad\quad \times\int_{\bbR^{n}}|x|^{\gamma-2-4j}\left|\big(\nabla_{\bbS^{n-1}}\left(\left(r \partial_r -2\right)E_{-1}E_{0}\ldots E_{j-2}(-\Delta)^{N-j}f\right)\big)(x)\right|^{2}\,d^{n}x\no\\
&\qquad+\sum\limits_{j=1}^{N}\int_{\bbR^{n}}|x|^{\gamma}\left| \big(\partial_r \big[(-\Delta_{R})^{j-1}\big(r^{-2}\big(-\Delta_{\bbS^{n-1}}\big[(-\Delta)^{N-j}f\big]\big)\big)\big]\big)(x)\right|^{2}\,d^{n}x\no\\
&\qquad+2\sum\limits_{j=1}^{N}\int_{\bbR^{n}}|x|^{2-n}\bigg|\bigg(\nabla_{\bbS^{n-1}}\bigg( \partial_r \bigg[|x|^{(\gamma-2+n-4j)/2}\left(r \partial_r -2\right)E_{-1}E_{0}\ldots E_{j-2}\no\\
&\qquad\quad \times(-\Delta)^{N-j}f\bigg]\bigg)\bigg)(x)\bigg|^{2}\,d^{n}x. 
	\lb{4.119}
\end{align}
\end{theorem}
\begin{proof} 
It suffices to prove \eqref{4.119} for real-valued $f \in C_{0}^{\infty}(\bbR^{n}\backslash \{0\})$. 
By Theorem~\ref{t4.12}, \eqref{4.119} holds for $N=1$. Next, suppose \eqref{4.119} holds for some $N\in\bbN$.  Then,  
\begin{align}
&\int_{\bbR^{n}}|x|^{\gamma}\big|\nabla\big((-\Delta)^{N+1}f\big)\big|^{2}=\int_{\bbR^{n}}|x|^{\gamma}\big|\nabla\big((-\Delta)^{N}(-\Delta f)\big)\big|^{2}\,d^{n}x\no\\
&\quad=\int_{\bbR^{n}}|x|^{\gamma}\left| \partial_r \big[(-\Delta_{R})^{N}(-\Delta f)\big]\right|^{2}\,d^{n}x\no\\
&\qquad+\int_{\bbR^{n}}|x|^{\gamma-2}\big|\nabla_{\bbS^{n-1}}\big((-\Delta)^{N}(-\Delta f)\big)\big|^{2}\,d^{n}x\no\\
&\qquad+\sum\limits_{j=1}^{N}2^{-1}(\gamma-2+n-4j)\big(n-\gamma+2+4(j-1)\big)\no\\
&\qquad\quad \times\int_{\bbR^{n}}|x|^{\gamma-2-4j}\Bigg|\nabla_{\bbS^{n-1}}\bigg(\left(r \partial_r -2\right)E_{-1}E_{0}\ldots E_{j-2}(-\Delta)^{N-j}(-\Delta f)\bigg)\Bigg|^{2}\,d^{n}x\no\\
&\qquad+\sum\limits_{j=1}^{N}\int_{\bbR^{n}}|x|^{\gamma}\left| \partial_r \big[(-\Delta_{R})^{j-1}\big(r^{-2}\big(-\Delta_{\bbS^{n-1}}\big[(-\Delta)^{N-j}(-\Delta f)\big]\big)\big)\big]\right|^{2}\,d^{n}x\no\\
&\qquad+2\sum\limits_{j=1}^{N}\int_{\bbR^{n}}|x|^{2-n}\Bigg|\nabla_{\bbS^{n-1}}\bigg( \partial_r \bigg(|x|^{(\gamma-2+n-4j)/2}     \no\\
&\qquad\quad \times \left(r \partial_r -2\right)E_{-1}E_{0}\ldots E_{j-2}(-\Delta)^{N-j} (-\Delta f)\bigg)\bigg)\Bigg|^{2}\,d^{n}x.
	\lb{4.121}
\end{align}
Consider
\begin{align}
&\int_{\bbR^{n}}|x|^{\gamma}\left| \partial_r \big[(-\Delta_{R})^{N}(-\Delta f)\big]\right|^{2}\,d^{n}x\no\\
&\quad=\int_{\bbR^{n}}|x|^{\gamma}\left| \partial_r (-\Delta_{R})^{N}\big[-\Delta_{R}f+r^{-2}(-\Delta_{\bbS^{n-1}}f)\big]\right|^{2}\,d^{n}x\no\\
&\quad=\int_{\bbR^{n}}|x|^{\gamma}\left| \partial_r \big[(-\Delta_{R})^{N+1}f\big]+ \partial_r \big[(-\Delta_{R})^{N}\big(r^{-2}(-\Delta_{\bbS^{n-1}}f)\big)\big]\right|^{2}\,d^{n}x\no\\
&\quad=\int_{\bbR^{n}}|x|^{\gamma}\left| \partial_r \big[(-\Delta_{R})^{N+1}f\big]\right|^{2}\,d^{n}x\no\\
&\qquad+\int_{\bbR^{n}}|x|^{\gamma}\left| \partial_r \big[(-\Delta_{R})^{N}\big(r^{-2}(-\Delta_{\bbS^{n-1}}f)\big)\big]\right|^{2}\,d^{n}x\no\\
&\qquad+2\int_{\bbR^{n}}|x|^{\gamma}\left( \partial_r \big[(-\Delta_{R})^{N+1}f\big]\right)\left( \partial_r \big[(-\Delta_{R})^{N}\big(r^{-2}(-\Delta_{\bbS^{n-1}}f)\big)\big]\right)\,d^{n}x.
	\lb{4.122}
\end{align}
So we consider 
\begin{align}
&\int_{\bbR^{n}}|x|^{\gamma}\left( \partial_r \big[(-\Delta_{R})^{N+1}f\big]\right)\left( \partial_r \big[(-\Delta_{R})^{N}\big(r^{-2}(-\Delta_{\bbS^{n-1}}f)\big)\big]\right)\,d^{n}x\no\\
&\quad=\int_{0}^{\infty}\int_{\bbS^{n-1}}r^{\gamma+n-1}\left(\sum\limits_{j=0}^{\infty}\sum\limits_{\ell=1}^{m(\lambda_{j})}\left(d_r\big[(-\Delta_{R,1})^{N+1}F_{f,j,\ell}\big]\right)\varphi_{j,\ell}\right)\no\\
&\qquad\quad \times\left(\sum\limits_{j=0}^{\infty}\sum\limits_{\ell=1}^{m(\lambda_{j})}\lambda_{j}d_r\big[(-\Delta_{R,1})^{N}\big(r^{-2}F_{f,j,\ell}\big)\big]\varphi_{j,\ell}\right)\,d^{n-1}\omega(\theta)\,dr\no\\
&\quad=\int_{0}^{\infty}r^{\gamma+n-1}      \lb{4.123} \\
&\qquad\quad \times\left(\sum\limits_{j=0}^{\infty}\sum\limits_{\ell=1}^{m(\lambda_{j})}\left(d_r\big[(-\Delta_{R,1})^{N+1}F_{f,j,\ell}\big]\right)\lambda_{j}d_r\big[(-\Delta_{R,1})^{N}\big(r^{-2}F_{f,j,\ell}\big)\big]\right)\,dr.   \no
\end{align}
Now, 
\begin{align}
&\int_{0}^{\infty}\sum\limits_{j=0}^{\infty}\sum\limits_{\ell=1}^{m(\lambda_{j})}r^{\gamma+n-1}\left|d_r\big[(-\Delta_{R,1})^{N+1}F_{f,j,\ell}\big]\right|\left|\lambda_{j}d_r\big[(-\Delta_{R,1})^{N}\big(r^{-2}F_{f,j,\ell}\big)\big]\right|\,dr\no\\
&\quad\leq\int_{0}^{\infty}r^{\gamma+n-1}\left[\sum\limits_{j=0}^{\infty}\sum\limits_{\ell=1}^{m(\lambda_{j})}\left|d_r\big[(-\Delta_{R,1})^{N+1}F_{f,j,\ell}\big]\right|^{2}\right]^{1/2}\no\\
&\qquad\quad \times\left[\sum\limits_{j=0}^{\infty}\sum\limits_{\ell=1}^{m(\lambda_{j})}\lambda_{j}^{2}\left|d_r\big[(-\Delta_{R,1})^{N}\big(r^{-2}F_{f,j,\ell}\big)\big]\right|^{2}\right]^{1/2}\,dr\no\\
&\quad\leq 2^{-1}\int_{0}^{\infty}r^{\gamma+n-1}\sum\limits_{j=0}^{\infty}\sum\limits_{\ell=1}^{m(\lambda_{j})}\left|d_r\big[(-\Delta_{R,1})^{N+1}F_{f,j,\ell}\big]\right|^{2}\,dr\no\\
&\qquad+2^{-1}\int_{0}^{\infty}r^{\gamma+n-1}\sum\limits_{j=0}^{\infty}\sum\limits_{\ell=1}^{m(\lambda_{j})}\lambda_{j}^{2}\left|d_r\big[(-\Delta_{R,1})^{N}\big(r^{-2}F_{f,j,\ell}\big)\big]\right|^{2}\,dr\no\\
&\quad=2^{-1}\int_{0}^{\infty}r^{\gamma+n-1}\no\\
&\qquad\quad \times\int_{\bbS^{n-1}}\left(\sum\limits_{j=0}^{\infty}\sum\limits_{\ell=1}^{m(\lambda_{j})}\left(d_r\big[(-\Delta_{R,1})^{N+1}F_{f,j,\ell}\big]\right)\varphi_{j,\ell}\right)^{2}\,d^{n-1}\omega(\theta)\,dr\no\\
&\qquad+2^{-1}\int_{0}^{\infty}r^{\gamma+n-1}\no\\
&\qquad\quad \times\int_{\bbS^{n-1}}\left(\sum\limits_{j=0}^{\infty}\sum\limits_{\ell=1}^{m(\lambda_{j})}\lambda_{j}d_r\big[(-\Delta_{R,1})^{N}\big(r^{-2}F_{f,j,\ell}\big)\big]\varphi_{j,\ell}\right)^{2}\,d^{n-1}\omega(\theta)\,dr   \no\\
&\quad=2^{-1}\int_{0}^{\infty}r^{\gamma+n-1}\int_{\bbS^{n-1}}\left(\sum\limits_{j=0}^{\infty}\sum\limits_{\ell=1}^{m(\lambda_{j})}F_{ \partial_r \big[(-\Delta_{R})^{N+1}f\big],j,\ell}\varphi_{j,\ell}\right)^{2}\,d^{n-1}\omega(\theta)\,dr\no\\
&\qquad+2^{-1}\int_{0}^{\infty}r^{\gamma+n-1}\no\\
&\qquad\quad \times\int_{\bbS^{n-1}}\left(\sum\limits_{j=0}^{\infty}\sum\limits_{\ell=1}^{m(\lambda_{j})}F_{ \partial_r \big[(-\Delta_{R})^{N}\big(|x|^{-2}(-\Delta_{\bbS^{n-1}}f)\big)\big],j,\ell}\varphi_{j,\ell}\right)^{2}\,d^{n-1}\omega(\theta)\,dr\no\\
&\quad=2^{-1}\int_{\bbR^{n}}|x|^{\gamma}\left| \partial_r \big[(-\Delta_{R})^{N+1}f\big]\right|^{2}\,d^{n}x\no\\
&\qquad+2^{-1}\int_{\bbR^{n}}|x|^{\gamma}\left| \partial_r \big[(-\Delta_{R})^{N}\big(|x|^{-2}(-\Delta_{\bbS^{n-1}}f)\big)\big]\right|^{2}\,d^{n}x<\infty.
	\lb{4.124}
\end{align}
Thus we can change the order of integration and summation in the last line of \eqref{4.123} and apply Theorem~\ref{t4.25} to obtain 
\begin{align}
&\int_{\bbR^{n}}|x|^{\gamma}\left( \partial_r \big[(-\Delta_{R})^{N+1}f\big]\right)\left( \partial_r \big[(-\Delta_{R})^{N}\big(r^{-2}(-\Delta_{\bbS^{n-1}}f)\big)\big]\right)\,d^{n}x\no\\
&\quad=\sum\limits_{j=0}^{\infty}\sum\limits_{\ell=1}^{m(\lambda_{j})}\lambda_{j}\int_{0}^{\infty}r^{\gamma+n-1}\left(d_r\big[(-\Delta_{R,1})^{N+1}F_{f,j,\ell}\big]\right)\no\\
&\qquad\quad \times\left(d_r\big[(-\Delta_{R,1})^{N}\big(r^{-2}F_{f,j,\ell}\big)\big]\right)\,dr\no\\
&\quad=\sum\limits_{j=0}^{\infty}\sum\limits_{\ell=1}^{m(\lambda_{j})}\lambda_{j}\int_{0}^{\infty}4^{-1}(\gamma-4N+n-6)(n+2-\gamma+4N)r^{\gamma-4N+n-7}\no\\
&\qquad\quad \times\left(\left(rd_r-2\right)E_{0,1}\ldots E_{N-1,1}F_{f,j,\ell}\right)^{2}\no\\
&\qquad+r\left|d_r\left[r^{(\gamma-4N+n-6)/2}\left(rd_r-2\right)E_{0,1}\ldots E_{N-1,1}F_{f,j,\ell}\right]\right|^{2}\,dr\no\\
&\quad=4^{-1}(\gamma-4N+n-6)(n+2-\gamma+4N)\no\\
&\qquad\quad \times\sum\limits_{j=0}^{\infty}\sum\limits_{\ell=1}^{m(\lambda_{j})}\lambda_{j}\int_{0}^{\infty}r^{\gamma-4N+n-7}\left(\left(rd_r-2\right)E_{0,1}\ldots E_{N-1,1}F_{f,j,\ell}\right)^{2}\,dr\no\\
&\qquad+\sum\limits_{j=0}^{\infty}\sum\limits_{\ell=1}^{m(\lambda_{j})}\lambda_{j}\no\\
&\qquad\quad \times\int_{0}^{\infty}r\left|d_r\left[r^{(\gamma-4N+n-6)/2}\left(rd_r-2\right)E_{0,1}\ldots E_{N-1,1}F_{f,j,\ell}\right]\right|^{2}\,dr   \no\\
&\quad=4^{-1}(\gamma-4N+n-6)(n+2-\gamma+4N)\no\\
&\qquad\quad \times\int_{0}^{\infty}r^{\gamma-4N+n-7}\sum\limits_{j=0}^{\infty}\sum\limits_{\ell=1}^{m(\lambda_{j})}\lambda_{j}\left(\left(rd_r-2\right)E_{0,1}\ldots E_{N-1,1}F_{f,j,\ell}\right)^{2}\,dr\no\\
&\qquad+\int_{0}^{\infty}r\sum\limits_{j=0}^{\infty}\sum\limits_{\ell=1}^{m(\lambda_{j})}\lambda_{j}\no\\
&\qquad\quad \times\left|d_r\left[r^{(\gamma-4N+n-6)/2}\left(rd_r-2\right)E_{0,1}\ldots E_{N-1,1}F_{f,j,\ell}\right]\right|^{2}\,dr\no\\
&\quad=4^{-1}(\gamma-4N+n-6)(n+2-\gamma+4N)\times\int_{0}^{\infty}r^{\gamma-4N+n-7}\no\\
&\qquad\quad \times\int_{\bbS^{n-1}}\left(\sum\limits_{j=0}^{\infty}\sum\limits_{\ell=1}^{m(\lambda_{j})}\lambda_{j}\left(\left(rd_r-2\right)E_{0,1}\ldots E_{N-1,1}F_{f,j,\ell}\right)\varphi_{j,\ell}\right)\no\\
&\qquad\quad \times\left(\sum\limits_{j=0}^{\infty}\sum\limits_{\ell=1}^{m(\lambda_{j})}\Big(\left(rd_r-2\right)E_{0,1}\ldots E_{N-1,1}F_{f,j,\ell}\Big)\varphi_{j,\ell}\right) d^{n-1}\omega(\theta)\,dr\no\\
&\qquad+\int_{0}^{\infty}r\int_{\bbS^{n-1}} \Bigg(\sum\limits_{j=0}^{\infty}\sum\limits_{\ell=1}^{m(\lambda_{j})}\lambda_{j} 
\Big(d_r\Big[r^{(\gamma-4N+n-6)/2}\left(rd_r-2\right)  \no \\
& \hspace*{4.2cm}  \times  E_{0,1} E_{0,2} \dots E_{N-1,1}F_{f,j,\ell}\Big]\Big)\varphi_{j,\ell}\Bigg)\no\\
&\qquad\quad \times\left(\sum\limits_{j=0}^{\infty}\sum\limits_{\ell=1}^{m(\lambda_{j})}\Big(d_r\left[r^{(\gamma-4N+n-6)/2}\left(rd_r-2\right)E_{0,1}\ldots E_{N-1,1}F_{f,j,\ell}\right]\Big)\varphi_{j,\ell}\right)     \no\\
&\qquad\quad \times d^{n-1}\omega(\theta)\,dr\no\\
&\quad=4^{-1}(\gamma-4N+n-6)(n+2-\gamma+4N)\no\\
&\qquad\quad \times\int_{0}^{\infty}r^{\gamma-4N-6}\int_{\bbS^{n-1}}\left(\sum\limits_{j=0}^{\infty}\sum\limits_{\ell=1}^{m(\lambda_{j})}F_{\left(r \partial_r -2\right)E_{0}\ldots E_{N-1}(-\Delta_{\bbS^{n-1}}f),j,\ell}\varphi_{j,\ell}\right)\no\\
&\qquad\quad \times\left(\sum\limits_{j=0}^{\infty}\sum\limits_{\ell=1}^{m(\lambda_{j})}F_{\left(r \partial_r -2\right)E_{0}\ldots E_{N-1}f,j,\ell}\varphi_{j,\ell}\right)\,d^{n-1}\omega(\theta)r^{n-1}\,dr\no\\
&\qquad+\int_{0}^{\infty}r^{2-n}\int_{\bbS^{n-1}}\left(\sum\limits_{j=0}^{\infty}\sum\limits_{\ell=1}^{m(\lambda_{j})}F_{ \partial_r \left[r^{(\gamma-4N+n-6)/2}\left(r \partial_r -2\right)E_{0}\ldots E_{N-1}f\right],j,\ell}\varphi_{j,\ell}\right)\no\\
&\qquad\quad \times\left(\sum\limits_{j=0}^{\infty}\sum\limits_{\ell=1}^{m(\lambda_{j})}F_{ \partial_r \left[r^{(\gamma-4N+n-6)/2}\left(r \partial_r -2\right)E_{0}\ldots E_{N-1}(-\Delta_{\bbS^{n-1}}f)\right],j,\ell}\varphi_{j,\ell}\right)\no\\
&\qquad\quad \times d^{n-1}\omega(\theta)r^{n-1}\,dr   \no\\
&\quad=4^{-1}(\gamma-4N+n-6)(n+2-\gamma+4N)\no\\
&\qquad\quad \times\int_{\bbR^{n}}|x|^{\gamma-4N-6}\left(-\Delta_{\bbS^{n-1}}\left[\left(r \partial_r -2\right)E_{0}\ldots E_{N-1}f\right]\right)\no\\
&\qquad\quad \times\left(\left(r \partial_r -2\right)E_{0}\ldots E_{N-1}f\right)\,d^{n}x\no\\
&\qquad+\int_{\bbR^{n}}|x|^{2-n}\left(-\Delta_{\bbS^{n-1}}\left[ \partial_r \left[r^{(\gamma-4N+n-6)/2}\left(r \partial_r -2\right)E_{0}\ldots E_{N-1}f\right]\right]\right)\no\\
&\qquad\quad \times\left( \partial_r \left[r^{(\gamma-4N+n-6)/2}\left(r \partial_r -2\right)E_{0}\ldots E_{N-1}f\right]\right)\,d^{n}x\no\\
&\quad=4^{-1}(\gamma-4N+n-6)(n+2-\gamma+4N)\no\\
&\qquad\quad \times\int_{\bbR^{n}}|x|^{\gamma-4N-6}\left|\nabla_{\bbS^{n-1}}\left(\left(r \partial_r -2\right)E_{-1}E_{0}\ldots E_{(N+1)-2}f\right)\right|^{2}\,d^{n}x\no\\
&\qquad+\int_{\bbR^{n}}|x|^{2-n}   \lb{4.125} \\
&\qquad\quad \times\left|\nabla_{\bbS^{n-1}}\left( \partial_r \left[r^{(\gamma-4N+n-6)/2}\left(r \partial_r -2\right)E_{-1}E_{0}\ldots E_{(N+1)-2}f\right]\right)\right|^{2}\,d^{n}x.    \no
\end{align}
Substituting \eqref{4.125} into \eqref{4.122} one obtains
\begin{align}
&\int_{\bbR^{n}}|x|^{\gamma}\left| \partial_r \big[(-\Delta_{R})^{N}(-\Delta f)\big]\right|^{2}\,d^{n}x\no\\
&\quad=\int_{\bbR^{n}}|x|^{\gamma}\left| \partial_r \big[(-\Delta_{R})^{N+1}f\big]\right|^{2}\,d^{n}x\no\\
&\qquad+\int_{\bbR^{n}}|x|^{\gamma}\left| \partial_r \big[(-\Delta_{R})^{N}\big(r^{-2}(-\Delta_{\bbS^{n-1}}f)\big)\big]\right|^{2}\,d^{n}x\no\\
&\qquad+2^{-1}(\gamma-4N+n-6)(n+2-\gamma+4N)\no\\
&\qquad\quad \times\int_{\bbR^{n}}|x|^{\gamma-4N-6}\left|\nabla_{\bbS^{n-1}}\left(\left(r \partial_r -2\right)E_{-1}E_{0}\ldots E_{(N+1)-2}f\right)\right|^{2}\,d^{n}x\no\\
&\qquad+2\int_{\bbR^{n}}|x|^{2-n}\no\\
&\qquad\quad \times\left|\nabla_{\bbS^{n-1}}\left( \partial_r \left[r^{(\gamma-4N+n-6)/2}\left(r \partial_r -2\right)E_{-1}E_{0}\ldots E_{(N+1)-2}f\right]\right)\right|^{2}\,d^{n}x.
	\lb{4.126}
\end{align}
Substituting \eqref{4.126} into \eqref{4.121} one gets
\begin{align}
&\int_{\bbR^{n}}|x|^{\gamma}\big|\nabla\big((-\Delta)^{N+1}f\big)\big|^{2}\,d^{n}x\no\\
&\quad=\int_{\bbR^{n}}|x|^{\gamma}\left| \partial_r \big[(-\Delta_{R})^{N+1}f\big]\right|^{2}\,d^{n}x\no\\
&\qquad+\int_{\bbR^{n}}|x|^{\gamma}\left| \partial_r \big[(-\Delta_{R})^{N}\big(r^{-2}(-\Delta_{\bbS^{n-1}}f)\big)\big]\right|^{2}\,d^{n}x\no\\
&\qquad+2^{-1}(\gamma-4N+n-6)(n+2-\gamma+4N)\int_{\bbR^{n}}|x|^{\gamma-4N-6}\no\\
&\qquad\quad \times\left|\nabla_{\bbS^{n-1}}\left(\left(r \partial_r -2\right)E_{-1}E_{0}\ldots E_{(N+1)-2}f\right)\right|^{2}\,d^{n}x\no\\
&\qquad+2\int_{\bbR^{n}}|x|^{2-n}\no\\
&\qquad\quad \times\left|\nabla_{\bbS^{n-1}}\left( \partial_r \left[r^{(\gamma-4N+n-6)/2}\left(r \partial_r -2\right)E_{-1}E_{0}\ldots E_{(N+1)-2}f\right]\right)\right|^{2}\,d^{n}x\no\\
&\qquad+\int_{\bbR^{n}}|x|^{\gamma-2}\big|\nabla_{\bbS^{n-1}}\big((-\Delta)^{N+1}f\big)\big|^{2}\,d^{n}x\no\\
&\qquad+\sum\limits_{j=1}^{N}2^{-1}(\gamma-2+n-4j)\big(n-\gamma+2+4(j-1)\big)\int_{\bbR^{n}}|x|^{\gamma-2-4j}\no\\
&\qquad\quad \times\left|\nabla_{\bbS^{n-1}}\left(\left(r \partial_r -2\right)E_{-1}E_{0}\ldots E_{j-2}(-\Delta)^{N+1-j}f\right)\right|^{2}\,d^{n}x\no\\
&\qquad+\sum\limits_{j=1}^{N}\int_{\bbR^{n}}|x|^{\gamma}\left| \partial_r \big[(-\Delta_{R})^{j-1}\big(r^{-2}\big(-\Delta_{\bbS^{n-1}}\big[(-\Delta)^{N+1-j}f\big]\big)\big)\big]\right|^{2}\,d^{n}x\no\\
&\qquad+2\sum\limits_{j=1}^{N}\int_{\bbR^{n}}|x|^{2-n}\Bigg|\nabla_{\bbS^{n-1}}\bigg( \partial_r \bigg[|x|^{(\gamma-2+n-4j)/2}\left(r \partial_r -2\right)\no\\
&\qquad\quad \times E_{-1}E_{0}\ldots E_{j-2}(-\Delta)^{N+1-j}f\bigg]\bigg)\Bigg|^{2}\,d^{n}x\no\\
&\quad=\int_{\bbR^{n}}|x|^{\gamma}\left| \partial_r \big[(-\Delta_{R})^{N+1}f\big]\right|^{2}\,d^{n}x+\int_{\bbR^{n}}|x|^{\gamma-2}\big|\nabla_{\bbS^{n-1}}\big[(-\Delta)^{N+1}f\big]\big|^{2}\,d^{n}x\no\\
&\qquad+\sum\limits_{j=1}^{N+1}2^{-1}(\gamma-2+n-4j)\big(n-\gamma+2+4(j-1)\big)\no\\
&\qquad\quad \times\int_{\bbR^{n}}|x|^{\gamma-2-4j}\left|\nabla_{\bbS^{n-1}}\left(\left(r \partial_r -2\right)E_{-1}E_{0}\ldots E_{j-2}(-\Delta)^{N+1-j}f\right)\right|^{2}\,d^{n}x\no\\
&\qquad+\sum\limits_{j=1}^{N+1}\int_{\bbR^{n}}|x|^{\gamma}\left| \partial_r \big[(-\Delta_{R})^{j-1}\big(|x|^{-2}\big(-\Delta_{\bbS^{n-1}}\big[(-\Delta)^{N+1-j}f\big]\big)\big)\big]\right|^{2}\,d^{n}x   \no \\
&\qquad+2\sum\limits_{j=1}^{N+1}\int_{\bbR^{n}}|x|^{2-n}\Bigg|\nabla_{\bbS^{n-1}}\bigg( \partial_r \bigg[|x|^{(\gamma-2+n-4j)/2}\left(r \partial_r -2\right)\no\\
&\qquad\quad \times E_{-1}E_{0}\ldots E_{j-2}(-\Delta)^{N+1-j}f\bigg]\bigg)\Bigg|^{2}\,d^{n}x,
	\lb{4.127}
\end{align}
which is \eqref{4.119} with $N$ replaced by $N+1$.  The theorem now follows by induction.
\end{proof}

\begin{notations}	\lb{n4.27}
Let $N\in\bbN_{0}$.  Then we write
\begin{align}
J_{N,1}f=\left(rd_r-2-2N\right)f,\quad f\in C^{\infty}\big((0,\infty)\big),
	\lb{4.128}
\end{align}
and
\begin{align}
J_{N}f=\left(r \partial_r -2-2N\right)f,\quad f\in C^{\infty}(\bbR^{n}\backslash \{0\}).
	\lb{4.129}
\end{align}
\end{notations}

The next result represents an allternative form of Theorem~{\ref{t4.25}:

\begin{theorem}[Alternative Form of Theorem~{\ref{t4.25}}]	\lb{t4.28}
Let $N,n\in\bbN$, $n\geq 2$, $\gamma\in\bbR$, and $f\in C^{\infty}\big((0,\infty)\big)$. Then 
\begin{align}
&r^{\gamma+n-1}\left(d_r\big[(-\Delta_{R,1})^{N+1}f\big]\right)\left(d_r\big[(-\Delta_{R,1})^{N}\big(r^{-2}f\big)\big]\right)\no\\
&\quad=G(n,\gamma-2-4N)(D_{0,1}\ldots D_{N-1,1}J_{N,1}f)\no\\
&\qquad+4^{-1}\big(\gamma-2-4(N+1)+n\big)(n+4N-\gamma+2)r^{\gamma-3-4(N+1)+n}\no\\
&\qquad\quad \times(D_{0,1}\ldots D_{N-1,1}J_{N,1}f)^{2}\no\\
&\qquad+r\left|d_r\big[r^{(\gamma-2-4(N+1)+n)/2}(D_{0,1}\ldots D_{N-1,1}J_{N,1}f)\big]\right|^{2}.
	\lb{4.130}
\end{align}
\end{theorem}
\begin{proof}
By Lemmas~\ref{l4.18} and \ref{l4.19} and Theorem~\ref{t4.21}, one has
\begin{align}
&r^{\gamma+n-1}\left(d_r\big[(-\Delta_{R,1})^{N+1}f\big]\right)\left(d_r\big[(-\Delta_{R,1})^{N}\big(r^{-2}f\big)\big]\right)\no\\
&\qquad=r^{\gamma+n-1}\big(r^{-1}(-\Delta_{R,1})^{N+1}(J_{N,1}f)\big)\big(r^{-1}(\Delta_{R,1})^{N}\big(r^{-2}J_{N,1}f\big)\big)\no\\
&\qquad=r^{\gamma+n-3}\big((-\Delta_{R,1})^{N+1}(J_{N,1}f)\big)\big((-\Delta_{R,1})^{N}\big(r^{-2}J_{N,1}f\big)\big)\no\\
&\qquad=G(n,\gamma-2-4N)(D_{0,1}\ldots D_{N-1,1}J_{N,1}f)\no\\
&\qquad \quad +4^{-1}\big(\gamma-2-4(N+1)+n\big)(n+4N-\gamma+2)r^{\gamma-3-4(N+1)+n}\no\\
&\qquad\qquad \times(D_{0,1}\ldots D_{N-1,1}J_{N,1}f)^{2}\no\\
&\qquad \quad +r\left|d_r\big[r^{(\gamma-2-4(N+1)+n)/2}(D_{0,1}\ldots D_{N-1,1}J_{N,1}f)\big]\right|^{2}.
	\lb{4.131}
\end{align}
\end{proof}

The following represents an alternative form of Theorem~{\ref{t4.26}:

\begin{theorem}[Integrated odd-order, power-weighted Machihara--Ozawa--Wadade \\ -type differential identities revisited] \lb{t4.29}
Let $N,n\in\bbN$, $n\geq 2$, $\gamma\in\bbR$, and $f\in C_{0}^{\infty}(\bbR^{n}\backslash \{0\})$. Then 
\begin{align}
&\int_{\bbR^{n}}|x|^{\gamma}\big|\nabla\big((-\Delta)^{N}f\big)\big|^{2}\,d^{n}x\no\\
&\quad=\int_{\bbR^{n}}|x|^{\gamma}\left| \partial_r \big[(-\Delta_{R})^{N}f\big]\right|^{2}+\sum\limits_{j=1}^{N}2^{-1}(\gamma-2+n-4j)\big(n-\gamma+2+4(j-1)\big)\no\\
&\qquad\quad\times\int_{\bbR^{n}}|x|^{\gamma-2-4j}\big|\nabla_{\bbS^{n-1}}\big(D_{-1}D_{0}\ldots D_{j-2}J_{j-1}(-\Delta)^{N-j}f\big)\big|^{2}\,d^{n}x\no\\
&\qquad+\sum\limits_{j=1}^{N}\int_{\bbR^{n}}|x|^{\gamma}\left| \partial_r \big[(-\Delta_{R})^{j-1}\big(|x|^{-2}\big(-\Delta_{\bbS^{n-1}}\big[(-\Delta)^{N-j}f\big]\big)\big)\big]\right|^{2}\,d^{n}x\no\\
&\qquad+2\sum\limits_{j=1}^{N}\int_{\bbR^{n}}|x|^{2-n}     \no \\
&\qquad \quad \times \left|\nabla_{\bbS^{n-1}}\left( \partial_r \big[|x|^{(\gamma+n-2-4j)/2}\big(D_{-1}D_{0}\ldots D_{j-2}J_{j-1}(-\Delta)^{N-j}f\big)\big]\right)\right|^{2}\,d^{n}x\no\\
&\qquad+\int_{\bbR^{n}}|x|^{\gamma-2}\big|\nabla_{\bbS^{n-1}}\big((-\Delta)^{N}f\big)\big|^{2}\,d^{n}x.
	\lb{4.132}
\end{align}
\end{theorem}
\begin{proof}
By Theorem~\ref{t4.12}, \eqref{4.132} holds for $N=1$.  Assume that \eqref{4.132} holds for some $N\in\bbN$.  Then
\begin{align}
&\int_{\bbR^{n}}|x|^{\gamma}\big|\nabla\big((-\Delta)^{N+1}f\big)\big|^{2}\,d^{n}x=\int_{\bbR^{n}}|x|^{\gamma}\big|\nabla\big((-\Delta)^{N}(-\Delta f)\big)\big|^{2}\,d^{n}x\no\\
&\quad=\int_{\bbR^{n}}|x|^{\gamma}\left| \partial_r \big[(-\Delta_{R})^{N}(-\Delta f)\big]\right|^{2}\,d^{n}x  \no \\
&\qquad +\sum\limits_{j=1}^{N}2^{-1}(\gamma-2+n-4j)\big(n-\gamma+2+4(j-1)\big)\no\\
&\qquad\quad \times\int_{\bbR^{n}}|x|^{\gamma-2-4j}\big|\nabla_{\bbS^{n-1}}\big(D_{-1}D_{0}\ldots D_{j-2}J_{j-1}(-\Delta)^{N-j}(-\Delta f)\big)\big|^{2}\,d^{n}x\no\\
&\qquad+\sum\limits_{j=1}^{N}\int_{\bbR^{n}}|x|^{\gamma}\left| \partial_r \big[(-\Delta_{R})^{j-1}\big(|x|^{-2}\big(-\Delta_{\bbS^{n-1}}\big[(-\Delta)^{N-j}(-\Delta f)\big]\big)\big)\big]\right|^{2}\,d^{n}x\no\\
&\qquad+2\sum\limits_{j=1}^{N}\int_{\bbR^{n}}|x|^{2-n}\Bigg|\nabla_{\bbS^{n-1}}\bigg( \partial_r \big[|x|^{(\gamma+n-2-4j)/2}\big(D_{-1}D_{0}\ldots D_{j-2}J_{j-1}\no\\
&\qquad\quad \times(-\Delta)^{N-j}(-\Delta f)\big)\big]\bigg)\Bigg|^{2}\,d^{n}x\no\\
&\qquad+\int_{\bbR^{n}}|x|^{\gamma-2}\big|\nabla_{\bbS^{n-1}}\big((-\Delta)^{N}(-\Delta f)\big)\big|^{2}\,d^{n}x.
	\lb{4.133}
\end{align}
Now \eqref{4.122}, \eqref{4.123}, \eqref{4.124}, and therefore the first equality in \eqref{4.125} in the proof of Theorem~\ref{t4.26} remain valid.  Thus, by Theorem~\ref{t4.28}, we have
\begin{align}
&\int_{\bbR^{n}}|x|^{\gamma}\left( \partial_r \big[(-\Delta_{R})^{N+1}f\big]\right)\left( \partial_r \big[(-\Delta_{R})^{N}\big(r^{-2}(-\Delta_{\bbS^{n-1}}f)\big)\big]\right)\,d^{n}x\no\\
&\quad=\sum\limits_{j=0}^{\infty}\sum\limits_{\ell=1}^{m(\lambda_{j})}\lambda_{j}\int_{0}^{\infty}r^{\gamma+n-1}\left(d_r\big[(-\Delta_{R,1})^{N+1}F_{f,j,\ell}\big]\right)   \no\\
& \qquad\quad \times \left(d_r\big[(-\Delta_{R,1})^{N}\big(r^{-2}F_{f,j,\ell}\big)\big]\right)\,dr\no\\
&\quad=\sum\limits_{j=0}^{\infty}\sum\limits_{\ell=1}^{m(\lambda_{j})}\lambda_{j}\int_{0}^{\infty}4^{-1}\big(\gamma-2-4(N+1)+n\big)(n+4N-\gamma+2)r^{\gamma-3-4(N+1)+n}\no\\
&\qquad\quad \times(D_{0,1}\ldots D_{N-1,1}J_{N,1}F_{f,j,\ell})^{2}\no\\
&\qquad+r\left|d_r\big[r^{(\gamma-2-4(N+1)+n)/2}(D_{0,1}\ldots D_{N-1,1}J_{N,1}F_{f,j,\ell})\big]\right|^{2}\,dr\no\\
&\quad=4^{-1}\big(\gamma-2-4(N+1)+n\big)(n+4N-\gamma+2)\no\\
&\qquad\quad \times\sum\limits_{j=0}^{\infty}\sum\limits_{\ell=1}^{m(\lambda_{j})}\lambda_{j}\int_{0}^{\infty}r^{\gamma-3-4(N+1)+n}(D_{0,1}\ldots D_{N-1,1}J_{N,1}F_{f,j,\ell})^{2}\,dr\no\\
&\qquad+\sum\limits_{j=0}^{\infty}\sum\limits_{\ell=1}^{m(\lambda_{j})}\lambda_{j}\int_{0}^{\infty}r\left|d_r\big[r^{(\gamma-2-4(N+1)+n)/2}(D_{0,1}\ldots D_{N-1,1}J_{N,1}F_{f,j,\ell})\big]\right|^{2}\,dr\no\\
&\quad=4^{-1}\big(\gamma-2-4(N+1)+n\big)(n+4N-\gamma+2)\no\\
&\qquad\quad \times\int_{0}^{\infty}r^{\gamma-3-4(N+1)+n}\sum\limits_{j=0}^{\infty}\sum\limits_{\ell=1}^{m(\lambda_{j})}\lambda_{j}(D_{0,1}\ldots D_{N-1,1}J_{N,1}F_{f,j,\ell})^{2}\,dr\no\\
&\qquad+\int_{0}^{\infty}r\sum\limits_{j=0}^{\infty}\sum\limits_{\ell=1}^{m(\lambda_{j})}\lambda_{j}\left|d_r\big[r^{(\gamma-2-4(N+1)+n)/2}(D_{0,1}\ldots D_{N-1,1}J_{N,1}F_{f,j,\ell})\big]\right|^{2}\,dr\no\\
&\quad=4^{-1}\big(\gamma-2-4(N+1)+n\big)(n+4N-\gamma+2)\no\\
&\qquad\quad \times\int_{0}^{\infty}r^{\gamma-3-4(N+1)+n}\int_{\bbS^{n-1}}\left(\sum\limits_{j=0}^{\infty}\sum\limits_{\ell=1}^{m(\lambda_{j})}\lambda_{j}(D_{0,1}\ldots D_{N-1,1}J_{N,1}F_{f,j,\ell})\varphi_{j,\ell}\right)\no\\
&\qquad\quad \times\left(\sum\limits_{j=0}^{\infty}\sum\limits_{\ell=1}^{m(\lambda_{j})}(D_{0,1}\ldots D_{N-1,1}J_{N,1}F_{f,j,\ell})\varphi_{j,\ell}\right)\,d^{n-1}\omega(\theta)\,dr\no\\
&\qquad+\int_{0}^{\infty}r\int_{\bbS^{n-1}}\no\\
&\qquad\quad \times\left(\sum\limits_{j=0}^{\infty}\sum\limits_{\ell=1}^{m(\lambda_{j})}\lambda_{j}\left(d_r\big[r^{(\gamma-2-4(N+1)+n)/2}(D_{0,1}\ldots D_{N-1,1}J_{N,1}F_{f,j,\ell})\big]\right)\varphi_{j,\ell}\right)   \no\\
&\qquad\quad \times\left(\sum\limits_{j=0}^{\infty}\sum\limits_{\ell=1}^{m(\lambda_{j})}\left(d_r\big[r^{(\gamma-2-4(N+1)+n)/2}(D_{0,1}\ldots D_{N-1,1}J_{N,1}F_{f,j,\ell})\big]\right)\varphi_{j,\ell}\right)\no\\
&\qquad\quad \times d^{n-1}\omega(\theta)\,dr\no\\
&\quad=4^{-1}\big(\gamma-2-4(N+1)+n\big)(n+4N-\gamma+2)\no\\
&\qquad\quad \times\int_{0}^{\infty}r^{\gamma-2-4(N+1)}\int_{\bbS^{n-1}}\left(\sum\limits_{j=0}^{\infty}\sum\limits_{\ell=1}^{m(\lambda_{j})}F_{D_{0}\ldots D_{N-1}J_{N}(-\Delta_{\bbS^{n-1}}f),j,\ell}\varphi_{j,\ell}\right)\no\\
&\qquad\quad \times\left(\sum\limits_{j=0}^{\infty}\sum\limits_{\ell=1}^{m(\lambda_{j})}F_{D_{0}\ldots D_{N-1}J_{N}f,j,\ell}\varphi_{j,\ell}\right)\,d^{n-1}\omega(\theta)r^{n-1}\,dr\no\\
&\qquad+\int_{0}^{\infty}r^{2-n}\int_{\bbS^{n-1}}\no\\
&\qquad\quad \times\left(\sum\limits_{j=0}^{\infty}\sum\limits_{\ell=1}^{m(\lambda_{j})}F_{ \partial_r \big[r^{(\gamma-2-4(N+1)+n)/2}D_{0}\ldots D_{N-1}J_{N}(-\Delta_{\bbS^{n-1}}f)\big],j,\ell}\varphi_{j,\ell}\right)\no\\
&\qquad\quad \times\left(\sum\limits_{j=0}^{\infty}\sum\limits_{\ell=1}^{m(\lambda_{j})}F_{ \partial_r \big[r^{(\gamma-2-4(N+1)+n)/2}D_{0}\ldots D_{N-1}J_{N}f\big],j,\ell}\varphi_{j,\ell}\right)\no\\
&\qquad\quad \times d^{n-1}\omega(\theta)r^{n-1}\,dr\no\\
&\quad=4^{-1}\big(\gamma-2-4(N+1)+n\big)(n+4N-\gamma+2)\no\\
&\qquad\quad \times\int_{\bbR^{n}}|x|^{\gamma-2-4(N+1)}\big(-\Delta_{\bbS^{n-1}}(D_{0}\ldots D_{N-1}J_{N}f)\big)(D_{0}\ldots D_{N-1}J_{N}f)\,d^{n}x\no\\
&\qquad+\int_{\bbR^{n}}|x|^{2-n}\left(-\Delta_{\bbS^{n-1}}\left( \partial_r \big[r^{(\gamma-2-4(N+1)+n)/2}D_{0}\ldots D_{N-1}J_{N}f\big]\right)\right)\no\\
&\qquad\quad \times\left( \partial_r \big[r^{(\gamma-2-4(N+1)+n)/2}D_{0}\ldots D_{N-1}J_{N}f\big]\right)\,d^{n}x\no\\
&\quad=4^{-1}\big(\gamma-2-4(N+1)+n\big)(n+4N-\gamma+2)\no\\
&\qquad\quad \times\int_{\bbR^{n}}|x|^{\gamma-2-4(N+1)}|\nabla_{\bbS^{n-1}}(D_{0}\ldots D_{N-1}J_{N}f)|^{2}\,d^{n}x  
	\lb{4.134} \\
&\qquad+\int_{\bbR^{n}}|x|^{2-n}\left|\nabla_{\bbS^{n-1}}\left( \partial_r \big[r^{(\gamma-2-4(N+1)+n)/2}(D_{0}\ldots D_{N-1}J_{N}f)\big]\right)\right|^{2}\,d^{n}x.   \no
\end{align}
Substituting \eqref{4.134} into \eqref{4.122} we get
\begin{align}
&\int_{\bbR^{n}}|x|^{\gamma}\left| \partial_r \big[(-\Delta_{R})^{N}(-\Delta f)\big]\right|^{2}\,d^{n}x\no\\
&\quad=\int_{\bbR^{n}}|x|^{\gamma}\left| \partial_r \big[(-\Delta_{R})^{N+1}f\big]\right|^{2}\,d^{n}x\no\\
&\qquad+\int_{\bbR^{n}}|x|^{\gamma}\left| \partial_r \big[(-\Delta_{R})^{N}\big(r^{-2}(-\Delta_{\bbS^{n-1}}f)\big)\big]\right|^{2}\,d^{n}x\no\\
&\qquad+2^{-1}\big(\gamma-2-4(N+1)+n\big)(n+4N-\gamma+2)   \no\\
&\qquad\quad \times\int_{\bbR^{n}}|x|^{\gamma-2-4(N+1)}|\nabla_{\bbS^{n-1}}(D_{0}\ldots D_{N-1}J_{N}f)|^{2}\,d^{n}x  
\lb{4.135} \\
&\qquad+2\int_{\bbR^{n}}|x|^{2-n}\left|\nabla_{\bbS^{n-1}}\left( \partial_r \big[r^{(\gamma-2-4(N+1)+n)/2}(D_{0}\ldots D_{N-1}J_{N}f)\big]\right)\right|^{2}\,d^{n}x. \no
\end{align}
Substituting \eqref{4.135} into \eqref{4.133} gives
\begin{align}
&\int_{\bbR^{n}}|x|^{\gamma}\big|\nabla\big((-\Delta)^{N+1}f\big)\big|^{2}\,d^{n}x\no\\
&\quad=\int_{\bbR^{n}}|x|^{\gamma}\left| \partial_r \big[(-\Delta_{R})^{N+1}f\big]\right|^{2}\,d^{n}x\no\\
&\qquad+\int_{\bbR^{n}}|x|^{\gamma}\left| \partial_r \big[(-\Delta_{R})^{N}\big(r^{-2}(-\Delta_{\bbS^{n-1}}f)\big)\big]\right|^{2}\,d^{n}x\no\\
&\qquad+2^{-1}\big(\gamma-2-4(N+1)+n\big)(n+4N-\gamma+2)\no\\
&\qquad\quad \times\int_{\bbR^{n}}|x|^{\gamma-2-4(N+1)}|\nabla_{\bbS^{n-1}}(D_{-1}D_{0}\ldots D_{(N+1)-2}J_{(N+1)-1}f)|^{2}\,d^{n}x\no\\
&\qquad+2\int_{\bbR^{n}}|x|^{2-n}\no\\
&\qquad\quad \times\left|\nabla_{\bbS^{n-1}}\left( \partial_r \left[r^{(\gamma-2-4(N+1)+n)/2}(D_{-1}D_{0}\ldots D_{(N+1)-2}J_{(N+1)-1}f)\right]\right)\right|^{2}\,d^{n}x\no\\
&\qquad+\int_{\bbR^{n}}|x|^{\gamma-2}\big|\nabla_{\bbS^{n-1}}\big((-\Delta)^{N+1}f\big)\big|^{2}\,d^{n}x\no\\
&\qquad+\sum\limits_{j=1}^{N}2^{-1}(\gamma-2+n-4j)\big(n-\gamma+2+4(j-1)\big)\no\\
&\qquad\quad \times\int_{\bbR^{n}}|x|^{\gamma-2-4j}\big|\nabla_{\bbS^{n-1}}\big(D_{-1}D_{0}\ldots D_{j-2}J_{j-1}(-\Delta)^{N+1-j}f\big)\big|^{2}\,d^{n}x\no\\
&\qquad+\sum\limits_{j=1}^{N}\int_{\bbR^{n}}|x|^{\gamma}\left| \partial_r \big[(-\Delta_{R})^{j-1}\big(|x|^{-2}\big(-\Delta_{\bbS^{n-1}}\big[(-\Delta)^{N+1-j}f\big]\big)\big)\big]\right|^{2}\,d^{n}x\no\\
&\qquad+2\sum\limits_{j=1}^{N}\int_{\bbR^{n}}|x|^{2-n}\Bigg|\nabla_{\bbS^{n-1}}\bigg( \partial_r \big[|x|^{(\gamma+n-2-4j)/2}\big(D_{-1}D_{0}\ldots D_{j-2}J_{j-1}\no\\
&\qquad\quad \times(-\Delta)^{N+1-j}f\big)\big]\bigg)\Bigg|^{2}\,d^{n}x\no\\
&\quad=\int_{\bbR^{n}}|x|^{\gamma}\left| \partial_r \big[(-\Delta_{R})^{N+1}f\big]\right|^{2}\,d^{n}x\no\\
&\qquad+\sum\limits_{j=1}^{N+1}\int_{\bbR^{n}}|x|^{\gamma}\left| \partial_r \big[(-\Delta_{R})^{j-1}\big(|x|^{-2}\big(-\Delta_{\bbS^{n-1}}\big[(-\Delta)^{N+1-j}f\big]\big)\big)\big]\right|^{2}\,d^{n}x   \no\\
&\qquad+\sum\limits_{j=1}^{N+1}2^{-1}(\gamma-2+n-4j)\big(n-\gamma+2+4(j-1)\big)\no\\
&\qquad\quad \times\int_{\bbR^{n}}|x|^{\gamma-2-4j}\big|\nabla_{\bbS^{n-1}}\big(D_{-1}D_{0}\ldots D_{j-2}J_{j-1}(-\Delta)^{N+1-j}f\big)\big|^{2}\,d^{n}x\no\\
&\qquad+2\sum\limits_{j=1}^{N+1}\int_{\bbR^{n}}|x|^{2-n}\Bigg|\nabla_{\bbS^{n-1}}\bigg( \partial_r \big[|x|^{(\gamma+n-2-4j)/2}\big(D_{-1}D_{0}\ldots D_{j-2}J_{j-1}\no\\
&\qquad\quad \times(-\Delta)^{N+1-j}f\big)\big]\bigg)\Bigg|^{2}\,d^{n}x+\int_{\bbR^{n}}|x|^{\gamma-2}\big|\nabla_{\bbS^{n-1}}\big((-\Delta)^{N+1}f\big)\big|^{2}\,d^{n}x,
	\lb{4.136}
\end{align}
which is \eqref{4.132} with $N$ replaced by $N+1$.  The theorem now follows by induction.
\end{proof}

As a natural consequence of of the integrated higher odd-order, power-weighted Machihara--Ozawa--Wadade-type differential identities in Theorems~\ref{t4.26} and \ref{t4.29} one obtains the following inequalities: 

\begin{corollary} [Integrated odd-order, power-weighted Machihara--Ozawa--Wada-- de-type inequalities] \lb{c4.30}
Let $N,n\in\bbN$, $n\geq 2$, $\gamma\in[4N+2-n,n+2]$, and $f\in C_{0}^{\infty}(\bbR^{n}\backslash \{0\})$. Then 
\begin{align}
\int_{\bbR^{n}}|x|^{\gamma}\big|\big(\nabla (-\Delta)^{N}f\big)(x)\big|^{2}\,d^{n}x\geq\int_{\bbR^{n}}|x|^{\gamma}\left| \big(\partial_r \big[(-\Delta_{R})^{N}f\big]\big)(x)\right|^{2}\,d^{n}x.
	\lb{4.137}
\end{align}
\end{corollary}
\begin{proof}
If $\gamma\in[4N+2-n,n+2]$, then
\begin{align}
\gamma-2+n-4j\geq 0\quad\text{and}\quad n-\gamma+2+4(j-1)\geq 0,\quad 1\leq j\leq N.
	\lb{4.138}
\end{align}
Hence, all terms on the right side of \eqref{4.119} and all terms on the right side of \eqref{4.132} are non-negative, so \eqref{4.137} follows.
\end{proof}




\end{document}